\documentclass[letterpaper, 11pt]{amsart}

\usepackage{macros}
\usepackage{fullpage}
\usepackage[foot]{amsaddr}

\title{Zero-freeness and Approximate Counting for Potts Antiferromagnets on Sparse {Erd\H{o}s}-{R\'{e}nyi} Random Graphs under Condensation}
\author{Zhidan Li, Shuai Shao, Ke Shi, Kuan Yang}
\address[Zhidan Li]{School of Computer Science, Shanghai Jiao Tong University, Shanghai, China. \textnormal{Email: \url{yueEnTeRnAL@sjtu.edu.cn}}.}
\address[Shuai Shao]{School of Computer Science and Technology \& Hefei National Laboratory, University of Science and Technology of China, Hefei, China. \textnormal{Email: \url{shao10@ustc.edu.cn}}.}
\address[Ke Shi]{School of Computer Science and Technology \& Hefei National Laboratory, University of Science and Technology of China, Hefei, China. \textnormal{Email: \url{self.ke.shi@gmail.com}}.}
\address[Kuan Yang]{School of Computer Science, Shanghai Jiao Tong University, Shanghai, China. \textnormal{Email: \url{kuan.yang@sjtu.edu.cn}}.}

\usepackage{notation}

\makeatletter
\AtBeginDocument{\check@mathfonts}
\makeatother

\begin{document}

\begin{abstract}
    We study deterministic approximate counting for the $q$-state Potts antiferromagnet on sparse Erd\H{o}s-R\'{e}nyi random graphs $\mathcal{G}(n, d/n)$. Fix an integer $q \ge 2$ and a rational edge weight $w \in [0, 1]$, with $q \ge 3$ if $w = 0$. We give a fully polynomial-time approximation scheme (FPTAS) for the partition function with high probability for every fixed $d$ below the condensation threshold $d_{\mathrm{cond}}(q, w)$. In particular, for any fixed $\eta > 0$ and all sufficiently large constants $d$, we obtain an FPTAS for counting proper $q$-colorings whenever $q \ge (1 + \eta)d/(2 \log d)$. This improves the bound $q \ge (2 + \eta)d$ of Li and Yang (2026) by a logarithmic factor.

    Our main technical result is that, with high probability, the partition function has no zeros in a constant neighborhood of the interval $[w, 1]$ in the complex plane. We first establish exponential concentration of the overlap in the planted model. Extending the small subgraph conditioning approach for random regular graphs, we show that locally the normalized partition function converges in distribution to a nonvanishing random analytic function determined by short cycles. Finally, we bound the number of small connected induced subgraphs of $\mathcal{G}(n, d/n)$ to implement Barvinok's interpolation method in polynomial time. We also obtain zero-freeness and deterministic approximate counting results for the Ising antiferromagnet and the Viana--Bray model.
\end{abstract}

\maketitle

\newpage

\tableofcontents

\newpage

\section{Introduction} \label{sec:introduction}

Given a graph $G = (V, E)$ and an integer $q \ge 2$, a proper $q$-coloring of $G$ is an assignment $\sigma \in [q]^V$ such that $\sigma(u) \ne \sigma(v)$ for every $\set{u, v} \in E$.
Counting proper colorings is a fundamental problem in combinatorics and theoretical computer science.
A natural generalization of this problem is to assign a weight $w \in [0, 1]$ to each monochromatic edge, which is often referred as \emph{$q$-state Potts antiferromagnets} introduced by \cite{Potts52}.
The partition function of the $q$-state Potts antiferromagnet is defined by
\[
    Z_G(q, w) \defeq \sum_{\sigma \in [q]^V} w^{H_G(\sigma)} \qquad \text{where} \qquad H_G(\sigma) \defeq \sum_{\set{u, v} \in E} \id{\sigma(u) = \sigma(v)}.
\]
Specifically, when $w = 0$, with the convention $0^0 = 1$, $Z_G(q, 0)$ is exactly the number of proper $q$-colorings of $G$ and when $w = 1$, we simply have $Z_G(q, 1) = q^{\abs V}$.

In this paper, we study deterministic approximate counting for Potts antiferromagnets on sparse \Erdos-\Renyi random graphs.
For a fixed constant $d > 0$, let $\calG(n, d/n)$ denote the random graph on $[n]$ in which each pair of vertices forms an edge independently with probability $d/n$.
A major challenge is the unbounded maximum degree: with high probability, the average degree of $\calG(n, d/n)$ is $d + o(1)$ while its maximum degree is $\Theta(\log n/\log\log n)$.
For proper colorings, the chromatic number of $\calG(n, d/n)$ is typically $\Theta(d/\log d)$ by Achlioptas and Naor \cite{AN05}, which is much smaller than maximum degree, even the average degree of the random graph.

Previous works have obtained some algorithmic results.
For sufficiently large $d$ and $0 \le w < 1$, Yin and Zhang \cite[Theorems~7 and~19]{YZ16} gave a fully polynomial-time approximation scheme (FPTAS) for the Potts antiferromagnet on $\calG(n, d/n)$ when $q > 3(1 - w)d + 4$.
For proper colorings, this gives an FPTAS when $q > 3d + 4$.
Recently, Li and Yang \cite[Theorem~1.7]{LY26b} improved the bound to $q \ge (2 + \eta)d$ for any fixed $\eta > 0$ and sufficiently large $d$ by combining strong spatial mixing with linear-fractional programming.
For the closely related problem of sampling a uniformly random proper coloring, Li and Yang \cite{LY26a} and Schiller \cite{Schiller26} established rapid mixing of the single-site Glauber dynamics when $q \ge (1 + \eta)d$ for any fixed $\eta > 0$ and sufficiently large $d$.
However, all of these works do not overcome the seemingly hard obstacles by the average degree $d$ and it might need an entirely new view to understand random structures.

To break the average-degree barrier, a natural benchmark for approximate counting comes from the study of the free energy of the Potts antiferromagnet.
To see this, observe that for every forest $G$ with $n$ vertices and $m$ edges,
\[
    Z_G(q, w) = q^n \ab(1 - \frac{1 - w}{q})^m.
\]
Indeed, after fixing the color of the parent of a vertex, the total weight of the $q$ choices for the color of this vertex is $q - 1 + w$.
Since $\calG(n, d/n)$ is locally tree-like, it is natural to ask how far this formula extends.
In the cavity method, assigning the uniform distribution on $[q]$ to each directed edge gives a fixed point of belief propagation.
The corresponding \emph{replica symmetric} prediction for $G \sim \calG(n, d/n)$ is
\[
    \frac{1}{n} \log Z_G(q, w) = \log q + \frac{d}{2} \log \ab(1 - \frac{1 - w}{q}) + o(1).
\]
Coja-Oghlan, Krzakala, Perkins, and Zdeborov\'a \cite{COKPZ18} determined the \emph{condensation threshold} $d_\cond(q, w)$.
With high probability, the above formula holds for $d < d_\cond(q, w)$, while for $d > d_\cond(q, w)$ the free energy density is smaller by at least a positive constant, with the convention $\log 0 = -\infty$.
For details, the variational characterization of $d_\cond(q, w)$ will be provided in \Cref{sec:statistical-physics-benchmark}.

To understand why this transition is named \emph{condensation}, let us introduce some predictions on this topic.
For large $q$, the cavity method predicts that the proper colorings split into exponentially many clusters well before condensation \cite{KMRSZ07,ZK07}.
After this \emph{clustering} transition, each cluster still carries an exponentially small fraction of the uniform measure.
At \emph{condensation}, the measure concentrates on a subexponential number of the largest clusters.
It is known \cite{BCHRV16,COKPZ18} that
\[
    d_\cond(q, 0) = (2q - 1) \log q - 2 \log 2 + o_q(1).
\]
Thus the number of colors at condensation is $(1 + o_d(1))d/(2\log d)$, which agrees to first order with the chromatic number of $\calG(n, d/n)$ \cite{AN05}.

Replica symmetry also has a probabilistic interpretation.
Given $G$ with $Z_G(q, w) > 0$, draw two independent samples $\sigma$ and $\tau$, called \emph{replicas}, from the Gibbs distribution $\mu_G(\sigma) = w^{H_G(\sigma)}/Z_G(q, w)$.
Their \emph{overlap} $\rho$ is the $q \times q$ matrix whose $(a, b)$-th entry is the fraction of vertices $v$ with $\sigma(v) = a$ and $\tau(v) = b$.
By color symmetry, $\E{\rho_{a, b} \mid G} = 1/q^2$ for every such graph.
Below condensation, $\rho$ concentrates around this uniform matrix \cite{COEJKK18,CKM20}.
Equivalently, the colors of two uniformly random vertices in a single Gibbs sample are asymptotically independent.
Such an average bound does not imply strong spatial mixing under arbitrary boundary conditions.

How accurately do we need to estimate the free energy in order to count colorings?
For $q \ge (1 + \eta)d$ and sufficiently large $d$, Efthymiou \cite{Efthymiou20} gave a deterministic polynomial-time algorithm that approximates $\log Z_G(q, 0)$ within a relative error of $n^{-\Omega(1)}$ with high probability.
Since $\log Z_G(q, 0)$ is of order $n$ in this regime, even a relative error of $1/n$ in its estimate gives only a constant-factor approximation to $Z_G(q, 0)$.
To approximate $Z_G(q, w)$ within a factor of $\e^\eps$, we need an \emph{additive} error of at most $\eps$ in $\log Z_G(q, w)$.
Then the central question is, can we achieve this accuracy in time polynomial in $n$ and $1/\eps$ throughout the replica symmetric phase?

A related random model might be the \emph{random regular graphs}.
Consider a random $\Delta$-regular graph for fixed $\Delta \ge 3$.
For the Ising antiferromagnet with $0 < w < 1$, Fabian and Loick \cite{FL21} determined the limiting distribution of the normalized partition function below the Kesten--Stigum threshold, i.e., when $(\Delta - 1)((1 - w)/(1 + w))^2 < 1$.
In the same regime, Bencs, Huang, Lee, Liu, and Regts \cite[Theorems~1.1 and~1.2]{BHLLR26} recently proved zero-freeness and obtained an FPTAS with high probability.
Independently, Chen, Wang, and Zhang \cite[Theorem~1.4 and Corollary~1.5]{CWZ26} obtained both results for the Potts antiferromagnet throughout the interior of the replica symmetric phase.
This includes proper $q$-colorings for $q \ge 3$ and $\Delta < d_{\mathrm{RSB}}(q)$, where the regular graph threshold satisfies $d_{\mathrm{RSB}}(q) = d_\cond(q, 0) + o_q(1)$.

These developments on random regular graphs lead to the following natural topic, which is a special case of a question raised by Chen, Wang, and Zhang \cite[Section 6]{CWZ26}:
\begin{center}
    \itshape
    Is there an FPTAS for the Potts antiferromagnet on $\calG(n, d/n)$\\
    throughout the regime below the condensation threshold?
\end{center}
We answer this question affirmatively and establish the corresponding zero-free region in \Cref{thm:intro-zero-freeness}.

\begin{theorem} \label{thm:counting-condensation}
    Fix an integer $q \ge 2$, $d > 0$ and a rational $w \in [0, 1]$ with $q \ge 3$ if $w = 0$.
    Suppose that $d < d_\cond(q, w)$.
    For some constant $C = C(q, d, w)$, there is a deterministic algorithm $\sfA$ that uses at most
    \[
        \ab(\frac{n + \bit(\eps)}{\eps})^C
    \]
    bit operations on every $n$-vertex input graph and every rational tolerance $\eps \in (0, 1)$, where $\bit(\eps)$ is the number of bits needed to encode $\eps$.
    There are events $\calE_n$ with
    \[
        \Pr[G \sim \calG(n, d/n)]{G \in \calE_n} \to 1
    \]
    such that on $\calE_n$, simultaneously for every such $\eps$, $\sfA$ outputs a rational $\widehat Z_G(q, w, \eps)$ such that
    \[
        \e^{-\eps} Z_G(q, w) \le \widehat Z_G(q, w, \eps) \le \e^\eps Z_G(q, w).
    \]
\end{theorem}

As a special case at $w = 0$, for proper colorings, we have the following immediate consequence.
\begin{corollary} \label{cor:counting-colorings}
    Fix $\eta > 0$.
    For all sufficiently large constants $d$ and every fixed integer
    \[
        q \ge (1 + \eta) \frac{d}{2 \log d},
    \]
    there is an FPTAS for counting proper $q$-colorings of $G$ with high probability over $G \sim \calG(n, d/n)$.
\end{corollary}
\begin{proof}
    By the asymptotic formula for $d_\cond(q, 0)$ and the assumption on $q$, we have
    \[
        d_\cond(q, 0) = (2 - o_q(1))q \log q
        \ge (1 + \eta - o_d(1))d > d
    \]
    for all sufficiently large $d$, where we use $\log q \ge \log d - \log\log d - O(1)$.
    The result follows by taking $w = 0$ in \Cref{thm:counting-condensation}.
\end{proof}

\subsection{Proof overview}
What do the complex zeros of $Z_G(q, w)$ tell us about counting?
The study of phase transitions through the zeros of the partition function goes back to Yang and Lee \cite{YL52,LY52} for the external field and Fisher \cite{Fisher65} for the temperature.
Here we view $Z_G(q, \cdot)$ as a polynomial in the edge weight.
Recall that $Z_G(q, 1) = q^n$.
If the zeros stay a constant distance away from $[w, 1]$, we can use Barvinok's interpolation method \cite{Barvinok2016} to approximate $\log Z_G(q, w)$ starting at $1$.
Our main technical result is the following.

\begin{theorem} \label{thm:intro-zero-freeness}
    Under the assumptions of \Cref{thm:counting-condensation} with $w < 1$, there is a constant $r = r(q, d, w) > 0$ such that with high probability over $G \sim \calG(n, d/n)$,
    \[
        Z_G(q, \zeta) \ne 0 \qquad \text{for every } \zeta \in \mathbb C \text{ with } \dist(\zeta, [w, 1]) \le r.
    \]
\end{theorem}

For a zero-free neighborhood of $[0, 1]$, the leading constant $1/2$ in \Cref{cor:counting-colorings} is best possible.
Indeed, for any fixed $\eta \in (0, 1)$ and sufficiently large $d$, if $q \le (1 - \eta)d/(2\log d)$, then with high probability $G$ is not $q$-colorable \cite{AN05} and hence $Z_G(q, 0) = 0$.

Our proof builds on the results for random regular graphs \cite{BHLLR26,CWZ26}.
In particular, we follow Chen, Wang, and Zhang in deriving zero-freeness from small subgraph conditioning.
As they pointed out in \cite[Section~6]{CWZ26}, there are two main difficulties in extending this approach to $\calG(n, d/n)$.
First, the number of edges fluctuates on the scale of $\sqrt n$, which affects both the choice of the planted distribution and the complex moment estimates.
Second, the maximum degree grows with $n$, which poses difficulties both for proving zero-freeness near $w = 1$ and for computing the Taylor coefficients efficiently.

\subsubsection*{Removing the fluctuations due to the number of edges}
Write $m = \abs{E(G)}$ and $\xi = 1 - (1 - w)/q$.
Recall that $Z_G(q, w) = q^n \xi^m$ on every forest.
For a $\Delta$-regular graph, the factor $\xi^m = \xi^{\Delta n/2}$ is deterministic.
For $G \sim \calG(n, d/n)$ and fixed $w < 1$, even this factor alone has an exponentially large second moment relative to the square of its mean.
Indeed, writing $p = d/n$, we have
\[
    \frac{\E{\xi^{2m}}}{\ab(\E{\xi^m})^2}
    = \ab(\frac{1 - p + p \xi^2}{(1 - p + p \xi)^2})^{\binom n2}
    = \exp\ab(\frac{d}{2}(1 - \xi)^2 n + O(1)).
\]
We therefore divide out $\xi^m$ using the actual number of edges of the input graph.
More precisely, let $t = (w - 1)/(q - 1 + w)$ and define
\[
    P_G(z) \defeq q^{-n} \sum_{\sigma \in [q]^V}
    \prod_{\set{u, v} \in E} \ab(1 + z \ab(q \id{\sigma(u) = \sigma(v)} - 1)).
\]
By \Cref{prop:partition-function-reformulation}, $Z_G(q, w) = q^n \xi^m P_G(t)$.
What fluctuations remain after this normalization?

Observe that deleting a leaf does not change $P_G(z)$, since averaging the factor on its incident edge over the color of the leaf gives $1$.
Thus, if $G$ is a connected graph with a unique cycle of length $\iota$, then
\[
    P_G(z) = 1 + (q - 1)z^\iota.
\]
Indeed, after deleting all the leaves successively, we are left with a cycle, whose contribution is the trace of the $\iota$-th power of the matrix with entries $(1 + z(q \id{a = b} - 1))/q$, whose eigenvalues are $1$ and $z$ with multiplicities $1$ and $q - 1$, respectively.

For $G \sim \calG(n, d/n)$, the numbers of cycles of any fixed collection of distinct lengths $\iota \ge 3$ converge jointly in distribution to independent Poisson random variables with means $d^\iota/(2\iota)$.
In fact, below condensation, the fluctuations of
\[
    \log P_G(t) = \log Z_G(q, w) - n\log q - m\log \xi
\]
are of constant order and are determined in the limit by these Poisson variables.
For $0 < w < 1$, this follows from \cite[Theorem~1.3]{COEJKK18}.
For proper colorings, Rassmann \cite{Rassmann19} established such a limit below condensation for sufficiently large $q$ on the uniform random graph with $\lceil dn/2 \rceil$ edges.
Coja-Oghlan, Kapetanopoulos, and M\"uller \cite[Theorem~1.3]{CKM20} obtained the limit on $\calG(n, d/n)$ for every $q \ge 3$.

Knowing the limiting distribution at a fixed real $t$ does not rule out zeros approaching $t$ from the complex plane.
We will show that the same short cycles determine the limit of $P_G$ as a random analytic function in a neighborhood of $t$.
The main difficulty in applying the small subgraph conditioning method \cite{Janson1995} is to control the variance left after conditioning on the short cycles.
A direct second moment calculation gives each graph a weight proportional to $P_G(t)^2$.
Consequently, even a small set of graphs with unusually large $P_G(t)$ may contribute substantially to the second moment.

\subsubsection*{Which planted distribution do we need?}
We first consider the case $0 < w < 1$.
Let $\bbP_n$ denote the law of $\calG(n, d/n)$.
As in \cite{CWZ26}, we need exponential concentration of the overlap of two replicas under a planted graph distribution.
On uniformly random $\Delta$-regular graphs, reweighting by $Z_G(q, w)$ or by $P_G(t)$ gives the same distribution.
For $\calG(n, d/n)$, reweighting by $Z_G(q, w)$ introduces an extra factor $\xi^m$ which favors graphs with fewer edges.
The planted law that arises in our moment calculation is
\[
    \bbQ_{n, t}(G) = \frac{P_G(t)}{\E[\bbP_n]{P_G(t)}} \bbP_n(G).
\]

To bound the overlap, we make $N_v \sim \Poisson(s)$ independent observations at each vertex $v$.
Each observation returns the planted color with probability $1/2$ and an independent uniform color otherwise.
The variational formula of \cite{COKPZ18} applies to a Poisson model in which the planting is performed conditionally on the total number of factors.
We first compare this law with the one obtained by reweighting all instances together, which also changes the distribution of the number of factors.
We then condition the Poisson multigraph to be simple.
Under the original Poisson law, the multiplicity of each unordered pair of distinct vertices has distribution $\Poisson(d/n)$, so conditioning on simplicity gives edge probability $d/(n + d)$.
Thus a further change of measure is needed to recover the planted law based on $\calG(n, d/n)$.

In \Cref{thm:free-energy-transfer}, we use bounded density ratios on typical events and concentration to show that these changes affect the expected log partition function with observations by $o(n)$.
One subtlety is that a direct application of bounded differences to the $\binom n2$ possible edges gives only a constant bound for deviations of order $n$.
Conditional on the planted coloring, the edges are independent with probabilities $O(1/n)$.
Hence the sum of the conditional variances in the edge exposure martingale is $O(n)$, and Freedman's inequality gives an exponentially small bound.

Below condensation, the expected log likelihood ratio of the observations against uniform labels is $O(s^2 n)$ for small fixed $s$ and sufficiently large $n$.
Comparing the noisy labels of two replicas at the same vertices detects a fixed deviation of the overlap from the uniform matrix with error $\e^{-\Omega(sn)}$.
Taking $s$ sufficiently small and using concentration of the log likelihood ratio gives the exponential overlap bound in \Cref{lem:strong-overlap-tail}.

\subsubsection*{Controlling the complex moments}
Let $B$ be a small ball around the uniform overlap matrix and let $H_{G,B}(t,t)$ be the contribution to $P_G(t)^2$ from pairs with overlap in $B$.
For a fixed pair of colorings, if an edge $\set{u, v}$ contributes $1 + Q_{uv}$ when present, averaging over this edge gives $1 + (d/n)Q_{uv}$.
The quadratic term in the logarithm of this averaged factor is only $O(n^{-2})$, but its sum over all pairs can be of constant order.
Retaining this term gives the precise moment asymptotics in \Cref{lem:Erdos-Renyi-local-moments}.

The next step is to replace the restriction on pairs of colorings by a restriction on graphs as in \cite{CWZ26}.
Using the overlap bound, we construct an event $\calE_n$ on which $m \le Cn$ and the Gibbs probability of $\rho \notin B$ is exponentially small.
We choose $\calE_n$ at $t$ and use the same event throughout a complex disk around $t$, so that $Y_n(z) \defeq P_G(z) \id{\calE_n}$ remains a polynomial.

Moving a distance $h$ from $t$ can increase the absolute weight of a pair by a factor of $\e^{O(hm)}$.
For $m \le Cn$, we choose $h$ small enough to absorb this factor into the exponentially small real truncation error.
For larger $m$, a high probability bound under $\bbP_n$ alone gives no control on the lost moments.
We need a weighted tail bound under each of the two laws obtained by reweighting $\bbP_n$ by $P_G(t)$ and $H_{G,B}(t,t)$, respectively.
Under either law, conditional on the planted coloring or pair, the edges are independent with probabilities $O(1/n)$.
Thus for sufficiently large $C$,
\[
    \E{\e^{u m}\id{m > Cn}} \le \e^{-2n} \qquad \text{for every } 0 \le u \le 1.
\]
By \Cref{prop:fixed-graph-complex-truncation}, this allows us to replace the second moment of $Y_n$ by the contribution from pairs with overlap in $B$, up to an exponentially small error throughout the disk.

\subsubsection*{From short cycles to zero-freeness}
For real $x$ close to $t$, small subgraph conditioning now gives the joint limiting distribution of $Y_n(x)$ at any fixed number of points.
In particular, the limit at $t$ is strictly positive almost surely.
Since $P_G(t) > 0$ for every $G$, this also shows that $\bbP_n(\calE_n) \to 1$.
The second moment bound gives tightness of the random analytic functions $Y_n$ \cite[Section~2]{Shirai12}.
As we show in \Cref{lem:holomorphic-cycle-convergence}, the joint distributions on the real interval determine the limiting law.
More precisely, let $C_\iota$ be independent Poisson random variables with means $\mu_\iota = d^\iota/(2\iota)$ and write $\delta_\iota(z) = (q - 1)z^\iota$.
The limiting random analytic function is
\[
    W(z) = a(z) \prod_{\iota \ge 3} \ab(\ab(1 + \delta_\iota(z))^{C_\iota} \e^{-\mu_\iota \delta_\iota(z)}),
    \qquad a(z) = \lim_{n \to \infty} \E[\bbP_n]{P_G(z)}.
\]
Here $1 + \delta_\iota(z)$ is exactly the contribution of a cycle of length $\iota$ computed above.
The exponential factor normalizes its random power to have mean one.
Since $d < d_\cond(q, w)$ implies $dt^2 < 1$, the series $\sum_{\iota \ge 3} \mu_\iota \abs{\delta_\iota(z)}^2$ converges in a neighborhood of $t$.
We show in \Cref{lem:analytic-cycle-limit} that the product converges locally uniformly and $W$ is almost surely nowhere zero in this neighborhood.
Taking the minimum modulus on a smaller closed disk gives local zero-freeness with high probability.

For proper colorings, $P_G(t_*)$ may vanish at $t_* = -1/(q - 1)$.
As in \cite{CWZ26}, we choose $\calE_n$ at a nearby positive temperature.
The uniform weighted tail bound \eqref{eq:coloring-weighted-edge-tail} and \Cref{lem:coloring-quantitative-truncation} allow us to keep this event fixed on a disk containing $t_*$.

\subsubsection*{Zero-freeness at the starting point}
We need a zero-free disk of constant radius around $w = 1$, or equivalently $z = 0$.
The radius $0.35/\Delta$ in \cite[Lemma~5.7]{CWZ26} tends to zero in probability on $\calG(n, d/n)$ as the maximum degree $\Delta$ grows.
In \Cref{lem:interpolation-product-point}, we bound the second absolute moment of the full polynomial $P_G$ on a disk whose radius depends only on $q$ and $d$.
For each fixed $k$, with high probability every subgraph with at most $k$ edges and minimum degree at least two is a disjoint union of cycles.
Since the contribution of any edge set with a leaf vanishes, short cycles again determine the limiting Taylor coefficients and give the required zero-freeness.
Coste \cite{Coste23} used a similar argument with directed cycles to study $\det(I-zA)$ for a matrix $A$ with independent $\mathrm{Bernoulli}(d/n)$ entries.

\begin{proof}[Proof of \Cref{thm:intro-zero-freeness}]
    Combining the local estimates along $[t, 0]$, we show in \Cref{lem:interpolation-zero-free-tube} that with high probability $P_G$ has no zeros in a fixed neighborhood of $[t, 0]$.
    The map $\zeta \mapsto (\zeta - 1)/(q - 1 + \zeta)$ sends $[w, 1]$ onto $[t, 0]$.
    By compactness, we can choose $r > 0$ such that the map is well defined and takes the closed $r$-neighborhood of $[w, 1]$ into this zero-free region.
    The result follows from \Cref{prop:partition-function-reformulation}.
\end{proof}

\subsubsection*{Computing the Taylor coefficients}
To interpolate, we map a disk of radius $R > 1$ centered at $0$ into the zero-free neighborhood of $[t, 0]$ by a polynomial $\psi$ with $\psi(0) = 0$ and $\psi(1) = t$.
The Taylor approximation of $\log P_G(\psi(z))$ at $z = 1$ only requires the first $k = O(\log(n/\eps))$ coefficients of $\log P_G$ at $0$.

Following Patel and Regts \cite{PR17}, we express the $j$-th coefficient as a sum over connected induced subgraphs on at most $j$ vertices.
Similar decompositions are used for the ferromagnetic Ising model \cite{LSS19} and more general partition functions \cite{YYZ22}.
On graphs of maximum degree $\Delta \ge 2$, the usual enumeration takes time $n \cdot \Delta^{O(k)}$ \cite{PR19}.
For $k = O(\log(n/\eps))$ this bound is polynomial in $n$ and $1/\eps$ for fixed $\Delta$, but it no longer gives a polynomial bound for $\calG(n, d/n)$.
Let $N_s(G)$ count the connected vertex sets of size $s$.
For $s \ge 2$, a union bound over spanning trees gives
\[
    \E{N_s(G)} \le \binom ns s^{s - 2} \ab(\frac{d}{n})^{s - 1} \le n \ab(\e(d + 1))^s.
\]
For $B > 2\e(d + 1)$, Markov's inequality and a union bound give $N_s(G) \le n^2 B^s$ simultaneously for all $s$ with high probability.
For each set of size $s \le k$, the sum over its subsets and their colorings has $(q + 1)^s$ terms.
Hence the total number of terms is at most $n^2 \sum_{s = 1}^k (B(q + 1))^s$, which is polynomial in $n$ and $1/\eps$.
We stop the enumeration as soon as the number of sets of size $s$ exceeds $n^2 B^s$.
This guarantees polynomial running time on every graph, and the same graph event ensures successful enumeration for every $\eps$ (\Cref{lem:interpolation-coefficient-oracle}).

\subsection{Discussion}
We conclude the introduction with two applications and a question on sampling.

\subsubsection*{The Ising antiferromagnet and the Viana--Bray model}
When $q = 2$, we can bound the second moment of $P_G$ directly.
The same argument applies when we assign independent uniform signs $J = (J_e)_{e \in E}$ to the edges, which gives the Viana--Bray model \cite{VB85} on a simple random graph.
For the Ising antiferromagnet, with high probability our FPTAS works simultaneously for all rational $w \in [w_*, 1]$ whenever $0 < w_* < 1$ and $d((1 - w_*)/(1 + w_*))^2 < 1$.
For the Viana--Bray model, the analogous guarantee holds for all rational inverse temperatures $\beta \in [-\beta_*, \beta_*]$ whenever $\beta_* > 0$ and $d \tanh^2 \beta_* < 1$.
We refer to \Cref{thm:applications-Ising-VB} for the precise statements.

For the Viana--Bray model, the partition function on a forest is $2^n(\cosh\beta)^m$, irrespective of the signs.
For the Poisson multigraph with mean degree $d$ and independent uniform signs, Guerra and Toninelli \cite[Theorem~4]{GT04} determined the limiting law of $\log Z_{G,J}^{\mathrm{VB}}(\beta) - n\log 2 - m\log\cosh\beta$ when $d\tanh^2\beta < 1$.

In the Sherrington--Kirkpatrick model, every pair of spins interacts, so enumerating all connected sets of logarithmic size would take quasipolynomial time.
Throughout the high-temperature phase, Bencs et al.~\cite{BHLLR26b} obtained a deterministic quasipolynomial-time approximation algorithm via zero-freeness.
Harbuzova, Lepsveridze, Majid, and Moitra \cite{HLMM26} used color coding to compute the approximation in polynomial time.
Schmidhuber and Zlokapa \cite[Theorem~31]{SZ26} also gave a polynomial-time algorithm that estimates the log partition function and local thermal expectations to inverse polynomial additive error.

\subsubsection*{From approximate counting to sampling}
On random $\Delta$-regular bipartite graphs, Chen, Galanis, \v{S}tefankovi\v{c}, and Vigoda \cite{CGSV22} used the polymer method to give a randomized approximation scheme for counting proper colorings for even $q \ge 4$ and $\Delta \ge 100q\log q$.
More recently, Li, Liu, Wang, and Yang \cite[Theorems~1.1 and~1.2]{LLWY26} obtained an FPTAS for every fixed $q \ge 2$, $\Delta \ge 3$ and rational $w \in [0, 1]$.
They also showed that when $q \ge 3$ and $\Delta(1-w)>q$, the mixing time of the single-site Glauber dynamics is at least exponential in $n$ with high probability.

On random $\Delta$-regular graphs, Galanis, \v{S}tefankovi\v{c}, and Zhang \cite[Theorem~1.6 and Corollary~1.8]{GSZ26} gave a simulated annealing algorithm for the Potts antiferromagnet at inverse temperatures strictly below the reconstruction threshold on the $\Delta$-regular tree.
For sufficiently large $\Delta$ and $q \ge \Delta/\log\Delta$, the same algorithm also samples nearly uniform proper $q$-colorings.
With high probability over the graph, it achieves total variation error $n^{-\omega(1)}$ in time $n^2(\log n)^{O(1)}$.

What can we say about sampling on $\calG(n, d/n)$?
For sufficiently large $d$ and every fixed integer $q \ge d/\log d$, Galanis and Zhang \cite[Theorem~1.1]{GZ26} gave a randomized algorithm that inserts the edges in a random order and repairs the coloring locally.
With high probability over $G$, the algorithm runs in expected time at most $n^{8/5}$ and outputs a proper $q$-coloring whose distribution is within $n^{-\omega(1)}$ of the uniform distribution in total variation distance.
For comparison, \Cref{cor:counting-colorings} gives an FPTAS for counting proper colorings with as few as $(1 + \eta)d/(2\log d)$ colors for any fixed $\eta > 0$ and sufficiently large $d$.

A standard way of sampling a proper coloring is to color the vertices one by one according to their conditional marginals.
To implement this procedure via approximate counting, we need to count the extensions of a partial coloring.
Even fixing the color of one vertex removes this color from the lists of all its neighbors.
Our zero-freeness result concerns the original partition function, and it is unclear how to extend it to the resulting list-coloring instances.
This raises the following question.
\begin{center}
    \itshape
    Is there a fully polynomial-time almost uniform sampler for proper $q$-colorings\\
    of $\calG(n, d/n)$ whenever $d < d_\cond(q, 0)$?
\end{center}

\subsection{Organization of this paper}
\Cref{sec:preparation} introduces the notation and preliminaries.
In \Cref{sec:statistical-physics-benchmark,sec:concentration}, we review the condensation threshold and establish concentration of the overlap in the planted model.
\Cref{sec:local-moment,sec:zero-freeness} establish the local moment estimates and zero-freeness at positive temperature.
We handle proper colorings in \Cref{sec:proper-coloring} and prove \Cref{thm:counting-condensation} in \Cref{sec:polynomial-interpolation}.
Finally, \Cref{sec:applications} gives the applications to the Ising antiferromagnet and the Viana--Bray model.

\subsection*{AI disclosure}
The proofs and analysis in this work were provided by large language models including several versions of ChatGPT and Gemini models with its corresponding harness.
The second and the third authors presented a weaker version of \Cref{thm:counting-condensation}, applications to the Ising and Viana--Bray models and related results in a
\href{https://raw.githubusercontent.com/KeShih/keshih.github.io/b40badb0b83c0dd82053d30ec92ce1b157c4fbd1/static/files/papers/er-zero-freeness.pdf}{manuscript} on a personal website, and extended the result to the regime below condensation in Appendix~C of that manuscript.
The first and the last authors independently obtained the result for Potts antiferromagnets in the same regime through several interactions concerning \cite{CWZ26}.
The four authors then decided to combine their projects and provide a formal and detailed analysis of \Cref{thm:counting-condensation}.
Large language models also assisted in writing this paper.
The authors take full responsibility for its contents.

\section{Preparations and Setup} \label{sec:preparation}

We first introduce the notation and preliminary results used in our analysis.

\subsection{Notation and preliminaries}
Let $\mathbb C$, $\mathbb R$, $\mathbb R_{> 0}$ and $\mathbb N$ denote the sets of complex numbers, real numbers, positive real numbers and natural numbers, respectively.
For a natural number $n \in \mathbb N$, denote by $[n]$ the set $\set{1, \ldots, n}$.
We use $\e$ to denote the base of the natural logarithm and $\log_a$ to denote the logarithm to base $a > 0$, $a \ne 1$.
When $a = \e$, we simply write $\log$.

\subsubsection*{Linear algebra}
Given a vector $\vecx \in \mathbb R^d$, we use $\vecx_i$ or $\vecx(i)$ to denote its $i$-th coordinate.
Similarly, for a matrix $A \in \mathbb R^{d \times d}$, we use $A_{a, b}$ or $A(a, b)$ to denote its $(a, b)$-th entry.
Let $\vecx^\top$ and $A^\top$ be the transposes of $\vecx$ and $A$, respectively.
We use $\one_d$ to denote the all-ones vector of dimension $d$ and $\bfI_d$ to denote the $d \times d$ identity matrix.
When the dimension is clear from the context, we omit the subscript.

For $\vecx \in \mathbb R^d$ and $1 \le p < \infty$, define the $p$-norm of $\vecx$ by
\[
    \norm{\vecx}_p \defeq \ab(\sum_{i = 1}^d \abs{\vecx_i}^p)^{1/p}.
\]
For a matrix $A \in \mathbb R^{d \times d}$, the \emph{Frobenius norm} of $A$ is defined as
\[
    \normF{A} \defeq \sqrt{\sum_{a = 1}^d \sum_{b = 1}^d A_{a, b}^2}.
\]

\subsubsection*{Probability theory}
We use $\delta_{\vecx}$ to denote the point mass at $\vecx$.
For a random variable $X$, we use $\Law(X)$ to denote its law.
For an event $\calE$ in a sample space $\Omega$, we use $\calE^c$ to denote its complement $\Omega \setminus \calE$.
The indicator function of $\calE$ is denoted by $\id{\calE}$.

For two probability measures $\mu$ and $\nu$ on the same measurable space, we say that $\mu$ is \emph{absolutely continuous} with respect to $\nu$, written $\mu \ll \nu$, if $\nu(\calE) = 0$ implies $\mu(\calE) = 0$ for every event $\calE$.
In this case, the Radon--Nikodym derivative $\d\mu/\d\nu$ is the density of $\mu$ with respect to $\nu$.

We use Freedman's inequality for martingales \cite{Freedman75} in the following form \cite{Tropp11}.
\begin{lemma}[Freedman's inequality] \label{lem:Freedman-inequality}
    Let $\set{(Z_i, \calF_i)}$ be a martingale with bounded increments, that is to say,
    \[
        \abs{Z_i - Z_{i - 1}} \le B \qquad \text{almost surely}.
    \]
    Set
    \[
        V_n \defeq \sum_{i = 1}^n \E{(Z_i - Z_{i - 1})^2 \mid \calF_{i - 1}}.
    \]
    Then for every $t, v > 0$, it holds that
    \[
        \Pr{\abs{Z_n - Z_0} \ge t, V_n \le v} \le 2\exp\ab(-\frac{t^2}{2(v + Bt/3)}).
    \]
\end{lemma}

\subsubsection*{Information theory}
For two probability measures $\mu$ and $\nu$ on $\Omega$ with $\mu \ll \nu$, the \emph{Kullback--Leibler divergence} of $\mu$ from $\nu$ is defined by
\[
    \KL{\mu}{\nu} \defeq \int_\Omega \log\ab(\frac{\d\mu}{\d\nu}(x)) \d\mu(x).
\]
If $\mu \not\ll \nu$, we set $\KL{\mu}{\nu} = +\infty$.
Let $(X, Y)$ be a pair of random variables over the space $\Omega_X \times \Omega_Y$.
Their \emph{mutual information} is defined by
\[
    \sfI(X; Y) = \KL{\Law(X, Y)}{\Law(X) \otimes \Law(Y)}.
\]

\subsubsection*{Complex analysis}
We record the complex-analytic tools used for the functional limits in \Cref{sec:zero-freeness,sec:proper-coloring} and the logarithmic interpolation in \Cref{sec:polynomial-interpolation}.
A \emph{domain} $U \subset \mathbb C$ is a nonempty connected open set, and $\Hol(U)$ denotes the space of holomorphic functions on $U$.
For $r > 0$, write $D(c, r)=\set{z \in \mathbb C\;:\;\abs{z - c} < r}$ for the open disk of radius $r$ centered at $c$.
We write $K \Subset U$ when $K$ is a compact subset of $U$.
\emph{Locally uniform convergence} means uniform convergence on every $K \Subset U$.

We first state Cauchy's integral formula for a disk.
See \cite[Chapter 2, Theorems 4.1 and 4.4 and Corollaries 4.2--4.3]{SS03} for details.
\begin{theorem}[Cauchy's formula and estimates] \label{thm:prelim-cauchy}
    Let $f \in \Hol(U)$ and $\overline{D(c, R)} \subset U$.
    For every integer $m \ge 0$ and $z \in D(c, R)$,
    \[
        f^{(m)}(z) = \frac{m!}{2 \pi \i} \int_{\abs{\zeta - c} = R} \frac{f(\zeta)}{(\zeta - z)^{m + 1}} \d\zeta
    \]
    where the circle is oriented counterclockwise.
    In particular,
    \[
        \abs{f^{(m)}(c)} \le \frac{m!}{R^m} \max_{\abs{\zeta - c} = R} \abs{f(\zeta)}.
    \]
    If $f$ is holomorphic on $D(c,R)$, then $f(z) = \sum_{m \ge 0} f^{(m)}(c)(z - c)^m/m!$ with uniform convergence on every closed disk $\overline{D(c, r)}, r < R$.
\end{theorem}

Next, we recall two facts about locally uniform limits and uniqueness of holomorphic functions.
\begin{theorem}[Locally uniform limits and uniqueness] \label{thm:prelim-holomorphic-limits}
    Let $U$ be a domain.
    \begin{itemize}
        \item If $f_n \in \Hol(U)$ converges locally uniformly to $f$, then $f \in \Hol(U)$ and for every fixed $m \ge 0$, $f_n^{(m)} \to f^{(m)}$ locally uniformly.
        In particular, a series $\sum_j g_j$ of holomorphic functions defines a holomorphic function if
        \[
            \forall K \Subset U, \quad \sum_j \sup_K \abs{g_j} < \infty.
        \]
        
        \item If $f, g \in \Hol(U)$ agree on a set having an accumulation point in $U$, then $f = g$ on $U$.
    \end{itemize}
\end{theorem}
The first part concerns locally uniform convergence of holomorphic functions and their derivatives \cite[Chapter 2, Theorems 5.2--5.3]{SS03}.
The second part is the identity theorem \cite[Chapter 2, Theorem 4.8 and Corollary 4.9]{SS03}.
An immediate consequence of \Cref{thm:prelim-holomorphic-limits} is that point evaluations and Taylor coefficients are continuous functionals on $\Hol(U)$ in the locally uniform topology.
For random holomorphic functions, identifying the law from joint distributions of point evaluations also requires a measurable reconstruction argument.
We give that argument in \Cref{lem:holomorphic-cycle-convergence}.

The following technical lemma bounds the area mean of a holomorphic function.
\begin{lemma} \label{lem:prelim-area-mean}
    Let $f \in \Hol(U)$ and $\overline{D(z, r)} \subset U$, and let $A$ denote planar Lebesgue measure.
    Then
    \[
        \abs{f(z)}^2 \le \frac{1}{\pi r^2} \int_{D(z, r)}\abs{f(u)}^2 \d A(u).
    \]
    Consequently, if $K \Subset U, \eps > 0$ and its closed $\eps$-neighborhood $K^\eps \defeq \set{u \;:\; \dist(u, K) \le \eps}$ is contained in $U$, then
    \begin{equation} \label{eq:prelim-area-supremum}
        \sup_{z \in K} \abs{f(z)}^2 \le \frac{1}{\pi \eps^2} \int_{K^\eps} \abs{f(u)}^2 \d A(u).
    \end{equation}
\end{lemma}
\begin{proof}
    Expand $f(z + u) = \sum_{j \ge 0} b_j u^j$.
    Orthogonality on circles gives that
    \[
        \frac{1}{2\pi} \int_0^{2\pi} \abs{f(z + s \e^{\i\theta})}^2 \d\theta = \sum_{j \ge 0} \abs{b_j}^2 s^{2j} \ge \abs{b_0}^2 = \abs{f(z)}^2.
    \]
    Integrating against $2s \d{s}/r^2$ for $0 < s < r$ proves the first inequality.
    The second inequality is the $p = 2$ case of \cite[Lemma 2.6]{Shirai12}.
    In fact, for each $z \in K$, the disk $D(z, \eps)$ lies entirely in $K^\eps$ and therefore \eqref{eq:prelim-area-supremum} holds immediately.
\end{proof}

Now we equip $\Hol(U)$ with the locally uniform topology and its Borel $\sigma$-field.
Choose nonempty compact sets $K_j \Subset U$ with $K_j \subset \mathrm{int} K_{j + 1}$ and $\bigcup_j K_j = U$.
Such a sequence is a \emph{compact exhaustion} and every compact subset of $U$ is contained in some $K_j$.
A compatible complete metric is
\[
    d_U(f, g) = \sum_{j \ge 1}2^{-j} \min\set{1, \sup_{z \in K_j}\abs{f(z) - g(z)}}.
\]
This space is separable and hence Polish \cite[Section 2]{Shirai12}.
Here a random holomorphic function means a measurable random element of this space.

We use Montel's theorem in the following form \cite[Chapter 8, Theorem 3.3]{SS03}.
\begin{theorem}[Montel's theorem]\label{thm:prelim-montel}
    A family $\calF \subset \Hol(U)$ satisfying
    \[
        \forall K \Subset U, \quad \sup_{f \in \calF} \sup_{z \in K} \abs{f(z)} < \infty
    \]
    is relatively compact in the locally uniform topology: every sequence in $\calF$ has a subsequence converging locally uniformly to a holomorphic function.
    If $\mathcal F$ is additionally closed in this topology, then it is compact.
\end{theorem}

The following corollary gives a tightness criterion in $\Hol(U)$ in terms of local second moments.
We include the proof for completeness. See also \cite[Proposition 2.5]{Shirai12}.
\begin{corollary}[Tightness from local second moments] \label{cor:prelim-holomorphic-tightness}
    Let $F_n$ be random holomorphic functions on $U$, possibly defined on different probability spaces. Their laws are tight in $\Hol(U)$ provided that for every $K \Subset U$,
    \[
        \sup_n \sup_{z \in K} \E{\abs{F_n(z)}^2} < \infty.
    \]
\end{corollary}
\begin{proof}
    \Cref{lem:prelim-area-mean} together with Tonelli's theorem implies $B_j \defeq \sup_n\E{\sup_{K_j} \abs{F_n}^2} < \infty$ on each member of a compact exhaustion.
    Given $\eta > 0$, choose $M_j > 0$ with $B_j/M_j^2 \le \eta 2^{-j}$.
    By \Cref{thm:prelim-montel}, the closed set
    \[
        \calH_\eta = \set{f \in \Hol(U) \;:\; \sup_{K_j} \abs{f} \le M_j \text{ for every } j \ge 1}
    \]
    is compact.
    By Markov's inequality and then the union bound, $\Pr{F_n \notin \calH_\eta} \le \eta$ for every $n$, which leads to tightness.
\end{proof}

We next recall the existence of a holomorphic logarithm \cite[Chapter 3, Theorem 6.2]{SS03}.
\begin{theorem}[A normalized holomorphic logarithm] \label{thm:prelim-holomorphic-log}
    Let $U$ be a simply connected domain and $f \in \Hol(U)$ be nowhere zero.
    Given $c \in U$ and $b \in \mathbb C$ with $\e^b = f(c)$, there is a unique $\ell \in \Hol(U)$ such that $\e^{\ell(z)} = f(z)$ on $U$ and $\ell(c) = b$.
    Moreover,
    \[
        \ell(z) = b + \int_c^z \frac{f'(u)}{f(u)} \d{u},
    \]
    where the integral along a piecewise smooth path in $U$ is independent of the chosen path.
\end{theorem}

We use the branch of $\log v$ on $\Re v > 0$ which is real for $v > 0$ and define powers using that branch when needed.
In particular, the branch of $\log(1 + u)$ vanishing at $u = 0$ satisfies
\begin{equation} \label{eq:prelim-log-remainder}
    \forall \abs{u} \le \kappa < 1, \quad \log(1 + u) = \sum_{j \ge 1} \frac{(-1)^{j + 1} u^j}{j}, \qquad \abs{\log(1 + u) - u} \le \frac{\abs{u}^2}{2(1 - \kappa)}.
\end{equation}
The remainder bound follows by summing the absolute values of the terms of degree at least two. For a polynomial $Q$ with $Q(0) = 1$ and no zeros on a disk centered at zero, the theorem fixes the analytic branch
$\log Q(0) = 0$ used in \Cref{lem:interpolation-log-tail}.
The formal power series $\log Q$ used for coefficient computations is defined from $Q(0) = 1$ alone; on a zero-free disk it is the Taylor series of this analytic branch.

Lastly we investigate the minimum modulus on a compact set for holomorphic functions.
\begin{lemma}[Minimum modulus on a compact set] \label{lem:prelim-minimum-modulus}
    For a nonempty $K \Subset U$, define
    \[
        m_K(f) \defeq \min_{z \in K} \abs{f(z)}.
    \]
    For any continuous $f, g$ on $K$,
    \[
        \abs{m_K(f) - m_K(g)} \le \sup_{z \in K} \abs{f(z) - g(z)}.
    \]
    In particular, $m_K$ is continuous on $\Hol(U)$ and $m_K(f) > 0$ whenever $f$ has no zero on $K$.
    If $F_n \dlimit F$ in $\Hol(U)$ and $F$ is almost surely nowhere zero on $U$, then for every fixed nonempty $K \Subset U$,
    \[
        \Pr{F_n(z) \ne 0 \text{ for every } z \in K} \longrightarrow 1.
    \]
\end{lemma}
\begin{proof}
    Set $\delta = \sup_{z \in K} \abs{f(z) - g(z)}$.
    By the triangle inequality, for every $z \in K$,
    \begin{align*}
        \abs{f(z)} \ge \abs{g(z)} - \delta \ge m_K(g) - \delta.
    \end{align*}
    Therefore $m_K(f) - m_K(g) \ge -\delta$. Interchanging $f$ and $g$ gives the Lipschitz bound.
    Compactness gives a positive minimum for the modulus of a nonvanishing function.
    By the continuous mapping theorem \cite[Theorem 2.7]{Billingsley99},
    \[
        m_K(F_n) \dlimit m_K(F).
    \]
    By \cite[Theorem 2.1]{Billingsley99}, the closed-set form of Portmanteau gives
    \[
        \limsup_{n \to \infty} \Pr{m_K(F_n) = 0} \le \Pr{m_K(F) = 0} = 0.
    \]
    This proves the lemma since $m_K(F_n) = 0$ if and only if $F_n$ has a zero in $K$.
\end{proof}

\subsection{Parameters and reformulation}
For the analysis, we set
\[
    t \defeq -\frac{1 - w}{q - (1 - w)}, \qquad \xi \defeq \frac{q - (1 - w)}{q}, \qquad K_z(a, b) \defeq 1 + z(q \id{a = b} - 1).
\]
To analyze $Z_G(q, w)$, we introduce the polynomial
\[
    P_G(z) \defeq q^{-\abs V} \sum_{\sigma \in [q]^V} \prod_{\set{u, v} \in E} K_z(\sigma(u), \sigma(v)).
\]
When $P_G(t) > 0$, the corresponding Gibbs distribution is given by
\[
    \forall \sigma \in [q]^V, \quad \mu(\sigma) = \mu_{G, t}(\sigma) \defeq \frac{q^{-\abs V} \prod_{\set{u, v} \in E} K_t(\sigma(u), \sigma(v))}{P_G(t)}.
\]
\begin{proposition} \label{prop:partition-function-reformulation}
    For the polynomial $P_G(z)$, it holds that $\deg(P_G) \le \abs E$, $P_G(0) = 1$ and
    \[
        Z_G(q, w) = q^{\abs V} \xi^{\abs E} P_G(t).
    \]
\end{proposition}
\begin{proof}
    By definition, $P_G$ is a polynomial in $z$ of degree at most $\abs E$ and $P_G(0) = 1$.
    To show the identity, direct calculation gives that
    \[
    \begin{aligned}
        q^{\abs V} \xi^{\abs E} P_G(t) &= \sum_{\sigma \in [q]^V} \prod_{\set{u, v} \in E} \xi K_t(\sigma(u), \sigma(v)) \\
        &= \sum_{\sigma \in [q]^V} \prod_{\set{u, v} \in E} \frac{q - (1 - w)}{q} \ab(1 - \frac{1 - w}{q - (1 - w)} \ab(q \id{\sigma(u) = \sigma(v)} - 1)) \\
        &= \sum_{\sigma \in [q]^V} \prod_{\set{u, v} \in E} \ab(1 - (1 - w) \id{\sigma(u) = \sigma(v)}) \\
        &= \sum_{\sigma \in [q]^V} w^{H_G(\sigma)}
    \end{aligned}
    \]
    by the identity $1 - (1 - w) \id{\calE} = w^{\id{\calE}}$.
\end{proof}

\subsubsection*{Standing assumption}
From \Cref{sec:statistical-physics-benchmark} through \Cref{sec:zero-freeness}, we assume that $0 < w < 1$.
When $w = 1$, the algorithm simply outputs $Z_G(q, 1) = q^{\abs V}$.
We handle proper colorings ($w = 0$) in \Cref{sec:proper-coloring}.

\section{Benchmarks from Statistical Physics: Bethe Free Energy and Planted Models} \label{sec:statistical-physics-benchmark}

In this section, we recall the benchmarks from statistical physics for general Potts antiferromagnets on \Erdos-\Renyi random graphs $\calG(n, d/n)$ obtained by the \emph{cavity method} in \cite{COEJKK18,COKPZ18}.

\subsection{The Poisson Bethe functional}
Let $\vecu = (1/q, \ldots, 1/q) \in \mathbb R^q$ and let $\scrP_{\vecu}$ be the set of probability laws on the probability simplex $\Delta_q$ with mean $\vecu$.
Moreover, let $\Lambda(x) = x\log x$ on $[0, \infty)$ with the convention $\Lambda(0) = 0$.
For every $\pi \in \scrP_{\vecu}$, we independently sample $\mu_i \sim \pi$ for $i = 1, 2, \ldots$ and sample $D \sim \Poisson(d)$.
Define
\[
\begin{aligned}
    g_a(\mu) &= \sum_{b \in [q]} K_t(a, b) \mu(b) = 1 + qt(\mu(a) - 1/q), \\
    V_k &= q^{-1} \sum_{a \in [q]} \prod_{i = 1}^k g_a(\mu_i), \\
    E_{i, j} &= \sum_{a, b \in [q]} \mu_i(a) K_t(a, b) \mu_j(b) = 1 + qt \inner{\mu_i - \vecu}{\mu_j - \vecu}.
\end{aligned}
\]
Furthermore, define the \emph{Poisson Bethe functional} $\calB_{d, t}(\pi)$ as
\[
    \calB_{d, t}(\pi) \defeq F_\pi(d) - \frac{d}{2} \E{\Lambda(E_{1, 2})}, \qquad \text{where} \qquad F_\pi(d) = \E{\Lambda(V_D)}.
\]
It is clear that $\calB_{d, t}(\pi)$ vanishes at the point $\pi = \delta_{\vecu}$.
The \emph{condensation threshold} is given in \cite{COEJKK18,COKPZ18} in terms of $\calB_{d, t}(\pi)$ as
\[
    d_\cond(q, w) \defeq \inf \set{d > 0 \;\colon\; \sup_{\pi \in \scrP_{\vecu}} \calB_{d, t}(\pi) > 0}.
\]
It was shown in \cite{COEJKK18,COKPZ18} that $d_\cond(q, w) t^2 \le 1$ when $t \neq 0$.

We state here the following properties of the parameters and functionals.
\begin{proposition} \label{prop:Bethe-property}
    For $t \neq 0$ and $\pi \neq \delta_{\vecu}$, the function $F_\pi(d)$ is strictly convex on $[0, \infty)$ and $F_\pi(d)/d$ is strictly increasing for $d > 0$.
    Consequently, if $0 < d < d' < d_\cond(q, w)$, then
    \[
        \forall \pi \neq \delta_{\vecu}, \quad \calB_{d, t}(\pi) < 0.
    \]
\end{proposition}
\begin{proof}
    Pick $A$ uniformly from $[q]$.
    Conditional on $A = a$, let $Y_i \in \Delta_q$ be sampled independently with density $g_a$ relative to $\pi$.
    The law of $Y_i$ is well defined since $g_a(\mu) \ge 0$ for every $\mu$ and
    \[
        \int_{\Delta_q} g_a(\mu) \pi(\d{\mu}) = 1 + qt\ab(\frac{1}{q} - \frac{1}{q}) = 1.
    \]
    Additionally, every $Y_i$ has marginal $\pi$ and the density of $(Y_1, \ldots, Y_k)$ relative to $\pi^{\otimes k}$ is $V_k$.
    Therefore, for $f_k = \E{\Lambda(V_k)}$, the following identity holds:
    \[
        f_k = \KL{\Law(Y_1, \ldots, Y_k)}{\pi^{\otimes k}} = k \sfI(A; Y_1) - \sfI(A; Y_1, \ldots, Y_k).
    \]
    Therefore, $0 \le f_k \le k \log q$.
    The first difference is $f_{k+1}-f_k=\sfI(Y_{k+1};Y_1,\ldots,Y_k)$.
    Hence,
    \[
        f_{k + 2} - 2f_{k + 1} + f_k = \sfI(Y_{k + 2}; Y_{k + 1} \;|\; Y_1, \ldots, Y_k) \ge 0.
    \]
    Now we turn to the function $F_\pi(d)$.
    Taking its second derivative, we obtain that
    \[
    \begin{aligned}
        F_\pi''(d) &= \E{f_{D + 2} - 2f_{D + 1} + f_D}  \\
        &= \sum_{k = 0}^\infty \Pr{D = k} \ab(f_{k + 2} - 2f_{k + 1} + f_k) \\
        &\ge \Pr{D = 0} (f_2 - 2f_1 + f_0).
    \end{aligned}
    \]
    By definition, $f_0 = f_1 = 0$ and therefore $F_\pi''(d) \ge \e^{-d} f_2$.
    When $\pi \neq \delta_{\vecu}$, we calculate
    \[
        V_2 = 1 + qt^2 \inner{\mu_1 - \vecu}{\mu_2 - \vecu}.
    \]
    Then the covariance matrix of $\pi$ is non-zero and
    \[
        \E{\inner{\mu_1 - \vecu}{\mu_2 - \vecu}^2} = \tr(\Cov{\pi}^2) > 0.
    \]
    By strict convexity of $\Lambda$ and $\E{V_2} = 1$, we obtain that $f_2 > 0$ and thus $F_\pi(d)$ is strictly convex.
    To show $F_\pi(d)/d$ is strictly increasing on $(0, \infty)$, for $t \neq 0$ and $\pi \neq \delta_{\vecu}$, take $0 < d < d'$.
    Then by strict convexity of $F_\pi(d)$,
    \[
        F_\pi(d) < \ab(1 - \frac{d}{d'}) F_\pi(0) + \frac{d}{d'} F_\pi(d').
    \]
    Since $F_\pi(0) = 0$, it directly gives that
    \[
        \frac{F_\pi(d)}{d} < \frac{F_\pi(d')}{d'}.
    \]
    For the last argument, for $0 < d < d' < d_\cond(q, w)$,
    \[
        \frac{\calB_{d, t}(\pi)}{d} = \frac{F_\pi(d)}{d} - \frac{1}{2} \E{\Lambda(E_{1, 2})} < \frac{\calB_{d', t}(\pi)}{d'} \le 0.
    \]
    At $d=0$, $\calB_{0,t}(\pi)=0$; the asserted strict negativity concerns $d>0$.
    This proves the proposition.
\end{proof}

Now we focus on the space $\scrP_{\vecu}$.
The following lemma shows compactness of $\scrP_{\vecu}$ and thus provides variational gaps of Bethe functionals for non-uniform laws in $\scrP_{\vecu}$.
\begin{lemma} \label{lem:space-property}
    Fix $t \neq 0$ and $0 < d < d' < d_\cond(q, w)$.
    The space $\scrP_{\vecu}$ is compact under the weak topology and for each $r \ge 0$, the maps $\pi \mapsto F_\pi(r)$ and $\pi \mapsto \calB_{r, t}(\pi)$ are continuous.
    Put $v(\pi) = \E[\pi]{\norm{\mu - \vecu}_2^2}$ and
    \[
        \kappa \defeq \frac{d(d' - d)\e^{-d'} q^2 t^4}{4\ab(1 + (q - 1)t^2)(q - 1)} > 0.
    \]
    Then $\calB_{d, t}(\pi) \le -\kappa v(\pi)^2$ for every $\pi \in \scrP_{\vecu}$.
    In particular, for every non-empty weakly closed set $K \subseteq \scrP_{\vecu}$ with $\delta_{\vecu} \notin K$, $\sup_{\pi \in K} \calB_{d, t}(\pi) < 0$.
\end{lemma}
\begin{proof}
    For compactness, observe that $\Delta_q$ is compact.
    Therefore $\scrP(\Delta_q)$, which denotes the space of all Borel probability measures on $\Delta_q$, is weakly compact.
    On the other hand, each coordinate map $\mu \mapsto \mu(a)$ is continuous.
    Therefore $\scrP_{\vecu}$ is closed under the weak topology.
    Hence we conclude that $\scrP_{\vecu}$ is compact.

    For fixed $k$, weak convergence of $\pi$ implies the weak convergence of $\pi^{\otimes k}$.
    Therefore the integral $f_k = \E{\Lambda(V_k)}$ is continuous.
    By the fact that $0 < g_a(\mu) < 2$, it holds that $V_k \le 2^k$ and therefore $\abs{\Lambda(V_k)} \le (k + 1)2^k$.
    Recall that
    \[
        F_\pi(r) = \sum_{k = 0}^\infty \e^{-r} \frac{r^k}{k!} \E[\pi^{\otimes k}]{\Lambda(V_k)}.
    \]
    Since
    \[
        \sum_{k = 0}^\infty \e^{-r} \frac{r^k}{k!} (k + 1) 2^k = (1 + 2r) \e^r < \infty,
    \]
    $F_\pi(r)$ converges uniformly in $\pi$ and therefore the two functionals $F_\pi(r)$ and $\calB_{r, t}(\pi)$ are continuous.
    
    To show the variational gap, set $M = 1 + (q - 1)t^2$ and $\Sigma = \Cov{\pi}$.
    Apply Taylor's theorem together with $V_2 \le M, \E{V_2} = 1$ and $\Lambda''(x) \ge 1/M$ on $(0, M]$, and we obtain
    \[
        f_2 \ge \frac{\E{(V_2 - 1)^2}}{2M} = \frac{q^2 t^4}{2M} \tr(\Sigma^2) \ge \frac{q^2 t^4 v(\pi)^2}{2M(q - 1)}.
    \]
    By \Cref{prop:Bethe-property}, $F_\pi''(r) \ge \e^{-r} f_2$ and $F_\pi(0) = 0$.
    Thus for $0 < r \le d'$,
    \[
        \ab(\frac{F_\pi(r)}{r})' = \frac{1}{r^2} \int_0^r x F_\pi''(x) \d{x} \ge \frac{\e^{-d'} f_2}{2}.
    \]
    Integrating from $d$ to $d'$, we obtain
    \[
        \frac{\calB_{d', t}(\pi)}{d'} - \frac{\calB_{d, t}(\pi)}{d} = \frac{F_\pi(d')}{d'} - \frac{F_\pi(d)}{d} \ge \frac{(d' - d) \e^{-d'}}{2} f_2.
    \]
    The assumption $d' < d_\cond(q, w)$ gives that $\calB_{d', t}(\pi) \le 0$.
    Putting these bounds together,
    \[
        \calB_{d, t}(\pi) \le -\frac{d(d' - d) \e^{-d'}}{2} f_2 \le -\kappa v(\pi)^2.
    \]
    Finally, for every non-empty weakly closed set $K \subseteq \scrP_{\vecu}$ with $\delta_{\vecu} \notin K$, compactness gives that $\eps_K \defeq \inf_{\pi \in K} v(\pi) > 0$, and thus $\sup_{\pi \in K} \calB_{d, t}(\pi) \le -\kappa \eps_K^2 < 0$.
\end{proof}

\subsection{Planting and noisy observations}
Fix $\eps_0 = 1/2$ and set
\[
    f_b(a) = \eps_0 + (1 - \eps_0) q \id{a = b}.
\]
Consider the stochastic channel $C$ defined as $C_{ab} = f_b(a)/q$ for every $a, b \in [q]$.
It is clear to see that $C$ has eigenvalue $1$ on constants and $\theta = 1 - \eps_0 = 1/2$ on their orthogonal complement.

\subsubsection{Null and planted laws} \label{subsubsec:planted-law}
For a binomial graph law $\mathbb P_n$, let $a_n(t) = \E[\mathbb P_n]{P_G(t)}$.
The joint planted law is defined by
\[
    \mathbb Q_{n, t}(G, \sigma) = \frac{\mathbb P_n(G) q^{-n} \prod_{\set{u, v} \in E} K_t(\sigma(u), \sigma(v))}{a_n(t)}.
\]
Observe that the graph marginal has density $P_G(t)/a_n(t)$ and the conditional law of $\sigma$ given $G$ is the Gibbs distribution $\mu_{G, t}$.

Now we place $N_v \sim \Poisson(s)$ observations at each vertex $v$, independently across vertices.
The total number of observations is
\[
    N = \sum_{v \in V} N_v \sim \Poisson(ns).
\]
Conditional on $\sigma$, for each observation, we independently generate a label at $v$ with law $C_{\sigma(v), \cdot}$.
Then with positions $\calI = (I_1, \ldots, I_N)$ and labels $\vecB = (B_1, \ldots, B_N)$, let
\[
    L_{G, \calI}(\vecB) \defeq \E[\tau \sim \mu_{G, t}]{\prod_{j = 1}^N f_{B_j}(\tau_{I_j})}, \qquad \ell = \log L_{G, \calI}(\vecB).
\]
Fix $G, \calI$, and a possible outcome $\vecb = (b_1, \ldots, b_N)$.
Conditional independence provides that
\[
    \Pr{\vecB = \vecb \mid G, \sigma, \calI} = \prod_{j = 1}^N C_{\sigma_{I_j}, b_j}.
\]
Therefore by the law of total expectation,
\[
\begin{aligned}
    Q_{G, \calI}(\vecb) &\defeq \Pr{\vecB = \vecb \mid G, \calI} \\
    &= \E[\tau \sim \mu_{G, t}]{\prod_{j = 1}^N C_{\tau_{I_j}, b_j}} \\
    &= q^{-N} L_{G, \calI}(\vecb).
\end{aligned}
\]
Hence, conditional on $G$ and $\calI$, we can view $L_{G, \calI}$ as the likelihood ratio of the observed labels relative to independent uniform labels and obtain that
\[
    \E[\text{planted law}]{\ell \mid G, \calI} = \sum_{\vecb} Q_{G, \calI}(\vecb) \log \frac{Q_{G, \calI}(\vecb)}{q^{-N}} = \KL{Q_{G, \calI}}{U_\calI} \ge 0
\]
where $U_\calI$ is the law of independent uniform labels, meaning that $\E{\ell} \ge 0$.
For simplicity, we use $\bbQ_\bin$ to denote the planted law $\bbQ_{n, t}$ together with all observations.

\subsubsection{The noisy variational input}
In this part, we show how to put the noisy Potts observations into the framework of the positive-weight theorem of \cite{COKPZ18}.
First, we fix $d > 0$, $s \ge 0$ and $-1/(q - 1) < t < 0$ and write $\lambda = d + 2s$.

\subsubsection*{\textbf{The reference factor model}}
There are $n$ variable vertices with $q$ spins on each vertex.
Let $\bbP_{\src}$ be the following probability law on factor graphs.
First draw $M \sim \Poisson(\lambda n/2)$.
Then we draw $M$ independent factors conditional on the revealed value of $M$.
Each factor has independent uniform ordered endpoints in $[n] \times [n]$ and a weight function sampled from the finite law:
\[
    \begin{array}{c|c|c}
        \text{type} & \text{scaled weight at colors }(a,c) & \text{probability} \\ \hline
        \text{Potts} & \widehat K_t(a, c) = K_t(a, c)/q & d/\lambda \\
        \text{observation with label }b \in [q] & \widehat\psi_b(a, c) = f_b(a)/q & 2s/(q\lambda).
    \end{array}
\]
Under the reference law, the label of an observation factor is uniform. Its first endpoint is the observed vertex and the second is a dummy endpoint whose color does not enter the weight.

We mark here that Poisson splitting gives independent counts of Potts and observation factors, that is to say,
\[
    m \sim \Poisson(dn/2), \qquad N \sim \Poisson(sn), \qquad M = m + N.
\]
Let $G$ be the multigraph formed by Potts factors and write $\calI = (I_1, \ldots, I_N)$ and $\vecB = (B_1, \ldots, B_N)$ for the active observation endpoints and their labels.
We mention here that in $G$, loops and repeated edges are allowed, and therefore this reference law is actually different from the planted law.
Despite this difference, we will study this reference model and compare the two laws in \Cref{sec:concentration}.

Now for a realized factor graph $F$ with scaled factors $\widehat \psi_\alpha$ and ordered endpoints $(U_\alpha, V_\alpha)$, define the \emph{source partition function} as
\[
\begin{aligned}
    Z_\src(F) &= \sum_{\sigma \in [q]^n} \prod_{\alpha = 1}^M \widehat \psi_\alpha(\sigma(U_\alpha), \sigma(V_\alpha)) \\
    &= q^{-M} \sum_{\sigma \in [q]^n} \prod_{\set{u, v} \in E(G)} K_t(\sigma(u), \sigma(v)) \prod_{j = 1}^N f_{B_j}(\sigma(I_j)).
\end{aligned}
\]
Therefore we put
\[
\begin{aligned}
    \calZ(F) &= q^{M - n} Z_\src(F) \\
    &= q^{-n} \sum_{\sigma \in [q]^n} \prod_{\set{u, v} \in E(G)} K_t(\sigma(u), \sigma(v)) \prod_{j = 1}^N f_{B_j}(\sigma(I_j)) \\
    &= P_G(t) L_{G, \calI}(\vecB)
\end{aligned}
\]
and in particular, $\log \calZ = \log P_G(t) + \ell$.

We first sample $M$ and then tilt the factor graph law conditional on that count.
Denote this law by $\bbQ_\cnt$, so that
\[
    \frac{\d\bbQ_\cnt(\cdot \;|\; M = m_0)}{\d\bbP_\src(\cdot \;|\; M = m_0)}(F) = \frac{Z_\src(F)}{\E[\bbP_\src]{Z_\src \;|\; M = m_0}}.
\]
Its marginal law of $M$ remains $\Poisson(\lambda n/2)$.
Note that conditional on $M$, the same tilt is obtained using $\calZ$ instead of $Z_\src$.
For every factor instance $F$, the global tilt $\bbQ_\gbl$ is defined by
\[
    \frac{\d\bbQ_\gbl}{\d\bbP_\src}(F) = \frac{\calZ(F)}{\E[\bbP_\src]{\calZ}}.
\]

\subsubsection*{\textbf{Hypotheses and theorems from the cavity method}}
Now we explain the following main source theorem for the inference model and therefore for the planted model through the cavity method in \cite{COEJKK18,COKPZ18}.
Let $p_\fct$ be the displayed probability law on scaled factors and set
\[
    T_\psi(\mu, \nu) \defeq \sum_{a, c} \psi(a, c) \mu(a) \nu(c), \qquad \xi_\src \defeq q^{-2} \sum_{a, c} \E[\psi \sim p_\fct]{\psi(a, c)} = 1/q.
\]
Set $\alpha_* = d/\lambda$.
We verify the following three assumptions which were introduced in \cite{COKPZ18} to set up the information-theoretic method.
\begin{itemize}
    \item $\SYM$ (averaged symmetry).
    Since $q^{-1} \sum_b f_b(a) = 1$,
    \[
        \E[\psi \sim p_\fct]{\psi(a, c)} = \frac{\alpha_* K_t(a, c) + (1 - \alpha_*)}{q}
    \]
    and it is clear to see
    \[
        \forall a \in [q], \quad \sum_{c = 1}^q \E[\psi \sim p_\fct]{\psi(a, c)} = q \xi_\src = \sum_{c = 1}^q \E[\psi \sim p_\fct]{\psi(c, a)}.
    \]

    \item $\BAL$ (balance).
    For every $\alpha \in \Delta_q$,
    \[
        \E[\psi \sim p_\fct]{T_\psi(\alpha, \alpha)} = q^{-1} \ab(1 + \alpha_* t\ab(q \norm{\alpha}_2^2 - 1)).
    \]
    We mark here that this quantity is concave and maximized at $\vecu$ since $t < 0$.

    \item $\POS$ (positivity).
    For $\pi, \pi' \in \scrP_{\vecu}$, take $\mu_1, \mu_2 \sim \pi$, $\nu_1, \nu_2 \sim \pi'$ and $\psi \sim p_\fct$ independently.
    We verify that for every integer $k \ge 2$,
    \[
        \E{(1 - T_\psi(\mu_1, \mu_2))^k + (1 - T_\psi(\nu_1, \nu_2))^k - (1 - T_\psi(\mu_1, \nu_2))^k - (1 - T_\psi(\nu_1, \mu_2))^k} \ge 0.
    \]
    For $\psi = \widehat \psi_b$, the quantity $T_\psi(\mu, \nu)$ depends only on $\mu$, so the four terms cancel pointwise.
    For $\psi = \widehat K_t$, let
    \[
        A_0 \defeq (q - 1 + t)/q, \qquad B_0 = -t
    \]
    and therefore $A_0 \ge 0$, $B_0 > 0$ and
    \[
        1 - T_\psi(\mu, \nu) = A_0 + B_0 \inner{\mu}{\nu}.
    \]
    Expanding the four terms, we have
    \[
    \begin{aligned}
        &\symbolwidth \E{(1 - T_\psi(\mu_1, \mu_2))^k + (1 - T_\psi(\nu_1, \nu_2))^k - (1 - T_\psi(\mu_1, \nu_2))^k - (1 - T_\psi(\nu_1, \mu_2))^k} \\
        &= \sum_{j = 0}^k \binom{k}{j} A_0^{k - j} B_0^j \sum_{a_1, \ldots, a_j} \ab(\bbE_{\mu \sim \pi} \prod_{i = 1}^j \mu(a_i) - \bbE_{\nu \sim \pi'} \prod_{i = 1}^j \nu(a_i))^2 \ge 0.
    \end{aligned}
    \]
    Thus $\POS$ holds for every factor type and hence for the mixture.
\end{itemize}
Now for an ordered factor $\psi$, consider the following two cavity messages:
\[
    m_{\psi, 1}(a; \mu) = \sum_c \psi(a, c) \mu(c), \qquad m_{\psi, 2}(a; \mu) = \sum_c \psi(c, a) \mu(c).
\]
By \cite[Propositions 3.6 and 3.7, Equation (3.4)]{COKPZ18}, we have the following identity for the count-conditioned planted law above:
\[
    \lim_{n \to \infty} \frac{1}{n} \E[\bbQ_\cnt]{\log Z_\src} = \sup_{\pi \in \scrP_{\vecu}} \Phi_{\lambda, p_\fct}(\pi)
\]
where
\[
    \Phi_{\lambda, p}(\pi) = \E{\frac{\xi_\src^{-\Gamma}}{q} \Lambda\ab(\sum_a \prod_{i = 1}^\Gamma m_{\psi_i, R_i}(a; \mu_i))} - \frac{\lambda}{2\xi_\src} \E{\Lambda(T_\psi(\nu_1, \nu_2))}.
\]
Here $\Gamma$ is a Poisson random variable with rate $\lambda$; $R_i$ is uniform on $\set{1, 2}$; $\psi_i, \psi \sim p$; and $\mu_i, \nu_1, \nu_2$ are drawn from $\pi$.
All random variables are independent.
Meanwhile, independently sample $D \sim \Poisson(d)$, $L \sim \Poisson(s)$, messages $\mu_i \sim \pi$ and uniform labels $b_j \in [q]$.
Consider
\[
    V_{D, L} \defeq \frac{1}{q} \sum_a \prod_{i = 1}^D g_a(\mu_i) \prod_{j = 1}^L f_{b_j}(a)
\]
and recall that with respect to $\nu_1$ and $\nu_2$ independently drawn from $\pi$,
\[
    E_{1, 2} = 1 + qt \inner{\nu_1 - \vecu}{\nu_2 - \vecu}.
\]
Similarly to the Poisson Bethe functional, we define the following generalized functional $\calB_{d, t, s}$ as
\[
    \calB_{d, t, s}(\pi) \defeq \E{\Lambda(V_{D, L})} - \frac{d}{2} \E{\Lambda(E_{1, 2})}.
\]
It is clear to observe that when $s = 0$, $\calB_{d, t, s}$ reduces to $\calB_{d, t}$.
\begin{lemma} \label{lem:noisy-variational-functional}
    For every $\pi \in \scrP_{\vecu}$,
    \[
        \Phi_{\lambda, p_\fct}(\pi) = (1 - \lambda/2) \log q + \calB_{d, t, s}(\pi).
    \]
    Consequently, for each fixed $s \ge 0$,
    \[
        \lim_{n \to \infty} \frac{1}{n} \E[\bbQ_\cnt]{\log \calZ} = \sup_{\pi \in \scrP_{\vecu}} \calB_{d, t, s}(\pi).
    \]
    Furthermore, for $0 < d < d' < d_\cond$, let $\kappa$ be as in \Cref{lem:space-property} and set $L_0 = dqt^2$.
    Then
    \[
        0 \le \sup_{\pi \in \scrP_{\vecu}} \calB_{d, t, s}(\pi) \le \ab(\frac{L_0^2}{4\kappa} + \frac{\log q}{2})s^2.
    \]
    In particular, as $s$ goes down to $0$,
    \[
        \sup_{\pi \in \scrP_{\vecu}} \calB_{d, t, s}(\pi) = o(s).
    \]
\end{lemma}
\begin{proof}
    We first remove the factor scaling in $\Phi_{\lambda, p_\fct}$.
    Define the unscaled root factor by
    \[
        V_\full \defeq \frac{1}{q} \sum_a \prod_{i = 1}^\Gamma \ab(q m_{\psi_i, R_i}(a; \mu_i))
    \]
    including dummy incidences.
    Then the scaled root sum is $q^{1 - \Gamma} V_\full$ and thus
    \[
        \frac{\xi_\src^{-\Gamma}}{q} \Lambda\ab(q^{1 - \Gamma} V_\full) = \Lambda(V_\full) + (1 - \Gamma) V_\full \log q.
    \]
    Since $\pi \in \scrP_{\vecu}$, $\E[\pi]{\mu} = \vecu$ and thus $\E{V_\full \;|\; \Gamma} = 1$.
    Hence $\E{(1 - \Gamma) V_\full \log q} = (1 - \lambda) \log q$ since $\Gamma \sim \Poisson(\lambda)$.
    To consider the edge term, let $T_\full \defeq q T_\psi(\nu_1, \nu_2)$ be the unscaled edge factor.
    We can see that $\E{T_\full} = 1$ and hence
    \[
        -\frac{\lambda}{2\xi_\src} \E{\Lambda(T_\full/q)} = -\frac{\lambda}{2} \E{\Lambda(T_\full)} + \frac{\lambda}{2} \log q.
    \]
    Therefore, the total shift from scaled factors to unscaled ones is $(1 - \lambda/2) \log q$.

    Now we remove dummy incidences.
    An unscaled observation factor has weight $\psi_b(a, c) = f_b(a)$ and its contribution depends on which endpoint is its root.
    That is to say, when the root is positioned at its first endpoint with color $a$, it contributes $f_b(a)$ after averaging the opposite endpoint; otherwise, it contributes $h(\mu, b) = \sum_a \mu(a) f_b(a)$.
    Then each root sees independent Poisson counts of Potts, active observation, and dummy observation incidences with respective means $d$, $s$ and $s$.
    Denote these counts by $D$, $L$ and $L'$ respectively.
    Since each dummy contribution is independent of the root color,
    \[
        V_\full = V_{D, L} \prod_{j = 1}^{L'} h_j.
    \]
    Then by the identity $\Lambda(xy) = x\Lambda(y) + y\Lambda(x)$,
    \[
        \E{\Lambda(V_\full)} = \E{\Lambda(V_{D, L})} + s\E{\Lambda(h)}.
    \]
    Consider an observation factor in the edge term.
    Averaging its weight against both endpoint messages, we obtain the same term
    \[
        \sum_{a, c} \nu_1(a) \nu_2(c) f_b(a) = \sum_a \nu_1(a) f_b(a) = h(\nu_1, b).
    \]
    Therefore its signed contribution is
    \[
        -\frac{\lambda}{2} \frac{2s}{\lambda} \E{\Lambda(h)} = -s\E{\Lambda(h)}
    \]
    which cancels the dummy contribution.
    Putting everything together, we conclude
    \[
        \Phi_{\lambda, p_\fct}(\pi) = (1 - \lambda/2) \log q + \E{\Lambda(V_{D, L})} - \frac{d}{2} \E{\Lambda(E_{1, 2})} = (1 - \lambda/2) \log q + \calB_{d, t, s}(\pi).
    \]
    Moreover, under $\bbQ_\cnt$, $\E{M} = \lambda n/2$ and therefore
    \[
        \lim_{n \to \infty} \frac{1}{n} \E[\bbQ_\cnt]{\log \calZ} = \sup_{\pi \in \scrP_{\vecu}} \calB_{d, t, s}(\pi)
    \]
    by the definition of $\calZ$ and the identity for $\Phi_{\lambda, p_\fct}$.

    To bound the noise, we distinguish the reference variables from the following hidden-color experiment.
    Draw $A$ uniformly from $[q]$ and then, conditional on $A = a$, independently draw $Y_i$ with density $g_a(\mu)$ with respect to $\pi$ and $B_j$ with probability $\Pr{B_j = b \mid A = a} = f_b(a)/q$.
    For fixed $k$ and $\iota$, let $P_{k, \iota}$ be the joint law of $(Y_1, \ldots, Y_k, B_1, \ldots, B_\iota)$ and let $R_{k, \iota} = \pi^{\otimes k} \otimes \vecu^{\otimes \iota}$.
    Then
    \[
        \frac{\d P_{k, \iota}}{\d R_{k, \iota}} = V_{k, \iota}, \qquad \E[R_{k, \iota}]{\Lambda(V_{k, \iota})} = \KL{P_{k, \iota}}{R_{k, \iota}}
    \]
    and every $Y_i$ has marginal $\pi$, and every $B_j$ is marginally uniform.
    To investigate the hidden-color experiment, set $Y_{1 : k} = (Y_1, \ldots, Y_k)$ and similarly for $B_{1 : j - 1}$.
    By the chain rule,
    \[
    \begin{aligned}
        \KL{P_{k, \iota}}{R_{k, \iota}} - \KL{P_{k, 0}}{R_{k, 0}} &= \sum_{j = 1}^\iota \sfI(B_j; Y_{1 : k}, B_{1 : j - 1}) \\
        &\le \iota \cdot \sfI(B_1; Y_{1 : k}) + \binom{\iota}{2} \log q.
    \end{aligned}
    \]
    To see the inequality, note that after conditioning on $Y_{1 : k}$, the additional mutual information is at most
    \[
        \sfI(B_j; B_{1 : j - 1} \;|\; Y_{1 : k}) \le (j - 1) \log q.
    \]
    Now averaging over independent random variables $D \sim \Poisson(d)$ and $L \sim \Poisson(s)$, we can obtain that
    \[
    \begin{aligned}
        \calB_{d, t, s}(\pi) &\le \calB_{d, t}(\pi) + \E{L} \cdot J(\pi) + \E{\binom L2} \cdot \log q \\
        &= \calB_{d, t}(\pi) + s J(\pi) + \frac{s^2}{2} \log q
    \end{aligned}
    \]
    where $J(\pi) \defeq \E[D]{\sfI(B_1; Y_{1 : D})}$.
    Observe that the label and the neighbors are conditionally independent given $A$.
    Thus by the data processing inequality,
    \[
        \sfI(B_1; Y_{1 : k}) \le \sfI(A; Y_{1 : k}) \le k\sfI(A; Y_1).
    \]
    Moreover,
    \[
    \begin{aligned}
        \sfI(A; Y_1) &= \int_\mu \frac{1}{q} \sum_{a} g_a(\mu) \log g_a(\mu) \pi(\d\mu) \\
        &\le \int_\mu \frac{1}{q} \sum_a (g_a(\mu) - 1)^2 \pi(\d\mu) \\
        &= qt^2 v(\pi)
    \end{aligned}
    \]
    using the fact that $x \log x - x + 1 \le (x - 1)^2$ and $\sum_a g_a(\mu) = q$.
    Thus $J(\pi) \le L_0 v(\pi)$ and we obtain that
    \[
        \calB_{d, t, s}(\pi) \le -\kappa v(\pi)^2 + s L_0 v(\pi) + \frac{s^2}{2}\log q \le \ab(\frac{L_0^2}{4\kappa} + \frac{\log q}{2})s^2.
    \]
    At $\pi = \delta_{\vecu}$, it is clear that $\calB_{d, t, s}(\pi)$ is a relative entropy and thus it is non-negative.
    Then we conclude the full lemma.
\end{proof}

\section{Ensemble Transfer from Planted Laws and Concentration Phenomena} \label{sec:concentration}

In this section, we provide some probability estimates for the exact planted law corresponding to the \Erdos-\Renyi random graph $\calG(n, d/n)$.
Note that in \Cref{sec:statistical-physics-benchmark}, \Cref{lem:noisy-variational-functional} holds for an auxiliary Poisson graph model, which is different from our actual planted model since it may contain loops and multiple edges.
Here we show that this bound also controls the noisy observations when the underlying graph is drawn from $\calG(n, d/n)$.

\subsection{Planted concentration}
We establish the concentration phenomenon of the planted law on $\calG(n, d/n)$.
First, we state the following technical lemma.
\begin{lemma} \label{lem:sparse-product-concentration}
    Let $X_1, \ldots, X_m$ be independent Bernoulli variables with $\Pr{X_i = 1} = p_i$ and let $F$ be a function of $X_1, \ldots, X_m$.
    Assume that changing any one coordinate changes $F$ by at most $L$ and $\sum_{i = 1}^m p_i \le K n$.
    Then for every $u > 0$,
    \[
        \Pr{\abs{F - \E{F}} > u} \le 2\exp\ab(-\frac{u^2}{2(KnL^2 + Lu/3)}).
    \]
    The same bound holds for independent Poisson coordinates of total mean at most $Kn$ and add-one cost at most $L$.
    Moreover, an additional collection of $Kn$ independent bounded-change marks changes only the absolute constant in the denominator.
\end{lemma}
\begin{proof}
    We expose Bernoulli variables one at a time.
    Set $\calF_i \defeq \sigma(X_1, \ldots, X_i)$ as the $\sigma$-algebra generated by the history after revealing the first $i$ coordinates of $X$, $M_i \defeq \E{F \mid \calF_i}$ as the conditional prediction of $F$ on $\calF_i$ and $D_i \defeq M_i - M_{i - 1}$ as the increments of $M$.
    Moreover, define
    \[
        g_i(x) \defeq \E[X_{i + 1}, \ldots, X_m]{F(X_1, \ldots, X_{i - 1}, x, X_{i + 1}, \ldots, X_m)}.
    \]
    By the assumption on $F$,
    \[
        \forall i = 1, \ldots, m, \qquad \abs{g_i(1) - g_i(0)} \le L.
    \]
    On the other hand, since $M_i = g_i(X_i)$ and $M_{i - 1} = p_i g_i(1) + (1 - p_i) g_i(0)$,
    \[
        D_i = (X_i - p_i) (g_i(1) - g_i(0)),
    \]
    meaning that $\abs{D_i} \le L$ and
    \[
    \begin{aligned}
        \E{D_i^2 \mid \calF_{i - 1}} &= (g_i(1) - g_i(0))^2 \E{\ab(X_i - p_i)^2 \mid \calF_{i - 1}} \\
        &= p_i(1 - p_i)(g_i(1) - g_i(0))^2 \\
        &\le p_i L^2.
    \end{aligned}
    \]
    Consequently, almost surely
    \[
        V_m \defeq \sum_{i = 1}^m \E{D_i^2 \mid \calF_{i - 1}} \le L^2 \sum_{i = 1}^m p_i \le KnL^2.
    \]
    Now we apply \Cref{lem:Freedman-inequality} with $v = KnL^2$ and obtain that
    \[
        \Pr{\abs{F - \E{F}} > u} = \Pr{\abs{M_m - M_0} > u} \le 2\exp\ab(-\frac{u^2}{2(KnL^2 + Lu/3)})
    \]
    by the union bound.

    To generalize this upper bound for Poisson variables, suppose that $N_1, \ldots, N_m$ are independent Poisson variables with respective means $\lambda_1, \ldots, \lambda_m$, where
    \[
        \sum_{i = 1}^m \lambda_i \le Kn.
    \]
    Now we fix $n$ and, for a sufficiently large integer $r$, approximate each count by
    \[
        N_i^{(r)} = \sum_{j = 1}^r B_{i, j}, \qquad B_{i, j} \overset{\mathrm{ind}}{\sim} \Bernoulli(\lambda_i/r).
    \]
    Changing one bit only changes one count by one.
    Hence it changes
    \[
        F_r \defeq F\ab(N_1^{(r)}, \ldots, N_m^{(r)})
    \]
    by at most $L$ according to the assumption.
    Moreover,
    \[
        \sum_{i, j} \Pr{B_{i, j} = 1} = \sum_{i = 1}^m \lambda_i \le Kn.
    \]
    Therefore we apply the Bernoulli bound to $F_r$ to obtain the same concentration property.

    Now we use the binomial-to-Poisson limit:
    \[
        \ab(N_1^{(r)}, \ldots, N_m^{(r)}) \dlimit \ab(N_1, \ldots, N_m), \qquad F_r \dlimit F
    \]
    as $r$ goes to $\infty$.
    To justify the convergence of the means, by assumption,
    \[
        \abs{F_r - F(0)} \le L S_r, \qquad \text{where} \qquad S_r \defeq \sum_{i = 1}^m N_i^{(r)}.
    \]
    Then for every $\theta > 0$,
    \[
        \E{\e^{\theta S_r}} = \prod_{i = 1}^m \ab(1 + \frac{\lambda_i}{r}\ab(\e^{\theta} - 1))^r \le \exp\ab(\ab(\e^{\theta} - 1) \sum_{i = 1}^m \lambda_i) \le \exp\ab((\e^{\theta} - 1) Kn).
    \]
    This upper bound holds uniformly in $r$ for any fixed $n$ and hence implies the uniform integrability of $F_r$.
    Therefore,
    \[
        \E{F_r} \longrightarrow \E{F} \qquad \text{as } r \to \infty.
    \]
    It immediately implies that
    \[
        F_r - \E{F_r} \dlimit F - \E{F}
    \]
    and by the Portmanteau inequality (see \cite[Theorem 2.1(iv)]{Billingsley99} for details) with the fact that $\set{x \;:\; \abs{x} > u}$ is open,
    \[
        \Pr{\abs{F - \E{F}} > u} \le \liminf_{r \to \infty} \Pr{\abs{F_r - \E{F_r}} > u} \le 2\exp\ab(-\frac{u^2}{2(KnL^2 + Lu/3)}).
    \]

    To finish the proof, suppose that there are $h \le Kn$ additional independent random marks and replacing any one mark changes $F$ by at most $L$.
    When we expose a mark, note that the possible conditional expectations of $F$ lie in an interval of length $L$.
    Its martingale difference consequently has absolute value at most $L$ and conditional variance at most $L^2$.
    Therefore
    \[
        \Pr{\abs{F - \E{F}} > u} \le 2\exp\ab(-\frac{u^2}{2(2KnL^2 + Lu/3)}).
    \]
    A similar argument applies to independent Poisson coordinates with additional marks. This proves the lemma.
\end{proof}

Now we state the planted concentration for our \Erdos-\Renyi random models.
\begin{lemma}[Planted concentration] \label{lem:planted-concentration}
    Consider the planted law $\bbQ_{n, t}$ with noisy observations.
    Each of the random variables $X = \log P_G(t)$, $X = \ell$ and $X = \log P_G(t) + \ell$ satisfies the following concentration inequality
    \[
        \Pr{\abs{X - \E{X}} > bn} \le \e^{-c_b n}
    \]
    for fixed $b > 0$ and all sufficiently large $n$.
    Here $c_b = c_b(q, d, t, s)$ is a constant depending only on $b, q, d, t$ and $s$.
    Moreover, a similar statement holds in the tilted Poisson multigraph model.
\end{lemma}
\begin{proof}
    Given a fixed assignment $\sigma \in [q]^n$, under the planted law we have, for each possible edge $\set{u, v}$,
    \[
        \bbQ\ab(\set{u, v} \in E \mid \sigma) = \frac{p K_t(\sigma(u), \sigma(v))}{1 - p + p K_t(\sigma(u), \sigma(v))}
    \]
    where $p = d/n$.
    Meanwhile, let $N_{v, c}$ count observations at vertex $v$ with label $c$.
    Conditional on $\sigma$,
    \[
        N_{v, c} \sim \Poisson\ab(s \frac{f_c(\sigma(v))}{q})
    \]
    independently over $(v, c)$ and independently of the graph.
    By the identity $\sum_c f_c(a)/q = 1$, the total number of observations is $sn$ in expectation.

    Now we turn our attention to the edge and observation factors.
    Define
    \[
        k_- \defeq 1 + (q - 1)t > 0, \qquad k_+ \defeq 1 - t.
    \]
    It is clear that every edge factor lies in the interval $[k_-, k_+]$.
    Consider the process of adding a new edge.
    Let $Z_\before$ be the value of $P_G(t)$ before adding the prescribed new edge and $Z_\after$ be the partition function after adding it.
    Adding an edge only multiplies every summand in the partition function by a term in the interval $[k_-, k_+]$.
    Then we conclude that
    \[
        k_- \le \frac{Z_\after}{Z_\before} \le k_+,
    \]
    which leads to
    \[
        \abs{\log Z_\after - \log Z_\before} \le C_k, \qquad C_k \defeq \max\;\set{\abs{\log k_-}, \abs{\log k_+}}.
    \]
    For observation factors, it holds that
    \[
        \frac{1}{2} \le f_b(a) \le \frac{q + 1}{2}.
    \]
    Therefore, adding an observation also has a bounded logarithmic cost.
    Moreover, changing a label affects only $\ell$ and since $\ell = \log \calZ - \log P_G(t)$, it has a cost of at most $\log(q + 1)$.
    Meanwhile, changing an edge factor changes $\ell$ by at most $2C_k$.
    Thus there exists a constant $L$ depending on $q$ and the fixed positive-temperature parameter $t$ to bound the changes of all three observables.
    Therefore for any of the three random variables $\log P_G(t), \ell$ and $\log P_G(t) + \ell$ (denoted by $X$), by \Cref{lem:sparse-product-concentration} applied to independent coordinates, uniformly over all $\sigma$,
    \begin{equation} \label{eq:planted-Freedman-tail-bound}
        \bbQ\ab(\abs{X - m(\sigma)} > u \mid \sigma) \le 2 \exp\ab(-\frac{u^2}{2(K_0 nL^2 + Lu/3)})
    \end{equation}
    for a fixed constant $K_0$ where $m(\sigma) \defeq \E{X \mid \sigma}$ is the expectation of $X$ conditional on a given assignment $\sigma$.
    In particular, for every fixed $\eta > 0$,
    \[
        \bbQ\ab(\abs{X - m(\sigma)} > \eta n \mid \sigma) \le 2 \e^{-c_\eta n}
    \]
    for a fixed constant $c_\eta = c_\eta(q, d, t, s)$ depending only on $\eta, q, d, t$ and $s$.

    Now we consider the color profile of $\sigma$.
    Let $\alpha_a(\sigma)$ be the density of color $a$ in $\sigma$, \IE,
    \[
        \alpha_a(\sigma) \defeq \frac{\abs{\set{v \;:\; \sigma(v) = a}}}{n}.
    \]
    Note that
    \[
        \bbQ(\sigma) = \frac{q^{-n} r(\sigma)}{a_n(t)}
    \]
    where
    \[
        r(\sigma) = \prod_{i < j} \ab(1 + \frac{d}{n} t \ab(q \id{\sigma(i) = \sigma(j)} - 1)).
    \]
    To understand the product in $r(\sigma)$, we use $\log (1 + x) = x + O(x^2)$.
    Here every $x$ is $O(1/n)$ and there are $O(n^2)$ pairs, meaning that the total error is $O(1)$.
    Hence we obtain that
    \[
    \begin{aligned}
        \log r(\sigma) &= \sum_{i < j} \frac{dt}{n} \ab(q \id{\sigma(i) = \sigma(j)} - 1) + O(1) \\
        &= \frac{dnt}{2} \ab(q\norm{\alpha}_2^2 - 1) - \frac{dt(q - 1)}{2} + O(1).
    \end{aligned}
    \]
    Since
    \[
        q \norm{\alpha}_2^2 - 1 = q \norm{\alpha - \vecu}_2^2
    \]
    and $t < 0$, we show that
    \[
        \log r(\sigma) = \frac{dqt}{2} n \norm{\alpha - \vecu}_2^2 + O(1)
    \]
    meaning that unbalanced profiles are penalized.
    Note that there are $\e^{nH(\alpha)}$ assignments with profile $\alpha$, up to polynomial factors, where $H(\alpha) = -\sum_a \alpha_a \log \alpha_a$.
    Then the combined exponential rate is denoted by
    \[
        R(\alpha) = H(\alpha) - \log q + \frac{dqt}{2} \norm{\alpha - \vecu}_2^2.
    \]
    Since $H(\alpha) \le \log q$,
    \[
        R(\alpha) \le \frac{dqt}{2} \norm{\alpha - \vecu}_2^2
    \]
    with equality at $\vecu$.
    Thus there exists a constant $B \ge 1$ such that for every assignment $\sigma \in [q]^n$,
    \[
        B^{-1} \exp\ab(\frac{dqt}{2}n\norm{\alpha - \vecu}_2^2) \le r(\sigma) \le B \exp\ab(\frac{dqt}{2}n\norm{\alpha - \vecu}_2^2).
    \]

    To show the concentration of profiles under $\bbQ$, we present the lower and upper bounds for the normalizing factor $a_n(t)$.
    The upper bound comes directly from the bound for $r(\sigma)$.
    Recall that $a_n(t) = \E{P_G(t)}$ and therefore $a_n(t) = \E[\bbU_n]{r(\sigma)}$ where $\bbU_n$ is the uniform law over $[q]^n$.
    Thus we obtain the upper bound $a_n(t) \le B$ since $r(\sigma) \le B$.
    For the lower bound, note that
    \[
        \E[\bbU_n]{\alpha_a} = \frac{1}{q}, \qquad \Var[\bbU_n]{\alpha_a} = \frac{q - 1}{q^2n}.
    \]
    Therefore
    \[
        \E[\bbU_n]{\norm{\alpha - \vecu}_2^2} = \frac{q - 1}{qn}.
    \]
    Define the event
    \[
        \calE_n \defeq \set{\norm{\alpha - \vecu}_2^2 \le \frac{2(q - 1)}{qn}}.
    \]
    By Markov's inequality, $\bbU_n(\calE_n) \ge 1/2$ and conditional on $\calE_n$,
    \[
        r(\sigma) \ge B^{-1} \exp\ab(dt(q - 1)).
    \]
    This means
    \[
        a_n(t) \ge \E[\bbU_n]{r(\sigma) \id{\calE_n}} \ge \frac{1}{2B} \exp\ab(dt(q - 1)).
    \]
    Thus there exists a constant $c_* > 0$ independent of $n$ such that $a_n(t) \ge c_*$.

    Now for every $\delta > 0$, let
    \[
        D_\delta \defeq \set{\norm{\alpha - \vecu}_1 > \delta}.
    \]
    To show the tail bound on $D_\delta$, note that conditional on $D_\delta$, $\norm{\alpha - \vecu}_2^2 > \delta^2/q$ by the Cauchy--Schwarz inequality.
    Then we have
    \[
        r(\sigma) \le B \exp\ab(\frac{dt \delta^2}{2}n)
    \]
    and hence obtain the following tail bound
    \[
        \bbQ(D_\delta) = \frac{\E[\bbU_n]{r(\sigma) \id{D_\delta}}}{a_n(t)} \le \frac{B}{c_*} \exp\ab(\frac{dt\delta^2}{2}n)
    \]
    meaning that for sufficiently large $n$, there exists $c_\delta > 0$ such that
    \begin{equation} \label{eq:color-profile-tail-bound}
        \bbQ(\norm{\alpha - \vecu}_1 > \delta) \le \e^{-c_\delta n}.
    \end{equation}

    Next, we show that $m(\sigma)$ is Lipschitz.
    Observe that $m(\sigma)$ depends only on the profile $\alpha(\sigma)$.
    For two assignments $\sigma, \sigma'$ differing at $h$ vertices, we couple their conditional graph laws using the same independent uniform random variables for each possible edge.
    Observe that only edges incident to vertices with different colors in the two assignments can have different probabilities.
    There are at most $hn$ such edges and each probability changes by at most $C_1/n$ for some constant $C_1 > 0$ depending only on $q, d$ and $t$.
    Thus,
    \[
        \E{\text{number of differing edges}} \le C_1h.
    \]
    Now we couple the observation counts at each vertex identically.
    Labels only need to change at the $h$ vertices and there are $sh$ observations on average.
    Thus the expected number of changed observation records is also $O(h)$.
    Since every changed edge or record has bounded cost,
    \[
        \abs{m(\sigma) - m(\sigma')} \le C_\Lip h
    \]
    for some constant $C_\Lip > 0$ independent of $n$.

    We pick a deterministic assignment $\sigma_0$ such that its color counts differ by at most one and set $c_n \defeq m(\sigma_0)$.
    For a profile $\alpha$, after matching vertices of the same color, an assignment with profile $\alpha$ can be changed into one with the profile $\alpha_0 \defeq \alpha(\sigma_0)$ using $h = \frac{n}{2} \norm{\alpha - \alpha_0}_1$ recolorings.
    Since $\norm{\alpha_0 - \vecu}_1 = O(1/n)$, by the Lipschitz property of $m(\sigma)$,
    \[
        \abs{m(\sigma) - c_n} \le C n\norm{\alpha - \vecu}_1 + O(1)
    \]
    which gives the following bound by the law of total expectation
    \[
        \abs{\E{X} - c_n} \le C n \E{\norm{\alpha - \vecu}_1} + O(1).
    \]
    By the above arguments, the planted law of $\sigma$ has bounded density relative to the uniform law $\bbU_n$.
    Since
    \[
        \E[\bbU_n]{\norm{\alpha - \vecu}_2^2} = \frac{q - 1}{qn},
    \]
    it is clear to see
    \[
        \E[\bbQ]{\norm{\alpha - \vecu}_1} = O\ab(n^{-1/2}).
    \]
    Therefore the difference $\abs{\E{X} - c_n}$ is of order $O(\sqrt{n})$ for sufficiently large $n$.
    
    Now we fix $b > 0$.
    Choose a sufficiently small $\delta > 0$ such that for all sufficiently large $n$,
    \[
        \norm{\alpha - \vecu}_1 \le \delta \implies \abs{m(\sigma) - c_n} \le bn/4.
    \]
    Meanwhile, for all sufficiently large $n$, $\abs{\E{X} - c_n} \le bn/4$ and hence on this profile event,
    \[
        \abs{X - \E{X}} > bn \implies \abs{X - m(\sigma)} > bn/2.
    \]
    Consequently, there exists some constant $c_b > 0$ depending only on $b, q, d, t$ and $s$ such that
    \[
        \bbQ\ab(\abs{X - \E{X}} > bn) \le \bbQ\ab(\norm{\alpha - \vecu}_1 > \delta) + \E{\bbQ(\abs{X - m(\sigma)} > bn/2 \;|\; \sigma)} \le \e^{-c_b n}
    \]
    by \eqref{eq:planted-Freedman-tail-bound} and \eqref{eq:color-profile-tail-bound}.

    To show the tail bound for the tilted Poisson model, we first state the following identity:
    \[
        N \sim \Poisson(\lambda) \stackrel{\text{tilt by } w^N}{\longrightarrow} \Poisson(\lambda w).
    \]
    In fact,
    \[
        \frac{\Pr{N = k} w^k}{\E{w^N}} = \e^{-\lambda w} \frac{(\lambda w)^k}{k!}
    \]
    which gives the above identity.
    Conditional on a given assignment $\sigma \in [q]^n$, we apply this identity to each type of count and obtain the following means
    \[
    \begin{array}{l|c}
        \text{Count} & \text{Conditional mean given } \sigma \\ \hline
        \text{Edge multiplicity between } u \neq v & \displaystyle \frac{d}{n} K_t(\sigma(u), \sigma(v)) \\ \hline
        \text{Loop multiplicity at } v & \displaystyle \frac{d}{2n} K_t(\sigma(v), \sigma(v)) \\ \hline
        \text{Observations of type } (v, c) & \displaystyle \frac{s}{q}f_c(\sigma_v) \\ \hline
    \end{array}
    \]
    In addition, different counts are independent.
    Integrating out all counts, we obtain the exact latent-profile weight
    \[
        \bbQ(\alpha) \propto \frac{n!}{\prod_{a = 1}^q (n \alpha_a)!} q^{-n} \exp\ab(\frac{dtn}{2} \ab(q\norm{\alpha}_2^2 - 1)).
    \]
    This gives the same quadratic penalty for imbalance as under the binomial planted law.
    Therefore we can obtain a similar tail bound.
\end{proof}

\subsection{Ensemble transfers for the planted law}
In this part, we bound $\frac{1}{n} \E{\ell}$ using the upper bound on $\calB_{d, t, s}$ in \Cref{sec:statistical-physics-benchmark}.
We need the following technical proposition about the transfer of a concentrated mean.
\begin{proposition} \label{prop:concentrated-mean-transfer}
    Let $\bbR_n$ and $\bbS_n$ be two probability laws and let $F_n$ be a common real observable.
    Suppose that $\abs{c_n} = O(n)$ and $F_n/n - c_n/n \to 0$ in $\bbR_n$-probability.
    Also assume that on events $A_n$ the density $\d\bbS_n/\d\bbR_n$ is bounded by a fixed constant and $\bbS_n(A_n^c) \to 0$.
    If $F_n/n$ is uniformly integrable under both laws, then
    \[
        \E[\bbR_n]{F_n} = c_n + o(n), \qquad \E[\bbS_n]{F_n} = c_n + o(n).
    \]
\end{proposition}
\begin{proof}
    By assumption, for every fixed $\eps > 0$,
    \[
        \bbR_n\ab(\abs{F_n - c_n} > \eps n) \to 0
    \]
    and there exists $C > 0$ independent of $n$ such that
    \[
        W_n = \frac{\d\bbS_n}{\d\bbR_n} \le C \quad \text{on } A_n, \qquad \bbS_n\ab(A_n^c) \to 0.
    \]
    Then fix $\eps > 0$ and define the event
    \[
        \calE_n \defeq \set{\abs{F_n - c_n} > \eps n}.
    \]
    Hence
    \[
    \begin{aligned}
        \bbS_n(\calE_n) &\le \bbS_n(\calE_n \cap A_n) + \bbS_n\ab(A_n^c) \\
        &= \E[\bbR_n]{W_n \id{\calE_n \cap A_n}} + \bbS_n\ab(A_n^c) \\
        &\le C \bbR_n(\calE_n) + \bbS_n\ab(A_n^c).
    \end{aligned}
    \]
    Since the terms $\bbR_n(\calE_n)$ and $\bbS_n(A_n^c)$ tend to $0$, $F_n/n - c_n/n \to 0$ in $\bbS_n$-probability as well.
    By the uniform integrability of $F_n/n$, for either law $\bbT_n \in \set{\bbR_n, \bbS_n}$,
    \[
        \lim_{M \to \infty} \sup_{n} \E[\bbT_n]{\frac{\abs{F_n}}{n} \id{\abs{F_n}/n > M}} = 0.
    \]
    For convenience, set $Y_n \defeq F_n/n$, $a_n = c_n/n$ and $\abs{a_n} \le C_0$.
    For $M > C_0$ and $\eps > 0$, we have
    \[
        \E[\bbT_n]{\abs{Y_n - a_n}} \le \eps + (M + C_0) \bbT_n(\abs{Y_n - a_n} > \eps) + \ab(1 + \frac{C_0}{M}) \E[\bbT_n]{\abs{Y_n} \id{\abs{Y_n} > M}}.
    \]
    When $n$ goes to $\infty$, the middle term vanishes by concentration of $Y_n$.
    Uniform integrability of $Y_n$ makes the last term small as $M \to \infty$.
    Finally, for sufficiently small $\eps$ going down to zero, we obtain that
    \[
        \E[\bbT_n]{\abs{Y_n - a_n}} \to 0.
    \]
    Consequently,
    \[
        \abs{\frac{\E[\bbT_n]{F_n} - c_n}{n}} \le \E[\bbT_n]{\abs{Y_n - a_n}} \to 0,
    \]
    which concludes the proposition under both laws.
\end{proof}
\begin{remark}
    We remark here that conditioning on an event of at least constant positive probability is included in the assumption of \Cref{prop:concentrated-mean-transfer}.
    In fact, taking $A_n$ to be the full sample space, it is not hard to verify the boundedness of the density ratio and the uniform integrability of $F_n/n$ under both laws, thus leading to the observable concentration.
\end{remark}

Now we give an upper bound on $\E{\ell}$ for the actual binomial planted law.
\begin{theorem} \label{thm:free-energy-transfer}
    For the binomial planted law $\bbQ_\bin$ including observations defined in \Cref{subsubsec:planted-law},
    \[
        \limsup_{n \to \infty} \frac{1}{n} \E{\ell} \le \sup_{\pi} \calB_{d, t, s}(\pi).
    \]
    Therefore, for $d < d_\cond$,
    \[
        \lim_{s \downarrow 0} s^{-1} \limsup_{n \to \infty} \frac{1}{n} \E{\ell} = 0.
    \]
\end{theorem}
\begin{proof}
    We compare the expectation of $F_n \defeq \log \calZ = \log P_G(t) + \ell$ under different planted laws.
    Recall the definitions of the binomial planted law $\bbQ_{n, t}$, the factor graph law $\bbP_\src$, the reference law $\bbQ_\cnt$ and the global tilt $\bbQ_\gbl$.
    Define the conditional and unconditional first moments as
    \[
        A_m \defeq \E[\bbP_\src]{\calZ \mid M = m}, \qquad \overline{A}_n \defeq \E[\bbP_\src]{\calZ}. 
    \]
    Then
    \[
        \frac{\d\bbQ_\cnt}{\d\bbP_\src} = \frac{\calZ}{A_M}, \qquad \frac{\d\bbQ_\gbl}{\d\bbP_\src} = \frac{\calZ}{\overline{A}_n}
    \]
    and therefore
    \[
        \frac{\d\bbQ_\gbl}{\d\bbQ_\cnt} = \frac{A_M}{\overline{A}_n}.
    \]
    This also describes how global planting changes the factor count:
    \[
        \bbQ_\gbl(M = m) = \frac{A_m}{\overline{A}_n} \bbQ_\cnt(M = m) = \frac{A_m}{\overline{A}_n} \bbP_\src(M = m).
    \]
    To control the density ratio, set $\alpha_* = d/\lambda$ and thus
    \[
        A_m = \E[\bbU_n]{\ab(1 + \alpha_* t\ab(q \norm{\alpha(\sigma)}_2^2 - 1))^m}.
    \]
    To bound $A_m$, note that $t < 0$ and $q\norm{\alpha(\sigma)}_2^2 - 1 \ge 0$.
    Then $A_m \le 1$.
    For the lower bound, as in the proof of \Cref{lem:planted-concentration}, under the law $\bbU_n$, the corresponding random color profile satisfies
    \[
        \E{\norm{\alpha - \vecu}_2^2} = \frac{q - 1}{qn}.
    \]
    Set $\calE_n \defeq \set{\norm{\alpha - \vecu}_2^2 \le 2(q - 1)/(qn)}$.
    Then $\bbU_n(\calE_n) \ge 1/2$.
    For every $m \le Cn$ where $C > 0$ is a fixed constant, conditional on $\calE_n$,
    \[
        1 + \alpha_* t \ab(q\norm{\alpha(\sigma)}_2^2 - 1) \ge 1 - \frac{2 \alpha_* \abs{t} (q - 1)}{n}.
    \]
    For all sufficiently large $n$, $2\alpha_* \abs{t}(q - 1)/n \le 1/2$ and thus by $\log(1 - x) \ge -2x$ on $[0, 1/2]$,
    \[
        A_m \ge \E[\bbU_n]{\ab(1 - \frac{2\alpha_* \abs{t} (q - 1)}{n})^m\id{\calE_n}}\ge \frac{1}{2} \exp\ab(-4C \alpha_* \abs{t}(q - 1)) =: c_C.
    \]
    For $\overline A_n$, we first observe that
    \[
        \overline A_n = \E[\bbU_n]{\exp\ab(\frac{dnt}{2} \ab(q \norm{\alpha}_2^2 - 1))}.
    \]
    For a fixed $C > \lambda/2$, the same balanced-profile argument yields
    \[
        0 < c_C \le \overline A_n \le 1.
    \]
    Define the event $\calT_n \defeq \set{M \le Cn}$.
    Since $M \sim \Poisson(\lambda n/2)$ under $\bbQ_\cnt$, for any $\theta > 0$,
    \[
        \bbQ_\cnt(M > Cn) \le \e^{-\theta Cn} \E[\bbQ_\cnt]{\e^{\theta M}} = \exp\ab(-n\ab(C \theta - \lambda(\e^\theta - 1)/2)).
    \]
    Therefore
    \[
        \bbQ_\cnt\ab(\calT_n^c) \le \exp\ab(-n\ab(C \log(2C/\lambda) - C + \lambda/2))
    \]
    which is exponentially small.
    A similar argument applies to $\bbQ_\gbl$.

    Now we apply \Cref{prop:concentrated-mean-transfer} with $\bbR_n = \bbQ_\gbl$ and $\bbS_n = \bbQ_\cnt$ on the event $\calT_n$.
    By \Cref{lem:planted-concentration} for $\bbQ_\gbl$, for every fixed $b > 0$, there is $c_b > 0$ such that
    \[
        \bbQ_\gbl\ab(\abs{F_n - \E[\bbQ_\gbl]{F_n}} > bn) \le \e^{-c_b n}
    \]
    which supplies the concentration of $F_n$ under $\bbR_n$.
    The needed density is
    \[
        \frac{\d\bbS_n}{\d\bbR_n} = \frac{\overline A_n}{A_M}
    \]
    which is bounded on $\calT_n$ by the above bounds on $A_M$ and $\overline A_n$.
    To justify uniform integrability of $F_n/n$, note that there exists a fixed constant $L > 0$ such that
    \[
        \abs{F_n} = \abs{\log \calZ} \le LM.
    \]
    By the tail bound for $M$, $\sup_n \E{(M/n)^2} < \infty$ and thus $F_n/n$ is uniformly integrable.
    Therefore by \Cref{prop:concentrated-mean-transfer},
    \[
        \E[\bbQ_\cnt]{F_n} - \E[\bbQ_\gbl]{F_n} = o(n).
    \]
    Together with \Cref{lem:noisy-variational-functional}, we obtain
    \begin{align*}
        \lim_{n \to \infty} \frac{1}{n} \E[\bbQ_\gbl]{\log \calZ} = \sup_{\pi \in \scrP_{\vecu}} \calB_{d, t, s}(\pi). 
    \end{align*}
    
    Now let $\calS_n$ be the event that the Potts multigraph has no loops and no repeated edges and let
    \[
        \bbQ_\spl \defeq \bbQ_\gbl\ab(\cdot \mid \calS_n).
    \]
    Conditional on the hidden coloring $\sigma$, non-loop multiplicities are independent Poisson random variables with mean $\lambda_{\set{u, v}} = O(1/n)$ and loop multiplicities have means $\lambda_v = O(1/n)$.
    Therefore,
    \[
        \bbQ_\gbl\ab(\calS_n \mid \sigma) = \e^{-\sum_v \lambda_v} \prod_{\set{u, v}} \e^{-\lambda_{\set{u, v}}} \ab(1 + \lambda_{\set{u, v}}).
    \]
    Note that $\sum_v \lambda_v = O(1)$ and $\sum_{\set{u, v}} \lambda_{\set{u, v}}^2 = O(1)$.
    Together with $\log(1 + x) - x = O(x^2)$, we know that there exists a constant $c_\spl > 0$ such that
    \[
        \bbQ_\gbl\ab(\calS_n) = \sum_{\sigma \in [q]^n} \bbQ_\gbl(\sigma) \bbQ_\gbl\ab(\calS_n \mid \sigma) \ge c_\spl.
    \]
    By the conditioning case of \Cref{prop:concentrated-mean-transfer},
    \[
        \E[\bbQ_\spl]{F_n} = \E[\bbQ_\gbl]{F_n} + o(n).
    \]
    To identify the law $\bbQ_\spl$ precisely, an unordered pair has multiplicity $\Poisson(d/n)$ under the null Poisson law.
    Therefore conditional on its multiplicity being at most one,
    \[
        p_\spl = \frac{(d/n) \e^{-d/n}}{\e^{-d/n} + (d/n) \e^{-d/n}} = \frac{d}{n + d}.
    \]
    Thus under $\bbP_\src\ab(\cdot \mid \calS_n)$, the graph has law $\calG(n, d/(n + d))$.
    Moreover, for every event $\calA$,
    \[
        \bbQ_\gbl\ab(\calA \mid \calS_n) = \frac{\E[\bbP_\src]{\id{\calA} \id{\calS_n} \calZ}}{\E[\bbP_\src]{\id{\calS_n} \calZ}} = \frac{\E[\bbP_\src(\cdot \;|\; \calS_n)]{\id{\calA} \calZ}}{\E[\bbP_\src(\cdot \;|\; \calS_n)]{\calZ}}
    \]
    meaning that $\bbQ_\spl$ is exactly the global planted tilt of $\calG(n, d/(n + d))$ with the same observations.

    Now we transfer the reference probability from $p_0 = d/(n + d)$ to $p = d/n$.
    Let $\bbP_{p_0}$ and $\bbP_p$ denote the two simple-graph laws including the identical reference observation mechanism.
    For a graph with $m$ edges,
    \[
    \begin{aligned}
        \frac{\d\bbP_p}{\d\bbP_{p_0}} &= \ab(\frac{p}{p_0})^m \ab(\frac{1 - p}{1 - p_0})^{\binom{n}{2} - m} \\
        &= \ab(1 + \frac{d}{n})^m \ab(1 - \frac{d^2}{n^2})^{\binom{n}{2} - m}.
    \end{aligned}
    \]
    For sufficiently large $n$, $d^2/n^2 \le 1/2$ and therefore $\log \frac{\d\bbP_p}{\d\bbP_{p_0}} \ge -d^2$ by using the inequality $\log(1 - x) \ge -2x$ on $[0, 1/2]$.
    On $\set{m \le Cn}$, $\log \frac{\d\bbP_p}{\d\bbP_{p_0}} \le Cd$, so both density ratios are bounded on this event.
    Now define
    \[
        a_p \defeq \E[\bbP_p]{\calZ}, \qquad a_{p_0} \defeq \E[\bbP_{p_0}]{\calZ}.
    \]
    Since averaging over the reference observation labels gives $1$ for every spin assignment, they are also the graph first moments:
    \[
        a_p = \E[\calG(n, p)]{P_G(t)}, \qquad a_{p_0} = \E[\calG(n, p_0)]{P_G(t)}.
    \]
    Then by independence of possible edges,
    \[
        \forall r \in [0, 1], \quad a_r = \E[\bbU_n]{\prod_{i < j} \ab(1 + rt(q \id{\sigma(i) = \sigma(j)} - 1))}.
    \]
    For convenience, for every $\sigma \in [q]^n$,
    \[
        R(\sigma) \defeq \prod_{i < j} \ab(1 + rt\ab(q \id{\sigma(i) = \sigma(j)} - 1)).
    \]
    Using the color-profile representation,
    \[
        \sum_{i < j} \ab(q \id{\sigma(i) = \sigma(j)} - 1) = \frac{qn^2}{2} \norm{\alpha(\sigma) - \vecu}_2^2 - \frac{n(q - 1)}{2}.
    \]
    Together with $\log(1 + x) \le x$, for every $r \le d/n$ we obtain
    \[
    \begin{aligned}
        \log R(\sigma) &\le \frac{rtqn^2}{2} \norm{\alpha(\sigma) - \vecu}_2^2 - \frac{rtn(q - 1)}{2} \\
        &\le \frac{r n \abs{t} (q - 1)}{2} \\
        &\le \frac{d \abs{t} (q - 1)}{2}
    \end{aligned}
    \]
    which implies
    \[
        a_r = \E[\bbU_n]{R(\sigma)} \le \exp\ab(\frac{d \abs{t}(q - 1)}{2}).
    \]
    For the lower bound, put $H_{ij} = q \id{\sigma(i) = \sigma(j)} - 1$.
    It is clear that $\E{H_{ij}} = 0$ and $\E{H_{ij}^2} = q - 1$.
    By Jensen's inequality, we obtain that for every $r \in [0, d/n]$,
    \[
    \begin{aligned}
        \log a_r &= \log \E[\bbU_n]{R(\sigma)} \\
        &\ge \E[\bbU_n]{\log R(\sigma)} \\
        &\ge \sum_{i < j} \ab(rt \E{H_{ij}} - r^2 t^2 \E{H_{ij}^2}) \\
        &= -\binom{n}{2} r^2 t^2 (q - 1) \\
        &\ge -\frac{d^2 t^2 (q - 1)}{2}.
    \end{aligned}
    \]
    Therefore $a_p$ and $a_{p_0}$ are bounded both below and above by positive constants.
    Hence,
    \[
        \frac{\d\bbQ_\bin}{\d\bbQ_\spl} = \frac{a_{p_0}}{a_p} \frac{\d\bbP_p}{\d\bbP_{p_0}}
    \]
    which is bounded conditional on $\set{m \le Cn}$.

    As in the comparison of $\bbQ_\cnt$ and $\bbQ_\gbl$, for some large fixed constant $C > 0$, $\set{m \le Cn}$ occurs with probability $1 - o_n(1)$ under $\bbQ_\bin$. Concentration under $\bbQ_\spl$ follows from concentration under $\bbQ_\gbl$, and $F_n/n$ is uniformly integrable under both $\bbQ_\bin$ and $\bbQ_\spl$.
    Apply \Cref{prop:concentrated-mean-transfer} and we have
    \[
        \E[\bbQ_\bin]{F_n} = \E[\bbQ_\spl]{F_n} + o(n).
    \]
    Equivalently,
    \[
        \lim_{n \to \infty} \frac{1}{n} \E[\bbQ_\bin]{\log P_G(t) + \ell} = \sup_{\pi \in \scrP_{\vecu}} \calB_{d, t, s}(\pi).
    \]
    To bound $\log P_G(t)$, note that
    \[
        \frac{\d\bbQ_{n, t}}{\d\bbP_p}(G) = \frac{P_G(t)}{a_p}.
    \]
    Consequently, the Kullback-Leibler divergence between them is of the form $\KL{\bbQ_{n, t}}{\bbP_p} = \E{\log P_G(t) - \log a_p}$.
    Non-negativity of KL-divergence gives that
    \[
        \E[\bbQ_\bin]{\log P_G(t)} \ge \log a_p \ge -C
    \]
    for some fixed constant $C > 0$.
    Thus
    \[
        \limsup_{n \to \infty} \frac{1}{n} \E[\bbQ_\bin]{\ell} \le \limsup_{n \to \infty}\ab(\frac{1}{n} \E[\bbQ_\bin]{F_n} + \frac{C}{n}) = \sup_{\pi \in \scrP_{\vecu}} \calB_{d, t, s}(\pi). 
    \]
    Conditional on the graph and observation locations, the expectation of $\ell$ under its planted label law is a relative entropy and is nonnegative.
    By \Cref{lem:noisy-variational-functional}, there is a constant $C_* > 0$ independent of $s$ such that
    \[
        0 \le \sup_{\pi \in \scrP_{\vecu}} \calB_{d, t, s}(\pi) \le C_* s^2.
    \]
    Hence we have
    \[
        0 \le \frac{1}{s} \limsup_{n \to \infty} \frac{1}{n} \E{\ell} \le C_* s
    \]
    which tends to $0$ as $s$ goes down to $0$.
\end{proof}

\subsection{Planted overlap concentration}
For two independent replicas $\sigma, \tau$ drawn from the Gibbs distribution $\mu_{G, t}$, write
\[
    \rho_{a, b} \defeq \frac{1}{n} \abs{\set{v \mid \sigma(v) = a, \tau(v) = b}}, \qquad \rho_0 \defeq \vecu \otimes \vecu.
\]
We use \Cref{thm:free-energy-transfer} to prove the following concentration bound for the overlap.
\begin{lemma} \label{lem:strong-overlap-tail}
    Suppose that $d < d_\cond(q, w)$.
    For every fixed $\eta > 0$, there is $c = c_\eta > 0$ such that for all sufficiently large $n$,
    \[
        \E[G \sim \bbQ_{n, t}]{\mu_{G, t}^{\otimes 2}\ab(\normF{\rho - \rho_0} > \eta)} \le \e^{-cn}.
    \]
\end{lemma}
\begin{proof}
    We use the same independent counts $N_v \sim \Poisson(s)$ and the same observation positions for both replicas.
    Recall that each observation of a color $a$ produces a label according to
    \[
        C_{ab} = \frac{f_b(a)}{q} = \frac{1}{2q} + \frac{\id{a = b}}{2}.
    \]
    We write $C$ in the following equivalent form
    \[
        C = \theta \bfI + (1 - \theta) \frac{\one \one^\top}{q}
    \]
    where $\theta = 1/2$.
    Conditional on the revealed replicas and observation locations, these observation noises are independent.
    Let $\bbT$ denote this full experiment and let $\bbU$ keep the same law of $(G, \calI)$ but make all labels independent and uniform on $[q]$.
    Put
    \[
        J_v \defeq \id{N_v = 1}, \qquad p_s \defeq \Pr{N_v = 1} = s \e^{-s}.
    \]
    In addition, set $U = \set{v \;:\; J_v = 1}$.
    At each $v \in U$, we observe a pair $(B_v, B_v')$ from two replicas $\sigma$ and $\tau$.
    The average distribution of a noisy pair is
    \[
        \nu_{a, b} = \frac{1}{n} \sum_v C_{\sigma(v), a} C_{\tau(v), b} = (C^\top \rho C)_{a, b}.
    \]
    Note that this channel preserves the uniform distribution:
    \[
        C^\top \rho_0 C = \rho_0.
    \]
    Its eigenvalues are $1$ on constant vectors and $\theta = 1/2$ on their orthogonal complement.
    Consequently, for every matrix $A$,
    \[
        \normF{C^\top A C} \ge \theta^2 \normF{A}.
    \]
    Therefore for $A = \rho - \rho_0$, we have
    \begin{equation} \label{eq:Frobenius-norm-transfer}
        \normF{\nu - \rho_0} \ge \theta^2 \normF{\rho - \rho_0}.
    \end{equation}
    For fixed $\eta > 0$, define the bad event
    \[
        \calE_\eta \defeq \set{\normF{\rho - \rho_0} > \eta}.
    \]
    For a $q \times q$ matrix $A$, we have $\normF{A} \le q \max_{a, b} \abs{A_{a, b}}$.
    Thus, by \eqref{eq:Frobenius-norm-transfer}, on $\calE_\eta$ there is a coordinate $(a, b)$ such that
    \begin{equation} \label{eq:overlap-coordinate-bad-event}
        \abs{\nu_{a, b} - q^{-2}} > \frac{\theta^2 \eta}{q}.
    \end{equation}
    For each ordered label pair $(a, b)$, define
    \[
        S_{a, b} \defeq \sum_{v \in U} \ab(\id{B_v = a, B_v' = b} - q^{-2})
    \]
    and define the test event
    \[
        \calH \defeq \set{\max_{a, b} \abs{S_{a, b}} \ge \frac{1}{2} n p_s \frac{\theta^2 \eta}{q}}.
    \]
    Now, conditional on $G, \sigma$ and $\tau$, it holds that
    \[
        \E[\bbT]{S_{a, b} \mid G, \sigma, \tau} = n p_s \ab(\nu_{a, b} - q^{-2}).
    \]
    By Freedman's inequality (\Cref{lem:Freedman-inequality}), for every $r > 0$,
    \[
        \bbT\ab(\abs{S_{a, b} - \E[\bbT]{S_{a, b} \mid G, \sigma, \tau}} \ge r \mid G, \sigma, \tau) \le 2 \exp\ab(-\frac{r^2}{2(np_s + r/3)}).
    \]
    Conditional on $\calE_\eta$, we pick a coordinate $(a, b)$ satisfying \eqref{eq:overlap-coordinate-bad-event}.
    The absolute value of its conditional mean is at least $n p_s \theta^2 \eta/q$.
    If $\calH$ fails, the coordinate must deviate from its mean by at least $n p_s \theta^2 \eta/(2q)$.
    Therefore
    \[
        \bbT\ab(\calE_\eta \cap \calH^c) \le 2 \e^{-c_* n p_s}, \quad c_* = \frac{(\theta^2 \eta/q)^2}{8\ab(1 + \theta^2 \eta/(6q))}.
    \]
    On the other hand, under $\bbU$, every $S_{a, b}$ has mean $0$ and variance at most $n p_s$.
    By the union bound,
    \[
        \bbU\ab(\calH) \le 2q^2 \e^{-c_* n p_s}.
    \]
    Putting the two upper bounds together, there exists a constant $c_1 = c_1(q, \eta) > 0$ depending only on $q, \eta$ such that
    \[
        \bbT\ab(\calE_\eta \cap \calH^c) \le \e^{-c_1 n p_s}, \qquad \bbU\ab(\calH) \le \e^{-c_1 n p_s}.
    \]

    Now we use all observation records and write the locations as $\calI = (I_1, \ldots, I_N)$ and two label arrays as $\vecB, \vecB'$.
    Conditional on $G, \calI$,
    \[
    \begin{aligned}
        \bbT\ab(\vecB = \vecb \mid G, \calI) &= \E[\sigma \sim \mu_{G, t}]{\prod_{j = 1}^N C_{\sigma(I_j), b_j}} \\
        &= q^{-N} \E[\sigma \sim \mu_{G, t}]{\prod_{j = 1}^N f_{b_j}(\sigma(I_j))} \\
        &= q^{-N} L_{G, \calI}(\vecb).
    \end{aligned}
    \]
    Let $\bbT_\obs$ be the marginal law of $(G, \calI, \vecB, \vecB')$ under $\bbT$ after averaging over the hidden replicas.
    It is clear to see
    \[
        \frac{\d\bbT_\obs}{\d\bbU} = L_{G, \calI}(\vecB) L_{G, \calI}(\vecB') = \e^{\ell + \ell'}.
    \]
    By \Cref{thm:free-energy-transfer}, there exists a constant $K > 0$ such that
    \[
        \limsup_{n \to \infty} \frac{1}{n} \E[\bbT]{\ell} \le K s^2
    \]
    and the same holds for $\ell'$.
    Pick a sufficiently small fixed constant $s > 0$ such that
    \[
        K s^2 \le \frac{c_1 p_s}{32}
    \]
    and thus for sufficiently large $n$,
    \[
        \E{\ell} = \E{\ell'} \le \frac{c_1 p_s n}{16}.
    \]
    Define the event
    \[
        \calD \defeq \set{\ell \le \frac{c_1 p_s n}{4}, \ell' \le \frac{c_1 p_s n}{4}}.
    \]
    By \Cref{lem:planted-concentration}, there is a constant $c_2 > 0$ such that
    \[
        \bbT\ab(\calD^c) \le \bbT\ab(\ell > c_1 p_s n/4) + \bbT\ab(\ell' > c_1 p_s n/4) \le \e^{-c_2 n}
    \]
    by the union bound.
    On the other hand,
    \[
    \begin{aligned}
        \bbT\ab(\calH \cap \calD) &= \int_{\calH \cap \calD} \e^{\ell + \ell'} \d\bbU \\
        &\le \e^{c_1 p_s n/2} \bbU(\calH).
    \end{aligned}
    \]
    Then by the observation that $\calE_\eta \subseteq \ab(\calE_\eta \cap \calH^c) \cup \calD^c \cup (\calH \cap \calD)$,
    \[
    \begin{aligned}
        \bbT(\calE_\eta) &\le \bbT\ab(\calE_\eta \cap \calH^c) + \bbT\ab(\calD^c) + \bbT\ab(\calH \cap \calD) \\
        &\le \e^{-c_1 p_s n} + \e^{-c_2 n} + \e^{-c_1 p_s n/2} 
    \end{aligned}
    \]
    which is exponentially small in $n$.
    Therefore we conclude the lemma.
\end{proof}

\section{Complex Local Moments and a Fixed Graph Truncation} \label{sec:local-moment}

With the concentration estimates in \Cref{sec:concentration} in hand, we calculate the local moments for Potts antiferromagnets on sparse \Erdos-\Renyi random graphs $\calG(n, d/n)$.
These local moments play a central role in the proof of zero-freeness in \Cref{sec:zero-freeness}.

Recall that $\rho_0 = \vecu \otimes \vecu$ and, for two replicas $\sigma$ and $\tau$,
\[
    \forall a,b \in [q], \qquad \rho_{a, b}(\sigma, \tau) = \frac{1}{n}\abs{\set{v : \sigma(v) = a, \tau(v) = b}}.
\]
For a small convex ball $B$ around $\rho_0$ in the probability simplex on $[q]^2$, let
\[
    H_{G, B}(z, z') \defeq q^{-2n} \sum_{\sigma, \tau \in[q]^n : \rho(\sigma, \tau) \in B} \prod_{\set{u, v} \in E} K_z(\sigma(u), \sigma(v)) K_{z'}(\tau(u), \tau(v)).
\]
It is easy to verify that $H_{G, B}(z, z')$ is a polynomial on $\bbC \times \bbC$ and $H_{G, B}(t, t) = P_G(t)^2 \mu_{G, t}^{\otimes 2}(\rho \in B)$.
For analysis, we extend the definition of the first moment to the complex plane by $a_n(z) \defeq \E{P_G(z)}$ and set 
\begin{equation} \label{eq:local-moment-parameters}
\begin{aligned}
    A_d(z) &\defeq -\frac{1}{2} \log(1 - dz) - \frac{dz}{2} - \frac{d^2 z^2}{4}, \\
    a(z) &\defeq \exp\ab((q - 1)A_d(z)), \\
    \delta_\iota(z) &\defeq (q - 1) z^\iota, \quad \text{and} \quad \mu_\iota \defeq \frac{d^\iota}{2\iota}.
\end{aligned}
\end{equation}
\begin{remark}
    To ensure that the terms are well-defined, we remark here that whenever $\Re(1 - dz) > 0$, the logarithm $\log(1 - dz)$ in $A_d(z)$ is the analytic branch that is real on the positive real axis.
\end{remark}

The central argument of this section is the following lemma about the local moments of antiferromagnetic Potts models on $\calG(n, d/n)$.
\begin{lemma} \label{lem:Erdos-Renyi-local-moments}
    Fix $q \ge 2, d > 0$ and $t \in (-1/(q - 1), 0)$ with $dt^2 < 1$.
    There exist a sufficiently small ball $B$ about $\rho_0$ with closure in the interior of the probability simplex, and a complex disk $U$ about $t$ such that locally uniformly for all $z,z' \in U$,
    \begin{equation} \label{eq:ER-local-moment-limits}
    \begin{aligned}
        \E{P_G(z)} &\longrightarrow a(z), \\
        \E{H_{G, B}(z,z')} & \longrightarrow a(z) a(z') \exp\ab(\sum_{\iota \ge 3} \mu_\iota \delta_\iota(z) \delta_\iota(z')).
    \end{aligned}
    \end{equation}
    Moreover, for every fixed integer $L \ge 3$ and non-negative integers $k_3, \ldots, k_L$, locally uniformly for $x \in U$,
    \begin{equation} \label{eq:ER-cycle-mixed-moments}
        \frac{\E{P_G(x) \prod_{\iota = 3}^L (X_\iota)_{k_\iota}}}{a_n(x)} \longrightarrow \prod_{\iota = 3}^L \ab(\mu_\iota(1 + \delta_\iota(x)))^{k_\iota},
    \end{equation}
    where $X_k$ counts unoriented simple cycles of length $k$ and $(X)_k \defeq X(X - 1) \cdots (X - k + 1)$ with the convention $(X)_0 = 1$.
    Moreover, on each compact subset of $U$, the denominator is nonzero for all sufficiently large $n$.
\end{lemma}
\begin{proof}
    Now we first expand the edge expectation at a fixed empirical profile.
    Let $Q$ be a symmetric complex $m \times m$ matrix with all diagonal entries equaling $D_Q$.
    For a sequence $s_1, \ldots, s_n \in [m]$, set $p_u \defeq \abs{\set{i \;: \; s_i = u}}/n$ and
    \[
        W_{n, Q}(p) \defeq \prod_{i < j} \ab(1 + \frac{d}{n} Q_{s_i, s_j}).
    \]
    We consider the power series of the logarithm term $\log W_{n, Q}(p)$.
    Assume that the entries of $Q$ range over a bounded set.
    Then for all sufficiently large $n$, all coefficients in this power series are well defined.
    Thus uniformly over the entire profile simplex,
    \begin{equation} \label{eq:ER-finite-profile-expansion}
        \log W_{n, Q}(p) = \frac{dn}{2} p^\top Q p - \frac{d}{2} D_Q - \frac{d^2}{4} \sum_{u, v} p_u p_v Q_{u, v}^2 + O(n^{-1}).
    \end{equation}
    To see this expansion, observe that
    \[
    \begin{aligned}
        \sum_{i < j} Q_{s_i, s_j} &= \frac{n^2}{2} p^\top Q p - \frac{n}{2} D_Q, \\
        \sum_{i < j} Q_{s_i, s_j}^2 &= \frac{n^2}{2} \sum_{u, v} p_u p_v Q_{u, v}^2 - \frac{n}{2} D_Q^2.
    \end{aligned}
    \]
    The diagonal correction of the second order is $O(n^{-1})$ after multiplication by $d^2/(2n^2)$ and the terms of order $\ge 3$ in the logarithm sum to $O(n^2 \cdot n^{-3}) = O(n^{-1})$.

    Now we turn to the first moment.
    Put $A_{a, b} = q \id{a = b} - 1$ and let $r = r(\sigma)$ be the empirical color profile of $\sigma$.
    By the edge independence of $\calG(n, d/n)$,
    \[
        a_n(z) = \E[\bbU_n]{W_{n,zA}(r)}.
    \]
    Here recall that $\bbU_n$ is the uniform law on $[q]^n$.
    By definition of $A$, $A \one = 0, A_{a, a} = q - 1$ and
    \[
        r^\top A r = q\norm{r - \vecu}_2^2, \qquad \frac{1}{q^2} \sum_{a, b} A_{a, b}^2 = q - 1.
    \]
    With $Y_n = \sqrt{qn}(r - \vecu)$, the above second-order estimate for $\log W_{n, zA}(r)$ implies that uniformly for bounded $Y_n$ and bounded $z$,
    \begin{equation} \label{eq:ER-first-profile-expansion}
        \log W_{n, zA}(r) = \frac{dz}{2} \norm{Y_n}_2^2 - \frac{(q - 1)dz}{2} - \frac{(q - 1) d^2 z^2}{4} + o(1).
    \end{equation}
    Under $\bbU_n$, the covariance of $Y_n$ is $\bfI - q^{-1} \one \one^\top$.
    The multinomial central limit theorem therefore provides a standard Gaussian limit on the $(q - 1)$-dimensional subspace $\one^\perp$.
    In particular,
    \[
        \norm{Y_n}_2^2 \dlimit \chi^2_{q - 1}
    \]
    where $\chi^2_{q - 1}$ is the law of $G_1^2 + \cdots + G_{q - 1}^2$ for independent standard Gaussian variables $G_j \sim \calN(0, 1)$.

    Now we justify the expectation and the uniformity in the complex parameter.
    Choose $U$ so that
    \[
        \overline U \subseteq \set{z \;:\; \Re z < 0}.
    \]
    Therefore, in \eqref{eq:ER-finite-profile-expansion}, the terms other than $(dn/2) r^\top (zA) r$ are uniformly bounded over all $r$ and $z \in \overline U$.
    Consequently, there are constants $c, C > 0$ such that for all sufficiently large $n$,
    \begin{equation} \label{eq:ER-first-uniform-bound}
        \abs{W_{n, zA}(r)} \le C\e^{-c\norm{Y_n}_2^2}.
    \end{equation}
    Now we show how to pass from the central limit theorem to locally uniform convergence of these expectations.
    Fix a compact parameter set $K \subset U$, and let $Y$ be the standard Gaussian vector on $\one^\perp$.
    Thus $Y_n \dlimit Y$ under $\bbU_n$.
    Define
    \[
        F_z(y) = \exp\ab(\frac{dz}{2} \norm{y}_2^2 - \frac{(q - 1) dz}{2} - \frac{(q - 1)d^2 z^2}{4}).
    \]
    For a fixed $M \ge 1$, choose a continuous function $\chi_M : \one^\perp \to [0, 1]$ equal to one on $\set{\norm{y}_2\le M}$ and zero on $\set{\norm{y}_2 \ge M + 1}$, and set $f_{M, z}(y) = \chi_M(y) F_z(y)$.
    With $\chi_M$, we can cut off $Y_n$ and apply the weak convergence to this cutoff.

    The profile expansion can be integrated uniformly after this cutoff; indeed, $A_{a, b}^2 = 1 + q(q - 2) \id{a = b}$ gives the exact identity
    \[
        \sum_{a, b} r_a r_b A_{a, b}^2 = q - 1 + q(q - 2)\norm{r - \vecu}_2^2 = q - 1 + \frac{q - 2}{n} \norm{Y_n}_2^2.
    \]
    Then we write \eqref{eq:ER-finite-profile-expansion} in the following form
    \[
        \log W_{n, zA}(r) = \log F_z(Y_n) + R_{n, z}(r), \quad \text{where} \quad \sup_{z\in K, \norm{Y_n}_2 \le M + 1} \;\abs{R_{n, z}(r)} \le \frac{C_K(1 + (M + 1)^2)}{n}.
    \]
    The functions $F_z$ are uniformly bounded on $K \times \set{\norm{y}_2 \le M + 1}$.
    Using $\abs{\e^u - 1} \le \e^{\abs u} - 1$, for fixed $M$,
    \begin{equation} \label{eq:ER-first-cutoff-replacement}
        \sup_{z \in K} \abs{\E[\bbU_n]{\chi_M(Y_n) W_{n, zA}(r)} - \E[\bbU_n]{f_{M, z}(Y_n)}} \longrightarrow 0.
    \end{equation}
    The central limit theorem gives $\E[\bbU_n]{f_{M, z}(Y_n)} \to \E{f_{M, z}(Y)}$ for each fixed $z$ by applying weak convergence to the real and imaginary parts of the bounded continuous function $f_{M, z}$.
    Now to make this uniform in $z$, we choose a compact convex $K' \subset U$ containing $K$, which is possible because $U$ is a disk.
    On $K' \times \set{\norm{y}_2 \le M + 1}$, the derivative
    \[
        \partial_z F_z(y) = \ab(\frac{d}{2} \norm{y}_2^2 - \frac{(q - 1)d}{2} - \frac{(q - 1)d^2 z}{2}) F_z(y)
    \]
    is uniformly bounded.
    Then there is a constant $L_{M, K} < \infty$ such that
    \[
        \forall z, z' \in K, \quad \sup_{y \in \one^\perp} \abs{f_{M, z}(y) - f_{M, z'}(y)} \le L_{M, K} \abs{z - z'}.
    \]
    Take a finite $\eta$-net $z_1, \ldots, z_N$ of $K$.
    We apply this upper bound to both expectations and obtain that
    \[
        \sup_{z \in K} \abs{\E[\bbU_n]{f_{M, z}(Y_n)} - \E{f_{M, z}(Y)}} \le \max_{j = 1, \ldots, N} \abs{\E[\bbU_n]{f_{M, z_j}(Y_n)} - \E{f_{M, z_j}(Y)}} + 2 \eta L_{M, K}.
    \]
    For fixed $M, \eta$, the finite maximum tends to zero as $n$ goes to $\infty$.
    Let $\eta$ go down to $0$.
    Together with \eqref{eq:ER-first-cutoff-replacement}, we conclude uniform convergence of the cutoff expectations for each fixed $M$.

    To remove the cutoff, since $K \subseteq \set{\Re z < 0}$, there are constants $c_K, C_K > 0$ such that $\abs{F_z(y)} \le C_K \e^{-c_K\norm{y}_2^2}$ uniformly for $z \in K$ and all $y$.
    With \eqref{eq:ER-first-uniform-bound}, it holds that
    \[
    \begin{aligned}
        \sup_{z \in K} \E[\bbU_n]{\ab(1 - \chi_M(Y_n)) \abs{W_{n, zA}(r)}} &\le C_K \e^{-c_K M^2}, \\
        \sup_{z \in K} \E{(1 - \chi_M(Y)) \abs{F_z(Y)}} &\le C_K \e^{-c_K M^2}.
    \end{aligned}
    \]
    Combining these bounds gives
    \[
        \limsup_{n \to \infty} \sup_{z \in K} \abs{a_n(z) - \E{F_z(Y)}} \le 2C_K \e^{-c_K M^2}
    \]
    which tends to $0$ as $M$ goes to $\infty$.
    Since $\norm{Y}_2^2 \sim \chi_{q - 1}^2$, we obtain locally uniformly for $z \in U$
    \[
    \begin{aligned}
        a_n(z) &\longrightarrow \exp\ab(-\frac{(q - 1)dz}{2} - \frac{(q - 1) d^2 z^2}{4}) \E{\e^{(dz/2)\chi^2_{q - 1}}} \\
        & = (1 - dz)^{-(q - 1)/2}\exp\ab(-\frac{(q - 1)dz}{2} - \frac{(q - 1) d^2 z^2}{4}) = a(z).
    \end{aligned}
    \]
    Note that the Gaussian integral holds whenever $\Re(dz) < 1$ with the branch specified above, and since $a$ is analytic and nowhere zero, local uniform convergence also gives the asserted eventual non-vanishing of $a_n$ on compact subsets of $U$.

    Next, we prove the result for the second moment.
    Index the $m = q^2$ pair types by $u = (a, b)$ and $v = (a', b')$ and define
    \[
        Q_{u, v} \defeq z A_{a, a'} + z' A_{b, b'} + z z' A_{a, a'} A_{b, b'}.
    \]
    The matrix $Q$ has zero row sums ($Q \one = 0$) and constant diagonal $D_Q = (q - 1)(z + z') + (q - 1)^2 z z'$.
    Thus an edge contributes $K_z(a, a') K_{z'}(b, b') = 1 + Q_{u, v}$.
    Let $\rho$ be the empirical profile of $n$ independent uniform pair types. Then
    \[
        \E{H_{G, B}(z, z')} = \E{\id{\rho \in B} W_{n, Q}(\rho)}.
    \]
    For the row and column marginals $r_a = \sum_b \rho_{a, b}$ and $c_b = \sum_a \rho_{a, b}$, by direct calculation,
    \[
        \rho^\top Q \rho = z \ab(q \norm{r}_2^2 - 1) + z' \ab(q \norm{c}_2^2 - 1) + z z' \ab(q^2 \normF{\rho}^2 - q \norm{r}_2^2 - q\norm{c}_2^2 + 1).
    \]
    Define $h(\rho) = -\sum_{a, b} \rho_{a, b} \log \rho_{a, b}$ and the entropy-energy rate
    \[
        \Phi_{z, z'}(\rho) \defeq h(\rho) - 2\log q + \frac{d}{2} \rho^\top Q \rho.
    \]
    Since $Q \one = 0$, the uniform profile $\rho_0$ is stationary for every $z, z'$.
    The tangent space $T = \set{v \in \mathbb R^{q \times q} \;:\; \sum_{a, b} v_{a, b} = 0}$ is the orthogonal sum of the row, column and interaction spaces
    \[
    \begin{aligned}
        T_\row &= \set{v \;:\; v_{a, b} = s_a, \sum_a s_a = 0},\\
        T_\col &= \set{v \;:\; v_{a, b} = s_b, \sum_b s_b = 0},\\
        T_\itr &= \set{v \;:\; \sum_b v_{a, b} = 0 \text{ for all } a, \sum_a v_{a, b} = 0 \text{ for all }b}.
    \end{aligned}
    \]
    Their dimensions are $q - 1, q - 1$ and $(q - 1)^2$ respectively.
    Set $J = \one \one^\top$.
    We can write $Q$ as
    \[
        Q = z(A \otimes J) + z'(J \otimes A) + z z'(A \otimes A).
    \]
    Recall that $A = q \bfI - J$, leading to the fact that the eigenvalues of $Q$ on these three spaces are $q^2 z, q^2 z'$ and $q^2 z z'$.
    Meanwhile for $v \in T$ near zero,
    \[
        h(\rho_0 + v) - 2\log q = -\frac{q^2}{2} \normF{v}^2 + O\ab(\normF{v}^3).
    \]
    Decompose $v = v_\row + v_\col + v_\itr$ on $T_\row, T_\col$ and $T_\itr$ respectively.
    Then we also have the following decomposition for the entropy-energy rate
    \begin{equation} \label{eq:ER-local-rate-expansion}
        \Phi_{z, z'}(\rho_0 + v) = -\frac{q^2}{2}\ab((1 - dz) \normF{v_\row}^2 + (1 - dz') \normF{v_\col}^2 + (1 - dzz')\normF{v_\itr}^2) + O\ab(\normF{v}^3).
    \end{equation}
    When $z = z' = t$, the three coefficients inside the parentheses have positive real parts since $t < 0$ and $d t^2 < 1$.
    Shrink $U$ so that this positivity holds uniformly on $\overline U \times \overline U$ and for some $\eta > 0$, $d \abs{z z'} \le 1 - \eta$ there.
    Then we pick a fixed ball $B$ about $\rho_0$ with closure in the interior of the simplex and $c_0 > 0$ such that by \eqref{eq:ER-local-rate-expansion},
    \begin{equation} \label{eq:ER-local-quadratic-gap}
        \forall \rho \in \overline B, z, z' \in \overline U, \quad \Re \Phi_{z, z'}(\rho) \le -c_0 \normF{\rho - \rho_0}^2.
    \end{equation}
    To control the contribution from large values of $\sqrt{n}(\rho - \rho_0)$, we state the following tail estimates.
    By Stirling bounds uniformly on $\overline B$,
    \[
        \Pr{\rho = p} = q^{-2n} \frac{n!}{\prod_u (n p_u)!} \le C n^{-\frac{m - 1}{2}} \e^{n(h(p) - \log m)}.
    \]
    Therefore, by the correction term in \eqref{eq:ER-finite-profile-expansion} and \eqref{eq:ER-local-quadratic-gap},
    \begin{equation} \label{eq:ER-weighted-type-bound}
        \Pr{\rho = p} \abs{W_{n, Q}(p)} \le C n^{-\frac{m - 1}{2}} \exp\ab(- c_0 n \normF{p - \rho_0}^2).
    \end{equation}
    Set $X_n = \sqrt{n} (\rho - \rho_0) \in T$.
    For all possible empirical profiles $\rho$, the value of $X_n$ must lie in a translate of a fixed $(m - 1)$-dimensional lattice scaled by $n^{-1/2}$.
    We compare lattice cells of volume proportional to $n^{-(m - 1)/2}$ and diameter $O(n^{-1/2})$ with a Gaussian integral.
    Then we can bound the sum of \eqref{eq:ER-weighted-type-bound} over $\normF{X_n} > M$ by
    \[
        C_1 \int_{y \in T, \normF{y} > M - C_2} \e^{-c_1 \normF{y}^2} \d{y}.
    \]
    Here $C_1, C_2, c_1$ are positive constants and $M > C_2$.
    When $M$ goes to $\infty$, this upper bound tends to $0$ uniformly for all admissible $n, z$ and $z'$.

    Now we evaluate the limit of $X_n$.
    Observe that under the uniform pair-type law, $X_n$ converges to a centered Gaussian $X$ on $T$ with covariance $q^{-2} \bfI_T$.
    Then for bounded $X_n$, by $Q \one = 0$ and \eqref{eq:ER-finite-profile-expansion},
    \[
        \log W_{n, Q}(\rho) = \frac{d}{2} X_n^\top Q X_n + J_0(z, z') + o(1)
    \]
    where
    \[
        J_0(z, z') \defeq -\frac{d}{2} D_Q - \frac{d^2}{4q^4} \sum_{u, v} Q_{u, v}^2.
    \]
    For independent uniform colors $a, b, a', b' \in [q]$, $A_{a, a'}$ and $A_{b, b'}$ are independent and centered random variables and have second moment $q - 1$.
    Therefore every cross term in the square of $Q_{u, v}$ averages to $0$ and
    \[
        \frac{1}{q^4} \sum_{u, v} Q_{u, v}^2 = (q - 1)(z^2 + (z')^2) + (q - 1)^2 z^2 (z')^2.
    \]
    For all sufficiently large $n$, bounded fluctuation sets lie in $B$.
    Then by the central limit theorem with the above tail bound, it holds that locally uniformly,
    \[
        \E{H_{G, B}(z, z')} \longrightarrow \e^{J_0(z, z')} \E{\exp\ab(\frac{d}{2} X^\top Q X)}.
    \]
    As in the first-moment argument, uniformity on bounded fluctuation sets follows by continuous cutoffs and finite parameter nets.
    Therefore,
    \[
        \E{\exp\ab(\frac{d}{2} X^\top Q X)} = (1 - dz)^{-(q - 1)/2} (1 - dz')^{-(q - 1)/2} (1 - dzz')^{-(q - 1)^2/2}.
    \]
    Multiplying by $\e^{J_0(z, z')}$ gives
    \[
        a(z) a(z') \exp\ab((q - 1)^2 A_d(zz'))
    \]
    and finally since $d\abs{z z'} < 1$,
    \[
        (q - 1)^2 A_d(zz') = (q - 1)^2 \sum_{\iota \ge 3} \frac{d^\iota (zz')^\iota}{2\iota} = \sum_{\iota \ge 3} \mu_\iota \delta_\iota(z) \delta_\iota(z')
    \]
    with local uniform convergence of the series.
    Thus we conclude the limit for the second-moment estimate.

    To conclude \eqref{eq:ER-cycle-mixed-moments}, let $F$ be a fixed simple graph on $v$ specified vertices of $[n]$ with $e$ specified edges, where $v, e$ do not depend on $n$.
    We use $\set{F \subseteq G}$ to denote the event that these edges are present in $G$.
    Define
    \[
        Z_F(x) \defeq q^{-v} \sum_{\alpha \in [q]^{V(F)}} \prod_{\set{i, j} \in E(F)} K_x(\alpha(i), \alpha(j)).
    \]
    We claim that locally uniformly for all $x \in U$,
    \begin{equation} \label{eq:ER-prescribed-subgraph}
        \E{P_G(x) \id{F \subseteq G}} = \ab(\frac{d}{n})^e \ab(a(x)Z_F(x) + o(1)).
    \end{equation}
    In particular, for fixed $F$, the L.H.S. is $O(n^{-e})$ uniformly on compact subsets of $U$.
    To prove this claim, consider the law under $\bbU_n$ conditional on $\sigma|_{V(F)} = \alpha$.
    Let $N(\alpha)$ be the vector of prescribed color counts and $\widehat r$ be the empirical profile of the other $n - v$ spins.
    The following identity then holds
    \[
        \sqrt{q n}(r - \vecu) = \sqrt{\frac{n - v}{n}} \sqrt{q(n - v)}(\widehat r - \vecu) + \sqrt{\frac qn}(N(\alpha) - v \vecu).
    \]
    Observe that
    \[
        \norm{N(\alpha) - v \vecu}_2^2 = \sum_a N(\alpha)_a^2 - \frac{v^2}{q} \le v^2\ab(1 - \frac{1}{q})
    \]
    which is of constant order.
    Therefore the second term of $\sqrt{q n}(r - \vecu)$ is $O(n^{-1/2})$.
    The same Gaussian limit then holds under every such conditioning.
    Similar to \eqref{eq:ER-first-uniform-bound}, the conditional expectation of $W_{n, xA}(r)$ still tends to $a(x)$, uniformly over the finitely many $\alpha$ and compact subsets of $U$.
    Removing the $e$ prescribed edges from the background product divides it by
    \[
        \prod_{\set{i, j} \in E(F)} \ab(1 + \frac{d}{n} x A_{\alpha(i),\alpha(j)}) = 1 + O\ab(n^{-1})
    \]
    uniformly on those sets, and thus leaves its limiting expectation unchanged.
    To conclude the claim, consider every prescribed edge.
    For each prescribed edge $\set{i, j} \in E(F)$, the graph expectation supplies the factor $(d/n) K_x(\alpha(i), \alpha(j))$.
    Averaging these bounded factors over $\alpha$ proves \eqref{eq:ER-prescribed-subgraph}.

    Now we expand $\prod_{\iota = 3}^L (X_\iota)_{k_\iota}$ as the sum over lists of cycles, which are ordered within each length and distinct within each list.
    Firstly consider vertex-disjoint lists.
    Write $s = \sum_{\iota = 3}^L \iota k_\iota$.
    Their number is
    \[
        \frac{(n)_s}{\prod_{\iota = 3}^L (2\iota)^{k_\iota}}.
    \]
    Regard $K_x$ as a $q \times q$ matrix. For an $\iota$-cycle $C_\iota$, we have
    \[
        Z_{C_\iota}(x) = \tr\ab((K_x / q)^\iota) = 1 + (q - 1)x^\iota = 1 + \delta_\iota(x).
    \]
    To show this, note that $K_x/q = J/q + x(\bfI_q - J/q)$ and therefore it has eigenvalue $1$ on the constant vectors and eigenvalue $x$ on their orthogonal complement.
    The spin sums factor over disjoint cycles.
    By \eqref{eq:ER-prescribed-subgraph}, the total contribution of vertex-disjoint lists therefore tends to
    \[
        a(x) \prod_{\iota = 3}^L \ab(\frac{d^\iota}{2\iota} \ab(1 + \delta_\iota(x)))^{k_\iota}.
    \]
    To control intersecting lists, observe that their union has minimum degree at least $2$ and some connected component contains two distinct simple cycles.
    Such a component has strictly more edges than vertices: otherwise all its degrees would equal two and it would be a single cycle.
    Thus every intersecting union shape has $e \ge v+1$.
    
    We index the cycle positions by $(\iota, j)$ where $3 \le \iota \le L$ and $1 \le j \le k_\iota$.
    Define a \emph{shape} as the union graph together with the cycle occupying each of these positions with possible vertex relabeling that preserves every cycle position.
    The number of shapes is bounded independently of $n$.
    Precisely, temporarily choose a starting vertex and an orientation for each cycle, giving $s = \sum_\iota \iota k_\iota$ formal vertex occurrences.
    We identify occurrences that represent the same vertex and this gives a partition of this fixed $s$-element set.
    There are only finitely many such partitions and we retain only those producing simple cycles distinct within each length and forget the temporary starting vertices and orientations to produce all admissible shapes.
    Let $\calH_\cap$ be the resulting finite collection of intersecting shapes and for $H \in \calH_\cap$, set $F_H$ as its underlying graph and write $v_H \defeq \abs{V(F_H)}, e_H \defeq \abs{E(F_H)}$.
    By the above argument, $v_H$ and $e_H$ are at most $s$ and $e_H \ge v_H + 1$.

    Given a representative of $H$ on $v_H$ vertices, there is an injective map $\varphi : V(F_H) \to [n]$ determining the entire cycle list since the cycle positions are part of $H$.
    Conversely, every list of shape $H$ is obtained from such a map and hence the number of lists of shape $H$ is at most $(n)_{v_H} \le n^{v_H}$.

    Now fix a compact set $K \subset U$.
    Observe that the graph law and $P_G$ are invariant under relabeling vertices.
    By \eqref{eq:ER-prescribed-subgraph}, uniformly over every injection $\varphi$,
    \[
        \E{P_G(x) \id{\varphi(F_H) \subseteq G}} = \ab(\frac{d}{n})^{e_H} \ab(a(x) Z_{F_H}(x) + o_K(1)).
    \]
    The fixed polynomial $Z_{F_H}$ and $a$ are bounded on $K$ and thus there is a positive constant $C_{H, K} < \infty$ such that, for all sufficiently large $n$,
    \[
        \sup_{x \in K, \varphi \text{ injective}} \abs{\E{P_G(x) \id{\varphi(F_H) \subseteq G}}} \le C_{H, K} n^{-e_H}.
    \]
    We mark here that $\calH_\cap$ is finite and hence the lower threshold on $n$ can be chosen simultaneously for all its shapes.

    Let $\scrL_n^\cap$ be the intersecting cycle lists on $[n]$ and $F(\calC)$ be the union graph of a list $\calC$.
    All cycles in $\calC$ are present exactly when $F(\calC) \subseteq G$.
    Consequently, the intersecting contribution is
    \[
        R_n(x) \defeq \sum_{\calC \in \scrL_n^\cap} \E{P_G(x) \id{F(\calC) \subseteq G}}.
    \]
    We now put the above arguments together.
    By the triangle inequality,
    \begin{equation} \label{eq:ER-intersecting-cycle-error}
    \begin{aligned}
        \sup_{x \in K} \abs{R_n(x)} &\le \sum_{H \in \calH_\cap} C_{H, K} n^{v_H - e_H} \\
        &\le \frac{1}{n} \sum_{H \in \calH_\cap} C_{H, K} = O_K(n^{-1}).
    \end{aligned}
    \end{equation}
    Constants here depend on $q, d, L, k_\iota$ and $K$.
    For complex $x$, we have bounded the absolute value of each weighted expectation.
    Together with \eqref{eq:ER-intersecting-cycle-error}, the vertex-disjoint contribution gives the desired locally uniform limit for the numerator.
    Finally, $\min_{x \in K} \abs{a(x)} > 0$ and $a_n \to a$ uniformly on $K$, so $\abs{a_n(x)} \ge \frac{1}{2} \min_K \abs{a}$ there for all sufficiently large $n$.
    Hence dividing by $a_n(x)$ preserves uniform convergence on $K$ and concludes \eqref{eq:ER-cycle-mixed-moments}, which leads to the full lemma.
\end{proof}

\subsection{A local two-replica law and concentration}
Now we establish the concentration property under the local two-replica law.
In this part, we keep the assumptions and the ball $B$ from \Cref{lem:Erdos-Renyi-local-moments}.
Moreover, we take $B$ to be an open Frobenius ball of radius $r_B > 0$ about $\rho_0$ in the probability simplex $\Delta_{q^2}$ with closure in its relative interior.
For simplicity, let $\bbP_n$ denote the law of $G \sim \calG(n, d/n)$ and set
\[
    P \defeq P_G(t), \qquad H \defeq H_{G, B}(t, t), \qquad b_{n, B} \defeq \E[\bbP_n]{H}.
\]
By \Cref{lem:Erdos-Renyi-local-moments},
\begin{equation} \label{eq:truncation-normalizers}
    a_n(t) \longrightarrow a(t) > 0, \qquad b_{n, B} \longrightarrow b_B(t) \defeq a(t)^2\exp\ab(\sum_{\iota \ge 3} \mu_\iota \delta_\iota(t)^2) > 0.
\end{equation}
For all sufficiently large $n$, both normalizers, $a_n(t)$ and $b_{n, B}$, are bounded above and away from zero.
With a slight abuse of the notation in \Cref{sec:statistical-physics-benchmark}, we use $\bbQ_{n, t}$ for the graph marginal of the single-replica planted law and introduce the local two-replica graph law $\bbQ_{n, B}$ according to $H$, \IE,
\begin{equation} \label{eq:truncation-planted-graph-laws}
    \frac{\d\bbQ_{n, t}}{\d\bbP_n}(G) = \frac{P}{a_n(t)} \qquad \text{and} \qquad \frac{\d\bbQ_{n, B}}{\d\bbP_n}(G) = \frac{H}{b_{n, B}}.
\end{equation}
To make $\bbQ_{n, t}$ and $\bbQ_{n, B}$ well-defined, we take $n$ sufficiently large.

To measure the mass near or outside the boundary of $B$, define
\begin{equation} \label{eq:soft-overlap-truncation}
    \psi_B(\rho) \defeq \distF(\rho, \Delta_{q^2} \setminus B) = \max \set{r_B - \normF{\rho - \rho_0}, 0}, \qquad R_G \defeq \E[\mu_{G, t}^{\otimes 2}]{\exp\ab(-n\psi_B(\rho))}.
\end{equation}
Directly from the definition, $0 \le \psi_B \le r_B$ and $\psi_B$ vanishes outside $B$.
Therefore we have the following trivial bounds
\begin{equation} \label{eq:soft-overlap-basic-bounds}
    \e^{-r_B n} \le R_G \le 1, \qquad \mu_{G, t}^{\otimes 2}(\rho \notin B) \le R_G, \qquad 0 \le P^2 - H \le R_G P^2.
\end{equation}
It is guaranteed that $\log R_G$ is finite on every graph.

We now state the following concentration bound for $\log R_G$ under $\bbQ_{n, B}$.
\begin{lemma}[Concentration under the local two-replica law] \label{lem:local-pair-concentration}
    For every fixed $b > 0$, there is a constant $c_b > 0$ such that for all sufficiently large $n$,
    \[
        \bbQ_{n, B}\ab(\abs{\log R_G - \E[\bbQ_{n, B}]{\log R_G}} > bn) \le \e^{-c_b n}.
    \]
    Set $k_- = 1 + (q - 1) t, k_+ = 1 - t$ and $K_{\e} = dk_+^2$.
    For either $\nu_n = \bbQ_{n, t}$ or $\nu_n = \bbQ_{n, B}$, for every $s \ge 0$ and $C > 0$,
    \begin{equation} \label{eq:truncation-weighted-edge-tail}
        \E[\nu_n]{\e^{sM} \id{M > Cn}} \le \exp\ab(n\ab(K_\e(\e^{s + 1} - 1) - C))
    \end{equation}
    where $M = \abs{E(G)}$ is the random variable denoting the number of present edges.
    In particular, if $C \ge K_{\e}(\e^2 - 1) + 2$, the R.H.S. of \eqref{eq:truncation-weighted-edge-tail} is at most $\e^{-2n}$ for every $0 \le s \le 1$.
\end{lemma}
\begin{proof}
    We first describe the latent variables under $\bbQ_{n, B}$.
    Define the following joint law on graphs and ordered replica pairs by
    \[
        \widehat \bbQ_{n, B}(G, \sigma, \tau) = \frac{\bbP_n(G) q^{-2n}}{b_{n, B}} \id{\rho(\sigma, \tau) \in B} \prod_{\set{i, j} \in E(G)} K_t(\sigma(i), \sigma(j)) K_t(\tau(i), \tau(j)).
    \]
    It is easy to verify that $\widehat \bbQ_{n, B}$ is a well-defined probability law and its graph marginal is exactly \eqref{eq:truncation-planted-graph-laws}.
    Conditional on the entire latent pair assignment $u(i) = (\sigma(i), \tau(i))$, the edge indicators are independent Bernoulli variables with probabilities
    \begin{equation} \label{eq:local-pair-conditional-edges}
        \forall i < j, \qquad p_{i, j}(u) = \frac{(d/n) \kappa_{u(i), u(j)}}{1 - d/n + (d/n) \kappa_{u(i), u(j)}}
    \end{equation}
    where
    \[
        \kappa_{(a, b), (a', b')} \defeq K_t(a, a') K_t(b, b').
    \]
    When $n$ is at least $2d$, the denominator is at least $1/2$ and thus
    \begin{equation}\label{eq:local-pair-edge-mean-bound}
        p_{i, j}(u) \le \frac{2K_{\e}}{n}, \qquad \sum_{i < j} p_{i, j}(u) \le K_{\e} n.
    \end{equation}
    
    Now we claim here that the latent profile concentrates exponentially at $\rho_0$.
    In fact, with $m = q^2$ and $Q_{u, v} = \kappa_{u, v} - 1$, the mass at a feasible profile $p$ is
    \[
        \widehat \bbQ_{n, B}(\rho = p) = \frac{\id{p \in B}}{b_{n, B}} m^{-n} \frac{n!}{\prod_a (np_a)!} W_{n, Q}(p).
    \]
    \eqref{eq:ER-weighted-type-bound} and \eqref{eq:truncation-normalizers} bound this mass by $C_0 n^{-(m - 1)/2} \exp(-c_0 n \normF{p - \rho_0}^2)$ for some constants $C_0, c_0 > 0$.
    There are at most $(n + 1)^m$ distinct feasible profiles and then for any fixed $\eta > 0$ and all sufficiently large $n$,
    \begin{equation} \label{eq:local-pair-profile-tail}
        \widehat \bbQ_{n, B}\ab(\normF{\rho - \rho_0} > \eta) \le C_0 (n + 1)^m \e^{-c_0 \eta^2 n} \le \e^{-c_0 \eta^2 n/2}.
    \end{equation}
    This indicates the concentration for the latent profile.

    Now we rewrite $F(G) = \log R_G$ as
    \[
        F(G) = \log V_G - 2 \log P_G(t), \qquad V_G \defeq q^{-2n} \sum_{\sigma, \tau} \e^{-n \psi_B(\rho(\sigma, \tau))} \prod_{\set{i, j} \in E(G)} K_t(\sigma(i), \sigma(j)) K_t(\tau(i), \tau(j)).
    \]
    Observe that if we add one edge in the graph, each summand of $V_G$ and $P_G(t)^2$ would be multiplied by a factor lying in $[k_-^2, k_+^2]$.
    Consequently, an edge insertion or deletion changes $F$ by at most $L \defeq 2 \log (k_+/k_-) > 0$.
    Then conditional on $u$, by \Cref{lem:sparse-product-concentration} and \eqref{eq:local-pair-edge-mean-bound},
    \begin{equation} \label{eq:local-pair-conditional-concentration}
        \widehat \bbQ_{n, B}\ab(\abs{F - \E{F \mid u}} > v \mid u) \le 2 \exp\ab(-\frac{v^2}{2(K_{\e} n L^2 + Lv/3)}).
    \end{equation}

    Now we control $\E{F \mid u}$ and thus we can remove the conditioning.
    Note that the function $F$ is invariant under permutations of the vertices and thus $\E{F \mid u}$ depends only on the profile of $u$.
    Denote the conditional mean $\E{F \mid u}$ by $f_n(\rho)$ when the profile of $u$ is $\rho$.
    For two feasible profiles $\rho$ and $\rho'$ in $B$, relabel one assignment so that the two assignments differ at exactly $h = n \norm{\rho - \rho'}_1/2$ vertices.
    Couple their conditional graph laws using the same independent uniform random variable for each potential edge.
    According to \eqref{eq:local-pair-conditional-edges}, only edges incident to a changed vertex can differ and therefore there are at most $hn$ such edges, and each differs with probability at most $2K_{\e}/n$ by \eqref{eq:local-pair-edge-mean-bound}.
    Then the expected number of differing edges is at most $2hK_{\e}$, giving the following Lipschitz property of $f_n$:
    \begin{equation} \label{eq:local-pair-mean-Lipschitz}
        \abs{f_n(\rho) - f_n(\rho')} \le K_{\e} L n \norm{\rho - \rho'}_1.
    \end{equation}
    Pick a rounded uniform profile $\rho_*^{(n)}$ whose $m$ counts differ by at most $1$.
    For all sufficiently large $n$, it belongs to $B$ and $\norm{\rho_*^{(n)} - \rho_0}_1 \le m/n$.
    For simplicity, write $c_n = f_n(\rho_*^{(n)})$.
    For any fixed $\eps > 0$, choose
    \[
        0 < \eta \le \min \set{\frac{r_B}{2}, \frac{\eps}{4q K_{\e} L}}.
    \]
    By \eqref{eq:local-pair-mean-Lipschitz} with the fact that $\norm{v}_1 \le q \normF{v}$, for all sufficiently large $n$,
    \[
        \normF{\rho - \rho_0} \le \eta \implies \abs{f_n(\rho) - c_n} \le K_{\e} L \ab(q \eta n + m) \le \eps n/2.
    \]
    Combining \eqref{eq:local-pair-profile-tail} and \eqref{eq:local-pair-conditional-concentration}, with $v = \eps n/2$, we can show that
    \[
        \bbQ_{n, B}\ab(\abs{F - c_n} > \eps n) \le \e^{-c_0 \eta^2 n/2} + 2 \exp\ab(-\frac{\eps^2 n}{8(K_{\e} L^2 + L \eps/6)}).
    \]
    Then there exists a constant $c_\eps > 0$ such that for all sufficiently large $n$, this upper bound is at most $\e^{-c_\eps n}$.
    By \eqref{eq:soft-overlap-basic-bounds}, both $F$ and $c_n$ lie in the interval $[-r_B n,0]$.
    Hence
    \[
        \abs{\E[\bbQ_{n, B}]{F} - c_n} \le \E[\bbQ_{n, B}]{\abs{F - c_n}} \le \eps n + r_B n \e^{-c_\eps n}.
    \]
    Dividing by $n$ and taking $n \to \infty$ and then $\eps \downarrow 0$ gives $\abs{\E[\bbQ_{n, B}]{F} - c_n} = o(n)$.
    Applying the preceding concentration bound at $\eps = b/2$ then proves concentration about $\E[\bbQ_{n, B}]{F}$ at deviation $bn$.

    Finally, recall that in \Cref{sec:statistical-physics-benchmark}, under the single-replica planted law $\bbQ_{n, t}$, conditional on its latent assignment, the edge probability is
    \[
        \frac{(d/n)K_t(\sigma(i), \sigma(j))}{1 - d/n + (d/n) K_t(\sigma(i), \sigma(j))} \le \frac{2dk_+}{n} \le \frac{2K_{\e}}n.
    \]
    Then conditional on the prescribed latent replica, the edge indicators are independent and their means sum to at most $K_{\e} n$.
    For $v \ge 0$, the conditional moment generating function thus satisfies
    \[
        \E{\e^{vM} \mid \text{prescribed latent replica}} \le \exp\ab(K_{\e} n\ab(\e^v - 1)).
    \]
    Note that $\id{M > Cn} \le \e^{M - Cn}$.
    Taking $v = s + 1$ and averaging over all latent assignments, we finally conclude \eqref{eq:truncation-weighted-edge-tail} and thus the whole lemma.
\end{proof}

\subsection{Fixed graph truncations and real errors}
In this part, we provide the graph event for truncations which plays a crucial role in the proof of zero-freeness in \Cref{sec:zero-freeness}.
Throughout this part, we retain the notation and assumptions stated above.
\begin{lemma}[Fixed graph truncation and real errors] \label{lem:fixed-graph-truncation-real}
    Assume that the parameter $w$ is real and hence so is $t$.
    There are fixed constants $\alpha, C_{\e}, \gamma > 0$ such that the following holds.
    Define graph events
    \begin{equation} \label{eq:fixed-graph-truncation-event}
        \calE_n^0 \defeq \set{R_G \le \e^{-\alpha n/2}} \qquad \text{and} \qquad \calE_n \defeq \calE_n^0 \cap \set{M \le C_{\e}n}.
    \end{equation}
    Then for all sufficiently large $n$,
    \begin{equation} \label{eq:three-real-truncation-errors}
        \E[\bbP_n]{P \id{\calE_n^c}} + \E[\bbP_n]{H \id{\calE_n^c}} + \E[\bbP_n]{(P^2-H)\id{\calE_n}} \le \e^{-\gamma n}.
    \end{equation}
\end{lemma}
\begin{proof}
    Let $B_0 = \set{\rho \in \Delta_{q^2} \;:\; \normF{\rho - \rho_0} \le r_B/2}$.
    Then $\psi_B(\rho) \ge r_B/2$ on $B_0$ and by \Cref{lem:strong-overlap-tail}, there is a constant $c_{\ov} > 0$ such that
    \begin{equation} \label{eq:soft-overlap-single-mean}
        \E[\bbQ_{n, t}]{R_G} \le \e^{-r_B n/2} + \E[\bbQ_{n, t}]{\mu_{G, t}^{\otimes 2}(\rho \notin B_0)} \le \e^{-r_B n/2} + \e^{-c_{\ov} n}.
    \end{equation}
    Choose
    \[
        \alpha = \frac{1}{4} \min\;\set{\frac{r_B}{2}, c_\ov, 1}, \qquad \calT_n \defeq \set{R_G \le \e^{-\alpha n}}
    \]
    and by Markov's inequality, for all sufficiently large $n$,
    \begin{equation} \label{eq:single-planted-soft-tail}
        \bbQ_{n, t}\ab(\calT_n^c) \le 2\e^{-3 \alpha n} \le \e^{-2 \alpha n}.
    \end{equation}
    Observe that $\calT_n \subseteq \calE_n^0$ by the definition in \eqref{eq:fixed-graph-truncation-event} and recall the density of $\bbQ_{n, t}$ with respect to $\bbP_n$.
    \eqref{eq:single-planted-soft-tail} immediately gives
    \begin{equation} \label{eq:lost-single-mass}
        \E[\bbP_n]{P \id{\ab(\calE_n^0)^c}} \le a_n(t) \e^{-2 \alpha n}
    \end{equation}
    for all sufficiently large $n$.

    The key ingredient is to bound the local two-replica mass lost on the same bad graphs.
    On $\calT_n$ by \eqref{eq:soft-overlap-basic-bounds}, $H \ge (1 - \e^{-\alpha n}) P^2$.
    Under $\bbP_n$, the Cauchy--Schwarz inequality together with the trivial fact $\bbP_n(\calT_n) \le 1$ provides
    \begin{equation} \label{eq:local-pair-positive-seed}
    \begin{aligned}
        \E[\bbP_n]{H\id{\calT_n}} &\ge \ab(1 - \e^{-\alpha n})\E[\bbP_n]{P^2 \id{\calT_n}} \\
        &\ge \ab(1 - \e^{-\alpha n}) \ab(\E[\bbP_n]{P \id{\calT_n}})^2\\
        &\ge \ab(1 - \e^{-\alpha n}) a_n(t)^2 (1 - \e^{-2\alpha n})^2.
    \end{aligned}
    \end{equation}
    Dividing by $b_{n, B}$ and using \eqref{eq:truncation-normalizers}, we obtain a constant $c_* > 0$ such that $\bbQ_{n, B}(\calT_n) \ge c_*$.

    Let $c_\pair > 0$ be the concentration exponent in \Cref{lem:local-pair-concentration} for deviation $\alpha n/4$.
    If $\E[\bbQ_{n, B}]{\log R_G} > -3\alpha n/4$, then on $\calT_n$, the downward deviation from this mean is $> \alpha n/4$.
    Then the concentration bound would imply $\bbQ_{n, B}(\calT_n) \le \e^{-c_{\pair} n}$, which leads to a contradiction to the above lower bound.
    Thus
    \[
        \E[\bbQ_{n, B}]{\log R_G} \le -3\alpha n/4.
    \]
    On the other hand, when the event $(\calE_n^0)^c$ holds, the upward deviation is greater than $\alpha n/4$.
    The same concentration bound then gives
    \begin{equation} \label{eq:lost-local-pair-mass}
        \bbQ_{n, B}\ab(\ab(\calE_n^0)^c) \le \e^{-c_{\pair} n}, \qquad \E[\bbP_n]{H \id{\ab(\calE_n^0)^c}} \le b_{n, B} \cdot \e^{-c_{\pair} n}.
    \end{equation}

    Finally, to bound the last term, write $r_n \defeq \e^{-\alpha n/2}$.
    Then on $\calE_n^0$, \eqref{eq:soft-overlap-basic-bounds} implies
    \[
        P^2 - H \le r_n P^2, \qquad H \ge (1 - r_n) P^2.
    \]
    Hence for all sufficiently large $n$,
    \begin{equation} \label{eq:surviving-noncentral-mass}
        \E[\bbP_n]{\ab(P^2 - H) \id{\calE_n^0}} \le \frac{r_n}{1 - r_n} b_{n,B} \le 2 b_{n, B} \cdot \e^{-\alpha n/2}.
    \end{equation}
    Therefore, we can fix
    \[
        C_{\e} \defeq K_{\e} \ab(\e^2 - 1) + 2, \qquad \text{and} \qquad \gamma \defeq \frac{1}{4} \min\set{\alpha, c_{\pair}, 1}
    \]
    and apply \eqref{eq:truncation-weighted-edge-tail} at $s = 0$ to obtain that intersecting $\calE_n^0$ with $\set{M \le C_{\e} n}$ adds at most $a_n(t) \e^{-2n}$ to the first term and $b_{n, B} \e^{-2n}$ to the second mass.
    In addition, it can only decrease the last mass.
    Then combining \eqref{eq:lost-single-mass}, \eqref{eq:lost-local-pair-mass} and \eqref{eq:surviving-noncentral-mass}, the L.H.S. of \eqref{eq:three-real-truncation-errors} is at most
    \[
        a_n(t) \ab(\e^{-2 \alpha n} + \e^{-2n}) + b_{n, B} \ab(\e^{-c_{\pair} n} + \e^{-2n} + 2\e^{-\alpha n/2}).
    \]
    The normalizers are bounded and every exponent is at least $2\gamma$.
    Therefore for all sufficiently large $n$ we conclude \eqref{eq:three-real-truncation-errors}.
\end{proof}

\subsection{Complex perturbations and exponential truncation errors}
To extend \Cref{lem:fixed-graph-truncation-real} to a complex disk, we first provide the following technical proposition.
\begin{proposition}[Uniform absolute truncation errors on a fixed disk] \label{prop:fixed-graph-complex-truncation}
    Under the assumption of \Cref{lem:fixed-graph-truncation-real}, let
    \[
        Y_n(z) \defeq P_G(z) \id{\calE_n}.
    \]
    There are constants $h, c, C_1 > 0$ which are all independent of $n$ such that the closed disk $D_h = \set{z \;:\; \abs{z - t} \le h}$ lies in the local-moment domain and for all sufficiently large $n$,
    \begin{align}
        \E[\bbP_n]{\sup_{z \in D_h} \abs{P_G(z) - Y_n(z)}} &\le C_1 \e^{-cn}, \label{eq:complex-first-absolute-error} \\
        \E[\bbP_n]{\sup_{z, z' \in D_h} \abs{Y_n(z) Y_n(z') - H_{G, B}(z, z')}} &\le C_1 \e^{-cn}. \label{eq:complex-pair-absolute-error}
    \end{align}
    In particular, each $Y_n$ is a random polynomial and its first and second moments agree with those of $P_G$ and $H_{G, B}$ up to uniform exponentially small errors on this disk respectively.
\end{proposition}
\begin{proof}
    We use the positivity at the real anchor to compare their magnitudes.
    Set
    \[
        L_t \defeq \frac{q - 1}{k_-}, \qquad k_- = 1 + (q - 1)t > 0.
    \]
    Since $\abs{q \id{a = b} - 1} \le q - 1$, for all colors and complex $z$,
    \begin{equation} \label{eq:complex-edge-weight-comparison}
        \abs{K_z(a, b)} \le K_t(a, b) + (q - 1)\abs{z - t} \le \e^{L_t \abs{z - t}} K_t(a, b).
    \end{equation}
    Choose $h > 0$ so that $D_h \subset U, D_h \cap \mathbb R \subset (-1/(q - 1), 0)$ and
    \begin{equation} \label{eq:fixed-truncation-radius-budget}
        2 L_t h \le 1, \qquad 2 L_t h C_{\e} \le \gamma/2.
    \end{equation}
    Here we pick $U$ as the very disk in \Cref{lem:Erdos-Renyi-local-moments} and fix $C_{\e}$ and $\gamma$.
    For simplicity, denote the quantity $L_t h$ by $\lambda$.
    Then taking absolute values term by term in the summation provides that on every graph
    \begin{equation} \label{eq:complex-configuration-comparisons}
    \begin{aligned}
        \sup_{z \in D_h}\abs{P_G(z)} &\le \e^{\lambda M} P, \\
        \sup_{z, z' \in D_h}\abs{H_{G,B}(z, z')} &\le \e^{2\lambda M} H,\\
        \sup_{z, z' \in D_h}\abs{P_G(z) P_G(z') - H_{G,B}(z, z')} &\le \e^{2\lambda M}(P^2 - H).
    \end{aligned}
    \end{equation}

    By definition of $Y_n$, $P_G - Y_n = P_G \id{\calE_n^c}$.
    Then by the first line of \eqref{eq:complex-configuration-comparisons},
    \[
    \begin{aligned}
        \E{\sup_{z \in D_h} \abs{P_G(z) - Y_n(z)}} &\le \e^{\lambda C_{\e} n} \E{P \id{\calE_n^c}} + \E{\e^{\lambda M} P \id{M > C_{\e} n}} \\
        &\le \e^{\lambda C_{\e}n - \gamma n} + a_n(t) \E[\bbQ_{n, t}]{\e^{\lambda M} \id{M > C_{\e} n}} \\
        &\le \e^{-\gamma n/2} + a_n(t)\e^{-2n}.
    \end{aligned}
    \]
    Here we use \eqref{eq:three-real-truncation-errors} on the edge cap and the weighted tail \eqref{eq:truncation-weighted-edge-tail} beyond the cap and by \eqref{eq:fixed-truncation-radius-budget}, $\lambda \le 1$.

    For the pair error, the graph-wise identity
    \[
        Y_n(z) Y_n(z') - H_{G, B}(z, z') = \id{\calE_n} \ab(P_G(z) P_G(z') - H_{G, B}(z, z')) - \id{\calE_n^c} H_{G, B}(z, z')
    \]
    separates the surviving noncentral pairs from the lost central pairs.
    The first term always lies under the edge cap.
    Apply \eqref{eq:complex-configuration-comparisons} to both terms and split the second at the cap.
    Then we have
    \[
    \begin{aligned}
        &\symbolwidth \E{\sup_{z, z' \in D_h} \abs{Y_n(z) Y_n(z') - H_{G, B}(z, z')}} \\
        &\le \e^{2 \lambda C_{\e} n} \ab(\E{(P^2 - H) \id{\calE_n}} + \E{H \id{\calE_n^c}}) + \E{\e^{2 \lambda M} H \id{M > C_{\e}n}} \\
        &\le \e^{-\gamma n/2} + b_{n, B} \E[\bbQ_{n, B}]{\e^{2\lambda M} \id{M > C_{\e}n}}\\
        &\le \e^{-\gamma n/2} + b_{n, B} \e^{-2n}.
    \end{aligned}
    \]
    This time $2\lambda \le 1$ allows the same weighted edge-tail estimate.
    Combined with boundedness of both normalizers, this estimate proves the two asserted bounds with $c = \gamma/2$ and a fixed $C_1 > 0$.
    Finally, $\calE_n$ is chosen solely from $G, t, B, \alpha, C_{\e}$ and thus multiplication by its indicator preserves polynomiality in $z$.
\end{proof}

As a corollary, we calculate the moments of the truncated polynomial as follows.
\begin{corollary}[Moments of the truncated polynomial] \label{cor:fixed-truncation-moments}
    Inherit the assumptions and notation from \Cref{prop:fixed-graph-complex-truncation}.
    Uniformly for $z, z' \in D_h$,
    \[
    \begin{aligned}
        \E{Y_n(z)} &\longrightarrow a(z), \\
        \E{Y_n(z) Y_n(z')} &\longrightarrow a(z) a(z') \exp\ab(\sum_{\iota \ge 3} \mu_\iota \delta_\iota(z) \delta_\iota(z')).
    \end{aligned}
    \]
    In addition, the mixed cycle-moment limit \eqref{eq:ER-cycle-mixed-moments} also holds with $P_G(x)$ replaced by $Y_n(x)$ uniformly for $x \in D_h$ and with the same denominator $a_n(x)$.
    Moreover, $\sup_{z \in D_h} \E{\abs{Y_n(z)}^2} < \infty$ for all sufficiently large $n$.
\end{corollary}
\begin{proof}
    \Cref{lem:Erdos-Renyi-local-moments,prop:fixed-graph-complex-truncation} provide the first two statements since $D_h$ is a compact subset of $U$.
    To show the cycle statement, we fix $L, k_3, \ldots, k_L$ and write
    \[
        F_n \defeq \prod_{\iota = 3}^L (X_\iota)_{k_\iota}, \qquad s_0 \defeq \sum_{\iota = 3}^L \iota \cdot k_\iota.
    \]
    Then $F_n \in [0, n^{s_0}]$ for every $n$ and thus for all sufficiently large $n$,
    \[
        \sup_{x \in D_h} \abs{\E{\ab(P_G(x) - Y_n(x)) F_n}} \le n^{s_0} \E{\sup_{x \in D_h} \abs{P_G(x) - Y_n(x)}} = O\ab(\e^{-cn/2})
    \]
    where $c > 0$ is some constant.
    The denominator $a_n(x)$ is uniformly bounded away from zero on the compact set $D_h$ for all sufficiently large $n$ and thus we conclude the claimed transfer.
    Finally, observe that $D_h$ is invariant under complex conjugation and $Y_n$ has real coefficients.
    Taking $z' = \overline z$ in the second-moment limit therefore gives a uniform bound on $\E{\abs{Y_n(z)}^2}$ for all sufficiently large $n$ and proves this corollary.
\end{proof}

\begin{remark}
    The above estimates control the lost mass under both planted laws.
    We remark here that they do not directly establish $\bbP_n(\calE_n) \to 1$ since $P_G(t)$ can be small on excluded graphs.
    By the Cauchy--Schwarz inequality, these estimates imply
    \[
        \liminf_{n \to \infty} \bbP_n\ab(\calE_n) \ge \lim_{n \to \infty} \frac{\E{Y_n(t)}^2}{\E{Y_n(t)^2}} = \frac{a(t)^2}{b_B(t)} = \exp\ab(-\sum_{\iota \ge 3} \mu_\iota \delta_\iota(t)^2) > 0.
    \]
    To show that $\bbP_n(\calE_n) \to 1$, it suffices to prove that in the subsequent small-subgraph conditioning, $Y_n(t)$ converges in distribution to an almost surely positive random variable.
    Then $\calE_n^c = \set{Y_n(t) = 0}$ since $P_G(t) > 0$ on every graph and the closed-set inequality provides $\bbP_n(\calE_n^c) \to 0$.
\end{remark}

\section{Zero-freeness from Local Moments} \label{sec:zero-freeness}

Now we show how to derive zero-freeness from the local moments stated above.
Throughout this section, we use the fixed graph event $\calE_n$ and the random polynomial $Y_n(z) = P_G(z) \id{\calE_n}$ constructed in \Cref{sec:local-moment}.
All graph probabilities and expectations are taken under the \Erdos-\Renyi law $\bbP_n = \calG(n, d/n)$ unless otherwise specified.

We briefly describe the three ingredients of the analysis.
\begin{itemize}
    \item First, we construct a nowhere-zero random holomorphic function from compensated Poisson cycle counts.

    \item Second, finite-cycle conditional expectations will give joint convergence at real parameters by small-subgraph conditioning which was introduced in \cite{Janson1995} and studied in \cite{BHLLR26,CWZ26} on random regular graphs.
    The strict positivity of the real limit then proves that $\calE_n$ is typical.
    
    \item Finally, local second-moment bounds give analytic tightness, the joint real limits determine the limiting law and the minimum modulus criterion then gives local zero-freeness.
\end{itemize}

We formalize the main result in this section as the following theorem.
\begin{theorem}[Local zero-freeness and typicality of the fixed truncation] \label{thm:local-zero-freeness}
    Under the assumptions above,
    \[
        \bbP_n\ab(\calE_n) \longrightarrow 1.
    \]
    Moreover, there is a fixed constant $h > 0$ such that for every fixed constant $0 < h' < h$,
    \[
        \bbP\ab(\calE_n \land P_G(z) \neq 0 \text{ for every } \abs{z - t} \le h') \longrightarrow 1.
    \]
\end{theorem}

Before proving \Cref{thm:local-zero-freeness}, let us specify the domain in the analysis.
Let $D_{h_0}$ be the closed disk provided by \Cref{prop:fixed-graph-complex-truncation}.
Choose
\begin{equation} \label{eq:zero-free-domain-budget}
    \abs{t} < r < \min \set{1, d^{-1/2}, (q - 1)^{-1/3}}, \qquad 0 < h < h_0, \qquad \abs{t} + h < r
\end{equation}
and decrease $h$ so that $[t - h, t + h] \subseteq (-1/(q - 1), 0)$ if necessary.
We verify here that \eqref{eq:zero-free-domain-budget} is possible under our assumptions.
In fact, note here that $d t^2 < 1$ and $\abs{t} < 1/(q - 1)$.
Therefore $\abs{t} < 1$ and $(q - 1)\abs{t}^3 < 1$.

For convenience, write
\[
    \Omega \defeq \set{z \;:\; \abs{z - t} < h}, \qquad I = (t - h, t + h), \qquad \vartheta = dr^2 < 1,\qquad \kappa = (q - 1) r^3 < 1.
\]
In addition, the graph event $\calE_n$ remains the same when this analytic domain is reduced and we declare here that all logarithms in $a(z)$ retain the branch specified in \eqref{eq:local-moment-parameters}.

\subsection{The compensated Poisson cycle limit}
We define an auxiliary probability law $\bbP_\cyc$ as follows.
Let $(C_\iota)_{\iota \ge 3}$ be independent Poisson variables with means $\mu_\iota = d^\iota/(2\iota)$.
Recall $\delta_\iota(z) = (q - 1) z^\iota$.
Define the compensated finite products
\begin{equation} \label{eq:finite-compensated-cycle-product}
    \forall L \ge 3, \quad W_L(z) \defeq a(z) \prod_{\iota = 3}^L \ab(1 + \delta_\iota(z))^{C_\iota} \exp\ab(-\mu_\iota\delta_\iota(z)).
\end{equation}
Additionally, define the function $S_L$ on $I$ as
\[
    S_L(x) \defeq \sum_{\iota = 3}^L \mu_\iota \delta_\iota(x)^2
\]
and we use $S_\infty$ to denote
\[
    S_\infty(x) = \sum_{\iota \ge 3} \mu_\iota \delta_\iota(x)^2.
\]

We mark here that by the definition of $a(z)$ in \eqref{eq:local-moment-parameters}, we can also write the deterministic factor in $W_L$ as
\[
    a(z)\exp\ab(-\sum_{\iota = 3}^L \mu_\iota \delta_\iota(z)) = \exp\ab(-\frac{q - 1}{2} \ab(\log(1 - dz) + \sum_{\iota = 1}^L \frac{(dz)^\iota}{\iota})).
\]
We retain the closed analytic expression for $a(z)$. The infinite series $\sum \mu_\iota \delta_\iota(z)$ need not converge. In particular, we assume that $d \abs{z}^2 < 1$ instead of $d \abs{z} < 1$ in the following analytic-limit lemma and its proof.
\begin{lemma}[The analytic cycle limit] \label{lem:analytic-cycle-limit}
    Almost surely, $W_L$ converges uniformly on $\overline \Omega$ to
    \begin{equation} \label{eq:analytic-cycle-limit}
        W(z) = a(z)\exp\ab(\sum_{\iota \ge 3}(C_\iota - \mu_\iota) \delta_\iota(z) + \sum_{\iota \ge 3} C_\iota \ab(\log(1 + \delta_\iota(z)) - \delta_\iota(z))).
    \end{equation}
    Moreover, the two series converge absolutely and uniformly there.
    The function $W$ is holomorphic and nowhere zero on $\Omega$, and $W(x) > 0$ for every $x \in I$ almost surely.
    In addition, for each fixed $x \in I$, convergence also holds in $L^2(\bbP_\cyc)$ with
    \begin{equation} \label{eq:cycle-product-L2}
    \begin{aligned}
        \E[\bbP_\cyc]{W(x)} &= a(x), \\
        \E[\bbP_\cyc]{W(x)^2} &= a(x)^2 \e^{S_\infty(x)},\\
        \E[\bbP_\cyc]{\abs{W(x)-W_L(x)}^2} &= a(x)^2 \ab(\e^{S_\infty(x)} - \e^{S_L(x)}).
    \end{aligned}
    \end{equation}
\end{lemma}
\begin{proof}
    By the definition of $\delta_\iota(z)$, for every $z \in \overline \Omega$ and $\iota \ge 3$, $\abs{\delta_\iota(z)} \le (q - 1) r^\iota \le \kappa < 1$.
    Thus $\log(1 + \delta_\iota(z))$ is defined by its convergent power series and
    \[
        \forall \abs{u} \le \kappa, \quad \abs{\log(1 + u) - u} \le \frac{\abs{u}^2}{2(1 - \kappa)}.
    \]
    Using $\E{\abs{C_\iota - \mu_\iota}} \le \sqrt{\mu_\iota}$ and $\E{C_\iota} = \mu_\iota$, we have
    \begin{equation} \label{eq:cycle-series-absolute-bounds}
    \begin{aligned}
        \sum_{\iota \ge 3}\E[\bbP_\cyc]{\abs{C_\iota - \mu_\iota}} \sup_{\overline \Omega} \abs{\delta_\iota} &\le (q - 1) \sum_{\iota \ge 3} \frac{(\sqrt{d} r)^\iota}{\sqrt{2\iota}} < \infty, \\
        \sum_{\iota \ge 3} \E[\bbP_\cyc]{C_\iota} \sup_{\overline \Omega} \abs{\log(1 + \delta_\iota) - \delta_\iota} &\le \frac{(q - 1)^2}{4(1 - \kappa)} \sum_{\iota \ge 3} \frac{\vartheta^\iota}{\iota} < \infty.
    \end{aligned}
    \end{equation}
    Tonelli's theorem implies that both sums of absolute supremum norms are finite almost surely.
    By \Cref{thm:prelim-holomorphic-limits}, their sums are holomorphic on $\Omega$ and exponentiating proves uniform convergence of \eqref{eq:finite-compensated-cycle-product} to \eqref{eq:analytic-cycle-limit}.
    Note that on the interval $I$, $a(x) > 0, 1 + \delta_\iota(x) > 0$ and every term in the limiting exponent is real and finite.
    Then $W(x) > 0$ on $I$ as well with the convention $W = a$ on the exceptional null set.
    Note that $W$ is a locally uniform limit of measurable random holomorphic functions.
    Then $W$ is also a random element of the space of holomorphic functions.

    Now we do some calculations under $\bbP_\cyc$.
    For every fixed $x \in I$, the Poisson generating function gives
    \[
    \begin{aligned}
        \E[\bbP_\cyc]{\ab(1 + \delta_\iota(x))^{C_\iota} \e^{-\mu_\iota \delta_\iota(x)}} &= 1, \\
        \E[\bbP_\cyc]{\ab(1 + \delta_\iota(x))^{2C_\iota} \e^{-2\mu_\iota \delta_\iota(x)}} &= \e^{\mu_\iota \delta_\iota(x)^2}.
    \end{aligned}
    \]
    Independence gives that $(W_L(x))_L$ is a martingale in the increasing cycle $\sigma$-fields with mean $a(x)$ and second moment $a(x)^2 \e^{S_L(x)}$.
    For $M \ge L$, its increments are orthogonal to $W_L(x)$ and therefore
    \[
        \E[\bbP_\cyc]{\abs{W_M(x) - W_L(x)}^2} = a(x)^2 \ab(\e^{S_M(x)} - \e^{S_L(x)}).
    \]
    By definition, $S_\infty(x) < \infty$ at every $x \in I$.
    Thus this sequence is Cauchy in $L^2$ and its $L^2$ limit agrees with its already established almost sure limit $W(x)$, proving \eqref{eq:cycle-product-L2}.
\end{proof}

\subsection{Small-subgraph conditioning on the real interval}
For $x \in I$, let
\[
    b_n(x) \defeq \E[\bbP_n]{Y_n(x)}.
\]
Then by \Cref{cor:fixed-truncation-moments}, the following properties hold for $b_n$:
\begin{equation} \label{eq:real-SSC-moment-inputs}
    b_n(x) \longrightarrow a(x) > 0, \qquad \frac{b_n(x)}{a_n(x)} \longrightarrow 1, \qquad \E[\bbP_n]{Y_n(x)^2} \longrightarrow a(x)^2 \e^{S_\infty(x)}.
\end{equation}
Moreover, $Y_n(x) \ge 0$ by definition of $P_G(x)$ on the interval $I$.

For all sufficiently large $n$, define the $Y$-weighted graph law
\begin{equation} \label{eq:Y-weighted-law}
    \frac{\d\bbQ^Y_{n,x}}{\d\bbP_n}(G) = \frac{Y_n(x)}{b_n(x)}.
\end{equation}
The following lemma shows that the cycle counts of fixed lengths converge to Poisson variables.
\begin{lemma}[Ordinary and weighted cycle counts] \label{lem:SSC-cycle-laws}
    Fix $L \ge 3$ and let $X^{(L)}_n = (X_3, \ldots, X_L)$.
    Under $\bbP_n$, this vector converges in distribution to independent Poisson variables of means $\mu_3, \ldots, \mu_L$.
    For each fixed $x \in I$, under $\bbQ^Y_{n, x}$, it converges to independent Poisson variables of means
    \[
        \forall 3 \le \iota \le L, \quad \lambda_\iota(x) \defeq \mu_\iota \ab(1 + \delta_\iota(x)).
    \]
\end{lemma}
\begin{proof}
    Under the graph law $\bbP_n$, we expand any fixed factorial moment as a sum over ordered lists of distinct cycles of each prescribed length.
    Write $s = \sum_{\iota = 3}^L \iota k_\iota$.
    The vertex-disjoint lists contribute
    \[
        \frac{(n)_s}{\prod_{\iota = 3}^L (2\iota)^{k_\iota}} \ab(\frac{d}{n})^s \longrightarrow \prod_{\iota = 3}^L \mu_\iota^{k_\iota}.
    \]
    By the argument of \Cref{lem:Erdos-Renyi-local-moments}, an intersecting list has a union with $e \ge v + 1$ and the total contribution of all lists of that shape is $O(n^{v - e}) = O(n^{-1})$.
    There are finitely many union shapes at fixed factorial order and thus all joint factorial moments have the asserted limits.
    Under \eqref{eq:Y-weighted-law}, \Cref{cor:fixed-truncation-moments} and $b_n(x)/a_n(x) \to 1$ give
    \[
        \E[\bbQ_{n, x}^Y]{\prod_{\iota = 3}^L (X_\iota)_{k_\iota}} \longrightarrow \prod_{\iota = 3}^L \lambda_\iota(x)^{k_\iota}.
    \]

    For completeness, we justify the factorial-moment criterion in both applications.
    Suppose $Z_n \in \mathbb N^k$ has joint factorial moments converging to $\prod_{j = 1}^k \lambda_j^{m_j}$ for all non-negative multi-indices $m$.
    Tightness follows from the boundedness of the first moments of $Z_n$.
    Set $T_n = \sum_j Z_{n, j}$ and use the following identity
    \[
        (T_n)_p = \sum_{m_1 + \cdots + m_k = p} \frac{p!}{m_1! \cdots m_k!} \prod_{j = 1}^k \ab(Z_{n, j})_{m_j}.
    \]
    Since every ordinary power is a finite linear combination of falling factorials, $\sup_n \E{T_n^p} < \infty$ for every fixed non-negative integer $p$.
    Every factorial monomial of total degree $p$ is bounded by $T_n^p$ and therefore the uniform bound on $\E{T_n^{2p}}$ implies uniform integrability of these monomials.
    Consequently, each subsequential limit $Z$ inherits all the prescribed factorial moments.
    For $s_j \ge 0$, by Tonelli's theorem and binomial expansion at integer values,
    \[
        \E{\prod_{j = 1}^k (1 + s_j)^{Z_j}} = \sum_{m \in \mathbb N^k} \prod_{j = 1}^k \frac{\lambda_j^{m_j} s_j^{m_j}}{m_j!} = \exp\ab(\sum_{j = 1}^k \lambda_j s_j).
    \]
    With the choice $s_j = 1$ for every $j$, $\E{2^{\sum_j Z_j}} < \infty$.
    Then for $s_j = z_j - 1$ where $z_j \in [0, 1]$, the signed binomial expansion is absolutely integrable and
    \[
        \E{\prod_{j = 1}^k z_j^{Z_j}} = \exp\ab(\sum_{j = 1}^k \lambda_j (z_j - 1)).
    \]
    This probability generating function uniquely determines the joint law of independent Poisson variables, so every subsequential limit has this law.
    Hence we conclude the lemma.
\end{proof}

Next we consider the limits of the finite-cycle projections.
\begin{lemma} \label{lem:SSC-real-joint-limit}
    Denote by $\calF_{n, L} \defeq \sigma(X_3, \ldots, X_L)$ the $\sigma$-algebra generated by $X_3, \ldots, X_L$ and define
    \[
        M_{n, L}(x) \defeq \E[\bbP_n]{Y_n(x) \mid \calF_{n, L}}.
    \]
    For each fixed $x \in I$,
    \begin{equation} \label{eq:SSC-projection-residual}
        \limsup_{n \to \infty} \E[\bbP_n]{\abs{Y_n(x) - M_{n,L}(x)}^2} \le a(x)^2 \ab(\e^{S_\infty(x)}-\e^{S_L(x)}).
    \end{equation}
    Moreover, for every fixed list $x_1, \ldots, x_k \in I$,
    \begin{equation} \label{eq:SSC-real-joint-limit}
        (Y_n(x_1), \ldots, Y_n(x_k)) \dlimit (W(x_1), \ldots, W(x_k))
    \end{equation}
    where the limits on the right are defined using the same Poisson cycle variables.
\end{lemma}
\begin{proof}
    Fix $L \ge 3$ and $x \in I$.
    We first compute the conditional mean of $Y_n(x)$ when the number of cycles of each length from $3$ to $L$ is prescribed.
    For $c = (c_3, \ldots, c_L) \in \mathbb N^{L - 2}$, let
    \[
        A_{n, c} \defeq \set{X_n^{(L)} = c} = \bigcap_{\iota = 3}^L \set{X_\iota = c_\iota}, \qquad p_n(c) \defeq \bbP_n(A_{n, c}), \qquad r_{n, x}(c) \defeq \bbQ^Y_{n, x}(A_{n, c}).
    \]
    Whenever $p_n(c) > 0$, by \eqref{eq:Y-weighted-law}, on the event $A_{n, c}$ we have
    \begin{equation} \label{eq:SSC-conditional-mean-cell}
        M_{n, L}(x) = \E[\bbP_n]{Y_n(x) \mid A_{n, c}} = \frac{\E[\bbP_n]{Y_n(x) \id{A_{n, c}}}}{p_n(c)} = b_n(x)\frac{r_{n, x}(c)}{p_n(c)}.
    \end{equation}
    Then by \Cref{lem:SSC-cycle-laws}, for every fixed vector $c$,
    \[
    \begin{aligned}
        p_n(c) &\longrightarrow p(c) = \prod_{\iota = 3}^L \e^{-\mu_\iota} \frac{\mu_\iota^{c_\iota}}{c_\iota!}, \\
        r_{n, x}(c) &\longrightarrow r_x(c) = \prod_{\iota = 3}^L \e^{-\lambda_\iota(x)} \frac{\lambda_\iota(x)^{c_\iota}}{c_\iota!}.
    \end{aligned}
    \]
    In particular, note that for each fixed $c$, $p(c) > 0$ and therefore $p_n(c) > 0$ for all sufficiently large $n$.
    Dividing the two Poisson masses for a single length $\iota$ and using $\lambda_\iota(x) = \mu_\iota(1 + \delta_\iota(x))$, we obtain
    \[
        \frac{\e^{-\lambda_\iota(x)} \lambda_\iota(x)^{c_\iota}/c_\iota!}{\e^{-\mu_\iota} \mu_\iota^{c_\iota}/c_\iota!} = \e^{\mu_\iota - \lambda_\iota(x)}\ab(\frac{\lambda_\iota(x)}{\mu_\iota})^{c_\iota} = (1 + \delta_\iota(x))^{c_\iota} \e^{-\mu_\iota \delta_\iota(x)}.
    \]
    Multiplying over the lengths and using $b_n(x) \to a(x)$ from \eqref{eq:real-SSC-moment-inputs} gives that
    \[
        \E[\bbP_n]{Y_n(x) \mid A_{n, c}} \longrightarrow a(x) \frac{r_x(c)}{p(c)} = a(x)\prod_{\iota = 3}^L (1 + \delta_\iota(x))^{c_\iota} \e^{-\mu_\iota \delta_\iota(x)}.
    \]
    This is exactly $W_L(x)$ in \eqref{eq:finite-compensated-cycle-product} when $(C_3, \ldots, C_L)$ is prescribed as $c$.

    To control the projected second moment without interchanging an infinite sum and a limit, fix a finite set $F \subset \mathbb N^{L - 2}$.
    For all sufficiently large $n$, all $p_n(c)$ are positive for every $c \in F$ and
    \[
        \E[\bbP_n]{M_{n, L}(x)^2} \ge b_n(x)^2 \sum_{c \in F} \frac{r_{n, x}(c)^2}{p_n(c)}.
    \]
    We first take $n \to \infty$, exhaust the count space by finite sets $F$ and then prove that
    \begin{equation} \label{eq:SSC-projected-second-moment}
        \liminf_{n \to \infty} \E[\bbP_n]{M_{n, L}(x)^2} \ge a(x)^2 \sum_c \frac{r_x(c)^2}{p(c)} = a(x)^2 \e^{S_L(x)}.
    \end{equation}
    For the final identity, each independent coordinate contributes
    \[
        \sum_{j \ge 0} \frac{(\e^{-\mu(1 + \delta)} (\mu(1 + \delta))^j/j!)^2}{\e^{-\mu} \mu^j/j!} = \e^{-2\mu(1 + \delta) + \mu}\exp\ab(\mu(1 + \delta)^2) = \e^{\mu\delta^2}.
    \]
    Observe that conditional expectation is an orthogonal projection in $L^2(\bbP_n)$.
    Then
    \[
        \E{\abs{Y_n(x) - M_{n, L}(x)}^2} = \E{Y_n(x)^2} - \E{M_{n, L}(x)^2}.
    \]
    Together with \eqref{eq:real-SSC-moment-inputs} and \eqref{eq:SSC-projected-second-moment}, this gives \eqref{eq:SSC-projection-residual}.

    Next fix $L$ and $x_1, \ldots, x_k \in I$.
    On every finite count set, \eqref{eq:SSC-conditional-mean-cell} converges simultaneously at these $k$ real parameters.
    Since $X_n^{(L)}$ is tight under $\bbP_n$, testing against a bounded continuous function and restricting first to a finite count set of arbitrarily large probability gives
    \begin{equation} \label{eq:SSC-projected-joint-limit}
        \ab(M_{n, L}(x_j))_{j = 1}^k \dlimit \ab(W_L(x_j))_{j = 1}^k
    \end{equation}
    where the limit uses the same count vector $(C_3, \ldots, C_L)$ in every coordinate.

    Set $D_L(x) = a(x)^2 (\e^{S_\infty(x)} - \e^{S_L(x)})$.
    It is easy to verify that the expected squared Euclidean error between the two vectors on the left of \eqref{eq:SSC-real-joint-limit} and \eqref{eq:SSC-projected-joint-limit} has $\limsup$ at most $\sum_{j = 1}^k D_L(x_j)$, and by \eqref{eq:cycle-product-L2}, the corresponding error between $(W_L(x_j))_j$ and $(W(x_j))_j$ equals that sum.
    Then for every bounded $1$-Lipschitz function $f$ on $\mathbb R^k$,
    \[
        \limsup_{n \to \infty} \abs{\E[\bbP_n]{f((Y_n(x_j))_j)} - \E[\bbP_\cyc]{f((W(x_j))_j)}} \le 2\ab(\sum_{j = 1}^k D_L(x_j))^{1/2}.
    \]
    As $L$ goes to $\infty$, $D_L(x)$ tends to $0$.
    Explicitly, for every $x \in I$,
    \[
        S_\infty(x) - S_L(x) \le \frac{(q - 1)^2 \vartheta^{L + 1}}{2(L + 1)(1 - \vartheta)}, \qquad D_L(x) \le a(x)^2 \e^{S_\infty(x)} \ab(S_\infty(x) - S_L(x)).
    \]
    Letting $L \to \infty$, we conclude the joint convergence.
\end{proof}

As a corollary, we are ready to show that the graph event in the preceding section is typical under the original graph law.
\begin{corollary} \label{cor:truncation-event-typical}
    The graph event defined in \eqref{eq:fixed-graph-truncation-event} satisfies
    \[
        \bbP_n\ab(\calE_n^c) \longrightarrow 0.
    \]
\end{corollary}
\begin{proof}
    By \Cref{lem:SSC-real-joint-limit} with $x = t$, $Y_n(t) \dlimit W(t)$ and by \Cref{lem:analytic-cycle-limit}, $W(t) > 0$ almost surely.
    Observe that $P_G(t) > 0$ for every graph $G$ and $\calE_n^c = \set{Y_n(t) = 0}$.
    The Portmanteau inequality (see \cite[Theorem 2.1]{Billingsley99}) for the closed set $\set{0}$ therefore gives
    \[
        \limsup_{n \to \infty} \bbP_n\ab(\calE_n^c) \le \bbP_\cyc\ab(W(t) = 0) = 0.
    \]
    Then we conclude that $\calE_n$ is typical under $\bbP_n$.
\end{proof}

\subsection{Analytic tightness and identification of the limit}
Let $\Hol(\Omega)$ carry the topology of locally uniform convergence and its Borel $\sigma$-field as in \Cref{sec:preparation}.
Take the compact exhaustion
\[
    \forall j \ge 1, \quad K_j \defeq \set{z \mid \abs{z - t} \le h\ab(1 - \frac{1}{j + 1})}
\]
and a metric inducing this topology as
\[
    d_\hol(f, g) \defeq \sum_{j \ge 1} 2^{-j} \min \set{1, \sup_{z \in K_j} \abs{f(z) - g(z)}}.
\]
This metric makes $\Hol(\Omega)$ a complete separable space, which is recorded in \cite[Section 2]{Shirai12}.
For completeness, we give the argument here.
A $d_\hol$-Cauchy sequence is uniformly Cauchy on each $K_j$ and the resulting compatible limits define a function on $\Omega$, which is also holomorphic by Cauchy's integral formula \Cref{thm:prelim-cauchy}.
Then by convergence on every $K_j$ together with the summable tail of the metric, we obtain the convergence under the metric $d_\hol$.
For separability, note that Taylor polynomials centered at $t$ approximate every holomorphic function locally uniformly.
Approximating their coefficients by numbers with rational real and imaginary parts gives a countable dense set of polynomials in $z - t$.

The main lemma in this part is the following convergence result.
\begin{lemma} \label{lem:holomorphic-cycle-convergence}
    As $n$ goes to $\infty$, both $Y_n$ and $P_G$ converge in distribution to $W$ in $\Hol(\Omega)$.
\end{lemma}
\begin{proof}
    The polynomial $Y_n$ has real coefficients and the disk $\Omega \subset D_{h_0}$ is invariant under complex conjugation.
    Taking $z' = \overline z$ in the uniform second-moment limit of \Cref{cor:fixed-truncation-moments} gives, for some $n_0$,
    \[
        \sup_{n \ge n_0} \sup_{z \in K} \E[\bbP_n]{\abs{Y_n(z)}^2} < \infty
        \qquad \text{for every } K \Subset \Omega.
    \]
    Thus \Cref{cor:prelim-holomorphic-tightness}, proved using \Cref{lem:prelim-area-mean,thm:prelim-montel}, gives tightness of the laws of $Y_n$ in $\Hol(\Omega)$.

    By Prokhorov's theorem \cite[Theorem~5.1]{Billingsley99}, every subsequence has a further subsequence converging in distribution to a random $V \in \Hol(\Omega)$.
    Since point evaluations are continuous in the locally uniform topology, \Cref{lem:SSC-real-joint-limit} gives
    \[
        \ab(V(x_1), \ldots, V(x_k)) \stackrel{\mathrm{d}}{=} \ab(W(x_1), \ldots, W(x_k))
        \qquad \text{for every finite list } x_1, \ldots, x_k \in I.
    \]

    Set $x_m = t + h/(m + 2)$ for $m \ge 1$.
    Since $x_m \to t \in \Omega$, the identity theorem in \Cref{thm:prelim-holomorphic-limits} shows that the values at these points determine each $f \in \Hol(\Omega)$.
    To see that the reconstruction is measurable, use the Taylor expansion at $t$ to write
    \[
        c_0(f) = f(t), \qquad
        c_j(f) = \lim_{m \to \infty} \frac{f(x_m) - \sum_{k = 0}^{j - 1} c_k(f)(x_m - t)^k}{(x_m - t)^j},
        \qquad j \ge 1,
    \]
    where $c_j(f) = f^{(j)}(t)/j!$.
    Thus each $c_j(f)$ depends measurably on $(f(t), f(x_1), f(x_2), \ldots)$.
    Since cylinder sets generate the product Borel $\sigma$-field, these sequences have the same law for $V$ and $W$.
    Their Taylor polynomials therefore have the same law at each degree.
    By \Cref{thm:prelim-cauchy}, the Taylor polynomials converge locally uniformly on the disk $\Omega$.
    Applying bounded convergence to any bounded continuous functional on $\Hol(\Omega)$ gives $\Law(V) = \Law(W)$.
    Tightness and uniqueness of the subsequential limit now yield $Y_n \dlimit W$ in $\Hol(\Omega)$.

    Finally, $Y_n = P_G$ on $\calE_n$. For every bounded continuous functional $F$ on $\Hol(\Omega)$, \Cref{cor:truncation-event-typical} gives
    \[
        \abs{\E[\bbP_n]{F(P_G)} - \E[\bbP_n]{F(Y_n)}} \le 2\normsup{F} \bbP_n\ab(\calE_n^c) \longrightarrow 0.
    \]
    Thus $P_G \dlimit W$ in $\Hol(\Omega)$ as well.
\end{proof}

\subsection{Minimum modulus and local zero-freeness}
To prove the joint assertion in \Cref{thm:local-zero-freeness}, we apply the minimum modulus criterion to the truncated polynomial $Y_n$, which vanishes identically whenever $\calE_n$ fails.

\begin{proof}[Proof of \Cref{thm:local-zero-freeness}]
    The first assertion follows from \Cref{cor:truncation-event-typical}.
    Fix $0 < h' < h$ and set $K = \overline{D(t, h')} \Subset \Omega$.
    By \Cref{lem:holomorphic-cycle-convergence}, $Y_n \dlimit W$ in $\Hol(\Omega)$, and by \Cref{lem:analytic-cycle-limit}, $W$ is almost surely nowhere zero on $\Omega$.
    Applying \Cref{lem:prelim-minimum-modulus} to $Y_n$ on $K$ gives
    \[
        \bbP_n\ab(Y_n(z) \ne 0 \text{ for every } z \in K) \longrightarrow 1.
    \]
    Since $Y_n = P_G \id{\calE_n}$ and $K$ is nonempty, this event is exactly
    \[
        \calE_n \cap \set{P_G(z) \ne 0 \text{ for every } z \in K},
    \]
    which proves the second assertion.
\end{proof}
\section{At Zero Temperature: The Proper-coloring Endpoint} \label{sec:proper-coloring}

Now we handle the remaining case of Potts antiferromagnets at zero temperature, which corresponds to proper vertex colorings.
Fix $q \ge 3$ and $0 < d < d_\cond(q, 0)$.
Set
\[
    t_* \defeq -\frac{1}{q - 1}, \qquad b_* \defeq 1 - t_* = \frac{q}{q - 1}.
\]
Observe that at $t_*$ the diagonal entries of $K_{t_*}$ vanish. As in \Cref{prop:partition-function-reformulation}, we have
\begin{equation} \label{eq:coloring-endpoint-normalization}
    Z_G(q, 0) = q^n \ab(\frac{q - 1}{q})^{\abs{E(G)}} P_G(t_*).
\end{equation}
The key difference between zero and positive temperatures is that at zero temperature $P_G(t_*)$ can be zero on some graphs.
To overcome this, we will construct the truncation at one fixed positive-temperature parameter and extend its polynomial moment estimates to a disk containing $t_*$.
Throughout this section, we use the \Erdos-\Renyi sparse random graph law $\bbP_n = \calG(n, d/n)$ unless explicitly tilted.

We formally state the theorem in the same form as in \Cref{sec:zero-freeness}.
\begin{theorem}[Local zero-freeness at the coloring endpoint] \label{thm:proper-coloring-zero-free}
    There are a constant $h_* > 0$ and graph events $\calE_n^*$, independent of the complex parameter, such that
    \[
        \bbP_n\ab(\calE_n^* \land P_G(z) \neq 0 \text{ for every } \abs{z - t_*} \le h_*) \longrightarrow 1.
    \]
    Consequently, $G$ is $q$-colorable with probability tending to one and there is also a constant $r_* > 0$ such that, with probability tending to one, $Z_G(q, \zeta) \neq 0$ for every complex $\zeta$ with $\abs{\zeta} \le r_*$.
\end{theorem}

\subsection{A uniform margin below condensation}
The first step towards \Cref{thm:proper-coloring-zero-free} is about the Bethe functional at $t = t_*$ as in \Cref{sec:statistical-physics-benchmark} with $\Lambda(0) = 0$.
Recall the definition and note that all its factors are non-negative and bounded, and the Poisson series remains convergent as well.
Therefore the variational definition of $d_\cond(q, 0)$ is well defined and consistent with \cite[Theorem 1.2]{COKPZ18}.
The following argument gives the margin needed for positive-temperature anchors without assuming continuity of the threshold.
\begin{lemma} \label{lem:coloring-threshold-margin}
    For $0 < w < 1$, it holds that $d_\cond(q, w) \ge d_\cond(q, 0)$ and $d_\cond(q, 0) \le (q - 1)^2$.
    Now we fix $d < d' < d_\cond(q, 0)$.
    At every $s \in (t_*, 0)$, let $w_s \defeq (1 + (q - 1)s)/(1 - s)$.
    Then for the noisy likelihood $\ell$ with observation rate $u \in [0, 1]$,
    \begin{equation} \label{eq:coloring-uniform-noise-mean}
        \limsup_{n \to \infty} \frac{1}{n} \E[\bbQ_{n, s}]{\ell} \le K_* u^2, \qquad \text{where } K_* \defeq \frac{dq\e^{d'}}{d' - d} + \frac{\log q}{2}.
    \end{equation}
    Here the expectation includes the planted observations.
\end{lemma}
\begin{proof}
    For every $s = \theta t_*$ with $\theta \in (0, 1)$, let $\pi_\theta$ denote the law of $\vecu + \theta(\mu - \vecu)$ where $\mu \sim \pi \in \scrP_{\vecu}$.
    The vertex factors at $(s, \pi)$ do agree with those at $(t_*, \pi_\theta)$, and for two independent messages, set
    \[
        X \defeq q t_* \inner{\mu_1 - \vecu}{\mu_2 - \vecu}, \qquad g(a) \defeq \E{\Lambda(1 + aX)}, \quad a \in [0, 1].
    \]
    It follows immediately that $1 + X \ge 0$ and $\E{X} = 0$.
    By convexity of $\Lambda$, $g$ is convex with $g(0) = 0$ and $g(a) \ge 0$ by Jensen's inequality.
    Hence $g$ is non-decreasing on the interval $[0, 1]$.
    Observe that the edge terms at $(s, \pi)$ and $(t_*, \pi_\theta)$ are respectively $g(\theta)$ and $g(\theta^2)$.
    Thus for every density $r \ge 0$, the definition of the Bethe free energy gives
    \begin{equation} \label{eq:coloring-Bethe-softening}
        \calB_{r, s}(\pi) \le \calB_{r, t_*}(\pi_\theta).
    \end{equation}
    For every $r < d_\cond(q, 0)$, the right side is at most zero.
    Then taking the supremum over $\pi$ immediately gives the threshold comparison and in particular $d' < d_\cond(q, w_s)$.

    We prove the stated upper bound on the endpoint threshold directly.
    Let $A$ be uniform on $[q]$ and $\nu_\tau$ be the law of $\vecu + \tau(e_A - \vecu)$ where $e_A$ is the corresponding coordinate vector and $\tau \in (0, 1)$.
    For convenience, set $B_{a, b} = q\id{a = b} - 1$.
    Then with independent uniform $A_1, \ldots, A_k$, the vertex factor is
    \[
        \forall k \le K, \quad V_k = \frac{1}{q} \sum_a \prod_{i = 1}^k \ab(1 + t_* \cdot \tau B_{a, A_i}) = 1 + t_*^2 \tau^2 \sum_{i < j} B_{A_i, A_j} + O_K(\tau^3)
    \]
    by the fact that $\sum_a B_{a, b} = 0$ and $q^{-1} \sum_a B_{a, b} B_{a, c} = B_{b, c}$.
    Orthogonality gives that
    \[
        \E{\ab(\sum_{i < j} B_{A_i, A_j})^2} = (q - 1) \binom{k}{2}.
    \]
    Since $\E{V_k} = 1$, the expansion $\Lambda(1 + x) - x = x^2/2 + O(x^3)$ provides that
    \[
        f_k \defeq \E{\Lambda(V_k)} = \frac{q - 1}{2} t_*^4 \tau^4 \binom{k}{2} + O_K(\tau^5), \qquad k \le K.
    \]
    The edge factor is $E_{1, 2} = 1 + t_* \tau^2 B_{A_1, A_2}$ and consequently
    \[
        \E{\Lambda(E_{1, 2})} = \frac{q - 1}{2} t_*^2 \tau^4 + O(\tau^6).
    \]
    Fix $r > t_*^{-2}$ and $D \sim \Poisson(r)$.
    Each $f_k$ is nonnegative by Jensen's inequality and so discarding $D > K$ gives
    \[
        \calB_{r, t_*}(\nu_\tau) \ge \frac{q - 1}{2} \tau^4 \ab(t_*^4 \cdot \E{\binom{D}{2} \id{D \le K}} - \frac{r t_*^2}{2}) + O_K(\tau^5).
    \]
    As $K \to \infty$, the expression in parentheses tends to $r t_*^2(rt_*^2 - 1)/2 > 0$.
    We first fix a sufficiently large $K$ and then take $\tau$ sufficiently small to obtain a positive Bethe value, leading to $d_\cond(q, 0) \le t_*^{-2}$.
    In particular, our strict density assumption implies $dt_*^2 < 1$.

    Finally, at each fixed positive-temperature $s$, \Cref{lem:space-property,lem:noisy-variational-functional,thm:free-energy-transfer} together give
    \[
        \limsup_n \frac{1}{n} \E{\ell} \le \ab(\frac{L_0(s)^2}{4 \kappa(s)} + \frac{\log q}{2}) u^2
    \]
    where we recall that $L_0(s) = dqs^2$ and the constant in the variational bound is
    \[
        \kappa(s) = \frac{d(d' - d) \e^{-d'} q^2 s^4}{4(1 + (q - 1) s^2)(q - 1)}.
    \]
    Hence the factors $s^4$ cancel as
    \[
        \frac{L_0(s)^2}{4\kappa(s)} = \frac{d(q - 1)(1 + (q - 1) s^2) \e^{d'}}{d' - d} \le \frac{d q \e^{d'}}{d' - d}.
    \]
    Thus we conclude \eqref{eq:coloring-uniform-noise-mean}.
\end{proof}

\subsection{Local moments and concentration}
Now we establish the local moments and concentration near the critical endpoint $t_*$.
\begin{lemma}[Endpoint polynomial moments] \label{lem:coloring-endpoint-moments}
    There are an open disk $U_*$ centered at $t_*$ and a fixed open Frobenius ball $B$ about $\rho_0$, with closure in the interior of the simplex, on which all conclusions \eqref{eq:ER-local-moment-limits} and \eqref{eq:ER-cycle-mixed-moments} hold.
    The profile bound \eqref{eq:ER-weighted-type-bound} holds with constants uniform on compact subsets of $U_*^2$.
\end{lemma}
\begin{proof}
    To conclude the lemma, it suffices to verify that the proof of \Cref{lem:Erdos-Renyi-local-moments} applies at this critical endpoint.
    We first explain why the finite-profile expansion \eqref{eq:ER-finite-profile-expansion} remains valid when $K_{t_*}(a, a) = 0$.
    Fix the vertex types $s_1, \ldots, s_n$ and let $p$ be their empirical distribution.
    Write $1 + Q_{u, v}$ for the weight of an edge joining types $u$ and $v$.
    For the first moment, $u = a, v = a'$ and $1 + Q_{u, v} = K_z(a, a') = 1 + z A_{a, a'}$ and for the pair moment, $u = (a, b), v = (a', b')$ and $1 + Q_{u, v} = K_z(a, a') K_{z'}(b, b')$.
    A pair of vertices contributes $1$ if the edge is absent.
    Therefore its expected contribution is
    \[
        \ab(1 - \frac{d}{n}) \cdot 1 + \frac{d}{n} (1 + Q_{u, v}) = 1 + \frac{d}{n} Q_{u, v}.
    \]
    In particular, when $z = t_*$ and $a = a'$, the edge weight vanishes in both cases, but the expected contribution is $1 - d/n > 0$ for $n > d$.
    Then by independence of the edges,
    \[
        \E[\bbP_n]{\prod_{\set{i, j} \in E(G)} (1 + Q_{s_i, s_j})} = \prod_{i < j} \ab(1 + \frac{d}{n} Q_{s_i, s_j}) = W_{n, Q}(p).
    \]

    Now we consider the logarithm $\log W_{n, Q}(p)$ as the sum of the logarithms of the averaged factors.
    Here we use the branch of the logarithm vanishing at $1$.
    For $z, z'$ in a fixed bounded neighborhood of $t_*$, there is a constant $C > 0$ such that $\max_{u, v} \abs{Q_{u, v}} \le C$.
    Pick $n \ge 2dC$ such that $\abs{(d/n)Q_{u, v}} \le 1/2$.
    The power series of $\log(1 + w)$ at $w = 0$ gives, uniformly in the types and parameters,
    \[
        \log\ab(1 + \frac{d}{n} Q_{u,v}) = \frac{d}{n} Q_{u, v} - \frac{d^2}{2n^2} Q_{u, v}^2 + O(n^{-3}).
    \]
    Summing over the $\binom{n}{2}$ pairs and grouping by type, we conclude \eqref{eq:ER-finite-profile-expansion} with a uniform $O(n^{-1})$ remainder.

    The first-moment domination uses only $\Re z < 0$ and this holds on a disk about $t_*$ with a small constant radius.
    For the pair moment, the three quadratic coefficients in \eqref{eq:ER-local-rate-expansion} are respectively
    \[
        1 - dz, \qquad 1 - dz', \qquad \text{and} \qquad 1 - dzz'.
    \]
    Their real parts are strictly positive at $(t_*, t_*)$ since $dt_*^2 < 1$.
    Choose $U_*$ so that these real parts have a common positive lower bound and $d \abs{z z'} < 1$ for all $z, z' \in \overline{U_*}$.
    Then absorbing the cubic entropy remainder, we show that the uniform quadratic profile bound holds on the same fixed ball $B$ as in \Cref{eq:ER-local-quadratic-gap}.
    Therefore the Stirling bounds, Gaussian tail integral and Gaussian determinant computation in the proof of \Cref{lem:Erdos-Renyi-local-moments} are unchanged, proving the first two asserted moment limits and the profile bound.

    Lastly, for the mixed cycle moments, prescribing an edge between colors $a,b$ in \eqref{eq:ER-prescribed-subgraph} replaces its averaged factor $1 + (d/n)xA_{a, b}$ by $(d/n)K_x(a, b)$.
    The only factor divided out is the averaged one, whose modulus is at least $1/2$ for all sufficiently large $n$.
    The cycle trace then remains $1 + (q - 1)x^\iota$ and intersecting cycle lists still contribute $O(n^{-1})$.
    The same cycle enumeration thus gives \eqref{eq:ER-cycle-mixed-moments}.
\end{proof}

Now we fix such a ball $B$ from \Cref{lem:coloring-endpoint-moments} with its radius $r_B > 0$.
Pick a small $\eps_0 > 0$ such that
\[
    \eps_0 \le \min\;\set{\frac{1}{4}, \frac{1}{2(q - 1)}}, \qquad \set{z \;:\; \abs{z - t_*} \le 2\eps_0} \subset U_*.
\]
For simplicity, for every $\eps \in (0, \eps_0]$, write
\begin{equation} \label{eq:coloring-soft-anchor}
    s_\eps = t_* + \eps, \qquad L_\eps = 1 + \log(1/\eps), \qquad P_\eps = P_G(s_\eps), \qquad H_\eps = H_{G, B}(s_\eps, s_\eps).
\end{equation}
Clearly every such anchor has strictly positive weights. We define $R_{G, \eps}$ by \eqref{eq:soft-overlap-truncation} at $s_\eps$ and let
\[
    \frac{\d\bbQ_{n, \eps}}{\d\bbP_n} = \frac{P_\eps}{a_n(s_\eps)}, \qquad \frac{\d\bbQ_{n, B, \eps}}{\d\bbP_n} = \frac{H_\eps}{b_{n,\eps}}, \qquad b_{n, \eps} \defeq \E{H_\eps}.
\]
We mention here that \Cref{lem:coloring-endpoint-moments} clarifies that these normalizers are bounded above and away from zero uniformly in $(0, \eps_0]$ for all sufficiently large $n$.
With the above notation, we state the following uniform concentration phenomenon on $(0, \eps_0]$.
\begin{lemma} \label{lem:coloring-logarithmic-concentration}
    There are constants $c, C > 0$ independent of $\eps$ such that for each fixed $0 < \eps \le \eps_0$ and $0 < \beta \le 1$, and all sufficiently large $n$,
    \begin{equation} \label{eq:coloring-uniform-concentration}
        \Pr{\abs{X - \E{X}} > \beta n} \le C\exp\ab(-\frac{c\beta^2 n}{L_\eps^2}).
    \end{equation}
    This holds for $X = \ell$ under the single-replica planted law with any fixed observation rate in $[0, 1]$, and for $X = \log R_{G, \eps}$ under $\bbQ_{n, B, \eps}$.
    Meanwhile, for every fixed $\eta > 0$, there is also $c_\eta > 0$ independent of $\eps$ such that
    \begin{equation} \label{eq:coloring-uniform-overlap-tail}
        \E[\bbQ_{n, \eps}]{\mu_{G, s_\eps}^{\otimes 2}\ab(\normF{\rho - \rho_0} > \eta)} \le \exp\ab(-\frac{c_\eta n}{L_\eps^2})
    \end{equation}
    for all sufficiently large $n$ depending on the fixed $\eps, \eta$.
\end{lemma}
\begin{proof}
    Set
    \[
        k_- \defeq (q - 1) \eps, \qquad k_+ \defeq b_* - \eps \le b_*.
    \]
    Then each edge weight lies in the interval $[k_-, k_+]$.
    Thus the change in either observable under one edge edit is at most $C_0 L_\eps$ with $C_0$ depending only on $q$.
    For $\log R_{G, \eps}$ this follows from the cost $2\log(k_+/k_-)$; for $\ell$ it follows by subtracting the two log partition functions.
    Additionally, an observation edit has cost bounded in terms of $q$ alone since its weights lie in $[1/2, (q + 1)/2]$.
    Then conditional on the full latent assignment or pair assignment, the edge probabilities are at most $C_1/n$ and their sum is at most $C_1 n$ where $C_1$ is independent of $\eps$.
    Observation counts have total mean at most $n$.
    Hence by \Cref{lem:sparse-product-concentration}, conditional on the latent assignment $u$,
    \begin{equation} \label{eq:coloring-conditional-concentration}
        \Pr{\abs{X - \E{X \mid u}} > v \mid u} \le 2 \exp\ab(-\frac{v^2}{C_2\ab(n L_\eps^2 + L_\eps v)})
    \end{equation}
    for some uniform constant $C_2 > 0$.

    Next we control the latent profile $p$.
    In the single-replica case, its density relative to uniform spins is proportional to
    \[
        \exp\ab(\frac{d q s_\eps n}{2} \norm{p - \vecu}_2^2 + O(1))
    \]
    with a uniform $O(1)$ term and normalizer bounded below.
    Since $s_\eps < 0$, this density is uniformly bounded above.
    Then a direct multinomial concentration gives a bound $C\exp(-c a^2 n)$ for a profile deviation exceeding $a$, and $\E{\norm{p - \vecu}_1} \le Cn^{-1/2}$.
    For the pair case, by the uniform bound from \Cref{lem:coloring-endpoint-moments},
    \[
        \forall p' \in B, \quad \Pr{p = p'} \le Cn^{-(q^2 - 1)/2} \exp\ab(-cn \normF{p' - \rho_0}^2).
    \]
    Summing it over lattice cells, as in the analysis of \Cref{lem:Erdos-Renyi-local-moments}, we obtain $\E{\norm{p - \rho_0}_1} \le Cn^{-1/2}$.
    Now given a fixed $a > 0$, there are at most $(n + 1)^{q^2}$ possible profiles and therefore for all sufficiently large $n$,
    \[
        \Pr{\norm{p - \rho_0}_1 > a} \le \exp\ab(-c a^2 n).
    \]
    By symmetry of permuting vertices, the conditional mean $m_n(p) \defeq \E{X \mid u}$ depends only on the profile.
    Meanwhile, if two latent assignments differ at $h$ vertices, coupling their conditional edges by common uniform random variables only produces at most $C_3 h$ differing edges in expectation for some constant $C_3 > 0$.
    Then in the observation case, we use the same observation positions and add at most $C_3h$ differing marks in expectation, leading to the following Lipschitz property of $m_n$:
    \[
        \abs{m_n(p) - m_n(p')} \le C_4 L_\eps n\norm{p - p'}_1.
    \]
    Here $C_4$ is a uniform constant.
    Let $p_n^0$ be a feasible rounded uniform profile and put $c_n = m_n(p_n^0)$.
    The profile mean bounds imply $\abs{\E{X} - c_n} \le C_5 L_\eps \sqrt n$ for some constant $C_5 > 0$.
    For fixed $\eps, \beta$ and sufficiently large $n$, this is at most $\beta n/4$.
    That is to say, on a profile ball of radius $\beta/(8 C_4 L_\eps)$, this coupling bound gives $\abs{m_n(p) - c_n} \le \beta n/4$ for all sufficiently large $n$, and its complement has probability at most $C\exp(-c \beta^2 n/L_\eps^2)$.
    Applying \eqref{eq:coloring-conditional-concentration} at $v = \beta n/2$ and using $\beta \le 1 \le L_\eps$ gives \eqref{eq:coloring-uniform-concentration}.

    For the overlap, we spell out the explicit choice of the observation rate.
    Recall that in the two-replica observation experiment used in \Cref{lem:strong-overlap-tail}, the same locations are used for both replicas with independent label noises.
    The channel there is $C = \frac{1}{2} \bfI + \frac{1}{2q} \one \one^\top$ and it maps the overlap to $C^\top \rho C$ and satisfies
    \[
        \normF{C^\top \ab(\rho - \rho_0) C} \ge \frac{1}{4} \normF{\rho - \rho_0}.
    \]
    At observation rate $u$, the counts $N_v$ are independent $\Poisson(u)$ variables.
    Then the probability that a vertex is observed exactly once is $p_u = u\e^{-u}$.
    Testing the empirical noisy pair counts at these vertices with threshold $np_u\eta/(8q)$ gives an observable event $\calH$ and $c_0 = c_0(q, \eta) > 0$ such that
    \[
        \bbT\ab(\set{\normF{\rho - \rho_0} > \eta} \cap \calH^c) \le \e^{-c_0 p_u n}, \qquad \bbU(\calH) \le \e^{-c_0 p_u n}
    \]
    where similar to \Cref{lem:strong-overlap-tail}, $\bbT$ is the planted two-replica experiment and $\bbU$ keeps its graph and location laws but uses independent uniform labels.
    To justify the count bound, consider
    \[
        S_{a, b} \defeq \sum_v J_v \ab(\id{B_v = a, B_v' = b} - q^{-2}), \quad \text{where} \quad J_v \defeq \id{N_v = 1}.
    \]
    The test is $\calH = \set{\max_{a, b} \abs{S_{a, b}} \ge n p_u \eta/(8q)}$.
    Conditional on revealing the graph $G$ and two replicas $\sigma$ and $\tau$, the contributions from different vertices are independent and each lies in an interval of length $1$ with variance at most $\E{J_v} = p_u$.
    Summing over all vertices gives their conditional mean $n p_u ((C^\top \rho C)_{a, b} - q^{-2})$.
    Under $\bbU$, the same variance bound holds conditional on $G$ with zero mean.
    It allows us to construct the Doob martingale by exposing vertices one by one with increments bounded by $1$ and variance sum at most $n p_u$.
    By \Cref{lem:Freedman-inequality} together with a union bound over the $q^2$ coordinates, we obtain the displayed test bounds with constants depending only on $q$ and $\eta$.

    Choose a fixed $u \in (0, 1]$ such that $K_* u^2 \le c_0 p_u/32$.
    We mention here that by \eqref{eq:coloring-uniform-noise-mean}, $u$ is independent of $\eps$.
    For each fixed $\eps$ and sufficiently large $n$, both log-likelihoods have mean at most $c_0 p_u n/16$.
    Let $\calD = \set{\ell, \ell' \le c_0 p_un/4}$.
    By \eqref{eq:coloring-uniform-concentration} at $\beta = \min\set{c_0 p_u/8, 1}$,
    \[
        \bbT\ab(\calD^c) \le C \exp(-c_6 n/L_\eps^2)
    \]
    for some uniform constant $c_6 > 0$.
    After integrating out the two hidden replicas, the observable density is exactly $\d\bbT_\obs/\d\bbU = \exp(\ell + \ell')$.
    It is at most $\exp(c_0 p_u n/2)$ on $\calD$, and therefore
    \[
    \begin{aligned}
        \bbT\ab(\normF{\rho - \rho_0} > \eta) &\le \bbT\ab(\set{\normF{\rho - \rho_0} > \eta} \cap \calH^c) + \bbT(\calD^c) + \bbT(\calH \cap \calD) \\
        &\le \e^{-c_0 p_u n} + C\e^{-c_6n/L_\eps^2} + \e^{-c_0p_un/2}.
    \end{aligned}
    \]
    We take $n$ sufficiently large and then conclude \eqref{eq:coloring-uniform-overlap-tail}.
\end{proof}

\subsection{The fixed truncation limiting the endpoint}
Now we construct the graph event for truncation at $s_\eps = t_* + \eps$ as in \Cref{lem:fixed-graph-truncation-real}.
Observe that taking $t = s_\eps$ in \eqref{eq:complex-edge-weight-comparison} gives $L_t = 1/\eps$.
Thus by \eqref{eq:fixed-truncation-radius-budget}, $h \le \eps/2 < \abs{s_\eps - t_*}$ and the resulting disk does not contain $t_*$.
On the other hand, for every $\abs{z - t_*} \le \eps$, we have $\abs{K_z(a, a)} \le (q - 1)\eps = K_{s_\eps}(a, a)$.
Since the off-diagonal entries of $K_{s_\eps}$ are bounded away from zero, comparing the configuration weights on a graph with $O(n)$ edges only introduces a factor of $\e^{O(\eps n)}$.
To absorb this factor, we first apply \Cref{lem:coloring-logarithmic-concentration} to estimate how the exponent $\gamma$ in \eqref{eq:three-real-truncation-errors} depends on $\eps$.
\begin{lemma} \label{lem:coloring-quantitative-truncation}
    There are constants $a_0, c_*, C_{\e} > 0$ independent of $\eps$ such that with
    \[
        \alpha_\eps \defeq \frac{a_0}{L_\eps^2}, \qquad \gamma_\eps \defeq \frac{c_*}{L_\eps^6}, \qquad \calE_{n, \eps} \defeq \set{R_{G, \eps} \le \e^{-\alpha_\eps n/2}, \abs{E(G)} \le C_{\e} n},
    \]
    for every fixed $\eps \in (0, \eps_0]$ and all sufficiently large $n$,
    \begin{equation} \label{eq:coloring-three-real-errors}
        \E{P_\eps \id{\calE_{n, \eps}^c}} + \E{H_\eps \id{\calE_{n, \eps}^c}} + \E{(P_\eps^2 - H_\eps) \id{\calE_{n,\eps}}} \le \e^{-\gamma_\eps n}.
    \end{equation}
\end{lemma}
\begin{proof}
    Recall the definition of $\psi_B$ and observe that on the overlap ball of radius $r_B/2$, the soft distance $\psi_B$ is at least $r_B/2$.
    By \eqref{eq:coloring-uniform-overlap-tail}, there is a constant $c_\ov > 0$ independent of $\eps$ such that
    \[
        \E[\bbQ_{n, \eps}]{R_{G, \eps}} \le \e^{-r_B n/2} + \e^{-c_\ov n / L_\eps^2}.
    \]
    Choose $0 < a_0 \le \frac{1}{4} \min\set{r_B/2, c_\ov, 1}$ and define $\calT_{n, \eps} = \set{R_{G, \eps} \le \e^{-\alpha_\eps n}}$.
    By Markov's inequality, for all sufficiently large $n$,
    \[
        \bbQ_{n, \eps}\ab(\calT_{n, \eps}^c) \le 2\e^{-3\alpha_\eps n} \le \e^{-2\alpha_\eps n}.
    \]
    Thus the lost single mass on $\set{R_{G, \eps} > \e^{-\alpha_\eps n/2}}$ is at most $a_n(s_\eps) \e^{-2\alpha_\eps n}$.

    Conditional on $\calT_{n, \eps}$, $H_\eps \ge (1 - \e^{-\alpha_\eps n}) P_\eps^2$.
    Consequently, by the Cauchy--Schwarz inequality,
    \[
        \bbQ_{n, B, \eps}\ab(\calT_{n, \eps}) \ge \frac{\ab(1 - \e^{-\alpha_\eps n}) a_n(s_\eps)^2 \ab(1 - \e^{-2\alpha_\eps n})^2}{b_{n, \eps}}.
    \]
    For all sufficiently large $n$, the uniform normalizer bounds make this at least a constant $c_1 > 0$.
    By \eqref{eq:coloring-uniform-concentration} with $F = \log R_{G, \eps}$ at deviation $\alpha_\eps n/4$, the upper bound is $C\exp\ab(-\frac{c a_0^2 n}{16 L_\eps^6})$.
    If $\E[\bbQ_{n, B, \eps}]{F} > -3 \alpha_\eps n/4$, this same bound would apply to $\calT_{n, \eps}$ contradicting the positive lower bound for large $n$.
    Hence the mean is at most $-3\alpha_\eps n/4$ and a second application shows that there exists a constant $c_2 > 0$ independent of $\eps$ such that
    \[
        \bbQ_{n, B, \eps}\ab(R_{G, \eps} > \e^{-\alpha_\eps n/2}) \le C\exp(-c_2 n/L_\eps^6).
    \]
    Multiplying by $b_{n, \eps}$ bounds the lost central-pair mass.
    On the retained soft event,
    \[
        P_\eps^2 - H_\eps \le \frac{\e^{-\alpha_\eps n/2}}{1 - \e^{-\alpha_\eps n/2}} H_\eps,
    \]
    so its expectation is at most $2 b_{n, \eps} \e^{-\alpha_\eps n/2}$ for all sufficiently large $n$.

    It remains to impose a uniform edge cap.
    Set $K_\e \defeq db_*^2$ and $C_\e \defeq K_\e \ab(\e^2 - 1) + 2$.
    Then for every $n \ge 2d$, under either planted law, conditional on the latent assignment, the sum of independent edge probabilities is at most $K_\e n$.
    Hence, for $v \in [0, 1]$ with $M = \abs{E(G)}$, multiplying the conditional Bernoulli generating functions together with $\id{M > C_\e n} \le \e^{M - C_\e n}$ gives
    \begin{equation} \label{eq:coloring-weighted-edge-tail}
        \E[\nu_n]{\e^{v M} \id{M > C_\e n}} \le \exp\ab((K_\e(\e^{v + 1} - 1) - C_\e)n) \le \e^{-2n},
    \end{equation}
    where $\nu_n$ is either $\bbQ_{n, \eps}$ or $\bbQ_{n, B, \eps}$.
    At $v = 0$, the added losses are at most $a_n(s_\eps)\e^{-2n}$ and $b_{n,\eps}\e^{-2n}$, respectively, and the surviving non-central mass can only decrease.
    All normalizers are uniformly bounded.
    Therefore, choosing $0 < c_* < \frac{1}{4} \min\set{a_0/2, c_2, 1}$ absorbs the fixed prefactors for all sufficiently large $n$ and thus leads to \eqref{eq:coloring-three-real-errors}.
\end{proof}

Now we choose $\eps > 0$ and keep it fixed for the rest of the proof.
Pick
\[
    \abs{t_*} < r < \min \set{1, d^{-1/2}, (q - 1)^{-1/3}}.
\]
This is possible because $q \ge 3$ and $d t_*^2 < 1$.
Then pick $\eps \in (0, \eps_0]$ sufficiently small such that
\begin{equation} \label{eq:coloring-endpoint-radius-budget}
    \abs{t_*} + \eps < r, \qquad 4\eps \le 1, \qquad 4\eps C_\e \le \frac{\gamma_\eps}{2} = \frac{c_*}{2L_\eps^6}.
\end{equation}
We mark here that the last choice is possible since $\eps (1 + \log(1/\eps))^6 \to 0$ as $\eps \downarrow 0$.

Define
\[
    D_* \defeq \set{z \;:\; \abs{z - t_*} \le \eps}, \qquad \Omega_* \defeq \set{z \;:\; \abs{z - t_*} < \eps}, \qquad \calE_n^* \defeq \calE_{n, \eps}, \qquad Y_n^*(z) \defeq P_G(z) \id{\calE_n^*}.
\]
We provide the following proposition on absolute truncation errors across zero temperature.
\begin{proposition} \label{prop:coloring-complex-truncation}
    For some fixed $c, C > 0$ and all sufficiently large $n$,
    \begin{align}
        \E{\sup_{z \in D_*}\abs{P_G(z) - Y_n^*(z)}} &\le C\e^{-cn}, \label{eq:coloring-first-absolute-error} \\
        \E{\sup_{z, z' \in D_*} \abs{Y_n^*(z)Y_n^*(z') - H_{G, B}(z, z')}} &\le C\e^{-cn}. \label{eq:coloring-pair-absolute-error}
    \end{align}
    As a consequence, the first, pair and mixed cycle moments of $Y_n^*$ have the limits in \Cref{lem:coloring-endpoint-moments} uniformly on $D_*$.
    In particular, there exists an integer $n_0 > 0$ such that $\sup_{n \ge n_0} \sup_{z \in D_*} \E{\abs{Y_n^*(z)}^2} < \infty$.
\end{proposition}
\begin{proof}
    For each $z \in D_*$, we have
    \[
    \begin{aligned}
        \abs{K_z(a, a)} &= (q - 1) \abs{z - t_*} \le (q - 1) \eps = K_{s_\eps}(a, a), \\
        \frac{\abs{K_z(a, b)}}{K_{s_\eps}(a, b)} &= \frac{\abs{1 - z}}{b_* - \eps} \le 1 + \frac{2\eps}{b_* - \eps} \le \e^{2\eps},
    \end{aligned}
    \]
    where the last inequality uses $b_* - \eps > 1$.
    Hence with $\lambda = 2\eps$, comparing the configuration weights gives
    \begin{equation} \label{eq:coloring-edge-domination}
    \begin{aligned}
        \sup_{D_*} \abs{P_G} &\le \e^{\lambda M} P_\eps, \\
        \sup_{D_*^2} \abs{H_{G, B}} &\le \e^{2\lambda M} H_\eps, \\
        \sup_{D_*^2} \abs{P_G(z) P_G(z') - H_{G, B}(z, z')} &\le \e^{2\lambda M}\ab(P_\eps^2 - H_\eps).
    \end{aligned}
    \end{equation}
    Split the lost first mass at $M = C_\e n$.
    By \eqref{eq:coloring-three-real-errors} and \eqref{eq:coloring-weighted-edge-tail},
    \[
        \E{\sup_{D_*} \abs{P_G - Y_n^*}} \le \e^{\lambda C_\e n - \gamma_\eps n} + a_n(s_\eps) \e^{-2n} \le \e^{-\gamma_\eps n/2} + a_n(s_\eps) \e^{-2n}.
    \]
    For the pair error use the exact identity
    \[
        Y_n^*(z) Y_n^*(z') - H_{G, B}(z, z') = \id{\calE_n^*} (P_G(z) P_G(z') - H_{G, B}(z, z')) - \id{(\calE_n^*)^c}H_{G, B}(z, z').
    \]
    The first term is always under the edge cap while the second can be split at that cap.
    Thus the expected supremum of the absolute pair error is at most
    \[
        \e^{2\lambda C_\e n} \ab(\E{\ab(P_\eps^2 - H_\eps) \id{\calE_n^*}} + \E{H_\eps \id{\ab(\calE_n^*)^c}}) + b_{n, \eps} \e^{-2n} \le \e^{-\gamma_\eps n/2} + b_{n, \eps} \e^{-2n}.
    \]
    To simply explain this upper bound, $2\lambda \le 1$ permits the weighted tail bound and $2\lambda C_\e \le \gamma_\eps/2$ pays for the capped comparison.
    The two asserted absolute error bounds then follow from the boundedness of the normalizers.
    
    With the above arguments, the first and pair moments follow from \Cref{lem:coloring-endpoint-moments}.
    For the cycle moment, any fixed product of factorial cycle counts is bounded by $n^k$ for a fixed $k$.
    Multiplying \eqref{eq:coloring-first-absolute-error} by $n^k$ then proves the mixed-moment transfer.
    Finally, $Y_n^*$ has real coefficients and $D_*$ is conjugation invariant.
    Letting $z' = \overline z$ in the pair moment gives the uniform second absolute-moment bound, which completes the proof of the full proposition.
\end{proof}

\subsection{Small-subgraph conditioning and the endpoint analytic limit}
We finish the proof without assuming in advance that the graph is colorable or that $\calE_n^*$ is typical.
On an auxiliary space, take independent $C_\iota \sim \Poisson(\mu_\iota)$ and define
\begin{equation} \label{eq:coloring-cycle-limit}
    W_*(z) \defeq a(z) \exp\ab(\sum_{\iota \ge 3} (C_\iota - \mu_\iota) \delta_\iota(z) + \sum_{\iota \ge 3} C_\iota \ab(\log(1 + \delta_\iota(z)) - \delta_\iota(z))).
\end{equation}
In addition, set $\vartheta \defeq d r^2$ and $\kappa \defeq (q - 1) r^3$.
By \eqref{eq:coloring-endpoint-radius-budget}, $\vartheta, \kappa < 1$.
As in \eqref{eq:cycle-series-absolute-bounds}, the expected sums of absolute supremum norms on $D_*$ are bounded by
\[
    (q - 1) \sum_{\iota \ge 3} \frac{\ab(\sqrt{d} r)^\iota}{\sqrt{2\iota}}, \qquad \frac{(q - 1)^2}{4(1 - \kappa)} \sum_{\iota \ge 3} \frac{\vartheta^\iota}{\iota},
\]
respectively, which are both finite.
Therefore by Tonelli's theorem, they exhibit absolute uniform convergence almost surely.
Thus $W_*$ is a nowhere-zero holomorphic function on $\Omega_*$ and is strictly positive at real points of $D_*$.
\eqref{eq:finite-compensated-cycle-product} defines the finite products $W_{*, L}$ and they satisfy that, for each real $x \in D_*$,
\begin{equation} \label{eq:coloring-cycle-L2-tail}
    \E{\abs{W_*(x) - W_{*, L}(x)}^2} = a(x)^2 \ab(\e^{S_\infty(x)} - \e^{S_L(x)}) \longrightarrow 0,
\end{equation}
where $S_L(x) = \sum_{\iota = 3}^L \mu_\iota \delta_\iota(x)^2$ and $S_\infty(x)$ denotes the series sum $\sum_{\iota \ge 3} \mu_\iota \delta_\iota(x)^2$.
Indeed, the independent Poisson generating functions give the martingale mean $a(x)$ and second moment $a(x)^2 \e^{S_L(x)}$ exactly as in \eqref{eq:cycle-product-L2}.

We are ready to present the lemma to show that the fixed event is typical and the polynomial limit holds.
\begin{lemma} \label{lem:coloring-functional-limit}
    We have $\bbP_n(\calE_n^*) \to 1$ and
    \[
        Y_n^* \dlimit W_*, \qquad P_G \dlimit W_* \text{ in } \Hol(\Omega_*).
    \]
\end{lemma}
\begin{proof}
    We first show the joint convergence of $Y_n^*$ at finitely many points in $J \defeq (t_*, t_* + \eps)$.
    Fix $x \in J$ and let $b_n^*(x) \defeq \E[\bbP_n]{Y_n^*(x)}$.
    Observe that all entries of $K_x$ are strictly positive and thus $Y_n^*(x) \ge 0$.
    By \Cref{lem:coloring-endpoint-moments,prop:coloring-complex-truncation}, we have
    \[
        b_n^*(x) \longrightarrow a(x) > 0, \qquad \frac{b_n^*(x)}{a_n(x)} \longrightarrow 1, \qquad \E[\bbP_n]{Y_n^*(x)^2} \longrightarrow a(x)^2 \e^{S_\infty(x)}.
    \]
    Moreover, by \Cref{prop:coloring-complex-truncation} and $b_n^*(x)/a_n(x) \to 1$, \eqref{eq:ER-cycle-mixed-moments} still holds with $P_G(x)$ and $a_n(x)$ replaced by $Y_n^*(x)$ and $b_n^*(x)$, respectively.

    Now fix $L \ge 3$ and recall that $X_n^{(L)} = (X_3, \ldots, X_L)$.
    By \Cref{lem:SSC-cycle-laws}, under $\bbP_n$ we have $X_n^{(L)} \dlimit (C_3, \ldots, C_L)$.
    Under the graph law with density $Y_n^*(x)/b_n^*(x)$ w.r.t.\ $\bbP_n$, the same proof gives joint convergence to independent Poisson variables of means $\mu_\iota (1 + \delta_\iota(x))$, $3 \le \iota \le L$.
    Then as in \eqref{eq:SSC-conditional-mean-cell}, for every fixed $c = (c_3, \ldots, c_L)$ we have
    \[
        \E[\bbP_n]{Y_n^*(x) \mid X_n^{(L)} = c} \longrightarrow a(x) \prod_{\iota = 3}^L (1 + \delta_\iota(x))^{c_\iota} \e^{-\mu_\iota \delta_\iota(x)}.
    \]
    Let $M_{n, L}^*(x) \defeq \E[\bbP_n]{Y_n^*(x) \mid X_n^{(L)}}$ and fix $x_1, \ldots, x_k \in J$.
    Observe that we condition on the same vector $X_n^{(L)}$ at all these points.
    Thus following the proof of \Cref{lem:SSC-real-joint-limit}, we obtain
    \[
        \ab(M_{n, L}^*(x_j))_{j = 1}^k \dlimit \ab(W_{*, L}(x_j))_{j = 1}^k,
    \]
    where the same $C_3, \ldots, C_L$ are used in all $k$ products.
    In addition, the proof of \eqref{eq:SSC-projection-residual} gives
    \[
        \limsup_{n \to \infty} \E[\bbP_n]{\abs{Y_n^*(x) - M_{n, L}^*(x)}^2} \le a(x)^2 \ab(\e^{S_\infty(x)} - \e^{S_L(x)}).
    \]
    Letting first $n \to \infty$ and then $L \to \infty$ and using \eqref{eq:coloring-cycle-L2-tail}, we conclude that
    \begin{equation} \label{eq:coloring-real-joint-limit}
        \ab(Y_n^*(x_1), \ldots, Y_n^*(x_k)) \dlimit \ab(W_*(x_1), \ldots, W_*(x_k)).
    \end{equation}

    Next we show that $\calE_n^*$ is typical under $\bbP_n$.
    Recall that $\calE_n^*$ is fixed when $x$ varies.
    Since $P_G(t_*)$ may vanish, we take $x_0 = t_* + \eps/2 \in J$.
    Then $P_G(x_0) > 0$ for every graph $G$ and thus $(\calE_n^*)^c = \set{Y_n^*(x_0) = 0}$.
    By \eqref{eq:coloring-real-joint-limit} and the Portmanteau inequality for the closed set $\set{0}$, we have
    \[
        \limsup_{n \to \infty} \bbP_n\ab((\calE_n^*)^c) \le \bbP_\cyc\ab(W_*(x_0) = 0) = 0,
    \]
    where the last equality follows from the strict positivity of $W_*(x_0)$.

    It remains to show the convergence in $\Hol(\Omega_*)$.
    By \Cref{cor:prelim-holomorphic-tightness}, the uniform second absolute-moment bound in \Cref{prop:coloring-complex-truncation} gives tightness of the laws of $Y_n^*$ in $\Hol(\Omega_*)$.
    Let $V$ be any subsequential limit in distribution.
    By continuity of point evaluations and \eqref{eq:coloring-real-joint-limit}, $V$ and $W_*$ have the same joint distribution at every finite list of points in $J$.

    Observe that $t_* \notin J$.
    Set $x_m = t_* + \eps/(m + 2)$ for $m \ge 1$.
    Since $x_m \in J$ for every $m \ge 1$, the laws of $(V(x_m))_{m \ge 1}$ and $(W_*(x_m))_{m \ge 1}$ agree on all cylinder sets and thus coincide.
    For every $f \in \Hol(\Omega_*)$, by continuity at $t_*$ we have
    \[
        c_0(f) = f(t_*) = \lim_{m \to \infty} f(x_m).
    \]
    Starting with this $c_0(f)$, the recursion in the proof of \Cref{lem:holomorphic-cycle-convergence} shows that every Taylor coefficient at $t_*$ is a measurable function of $(f(x_m))_{m \ge 1}$.
    Thus the Taylor polynomials of $V$ and $W_*$ have the same law at each degree.
    Since the Taylor polynomials converge locally uniformly on $\Omega_*$, applying bounded convergence to any bounded continuous functional on $\Hol(\Omega_*)$ gives $\Law(V) = \Law(W_*)$.
    Together with tightness, this gives $Y_n^* \dlimit W_*$ in $\Hol(\Omega_*)$.
    Finally, $Y_n^* = P_G$ on $\calE_n^*$ and $\bbP_n(\calE_n^*) \to 1$, which gives the same convergence for $P_G$.
\end{proof}

\begin{proof}[Proof of \Cref{thm:proper-coloring-zero-free}]
    Set $h_* = \eps/2$ and let $K = \overline{D(t_*, h_*)} \Subset \Omega_*$.
    By \Cref{lem:coloring-functional-limit}, $Y_n^* \dlimit W_*$ in $\Hol(\Omega_*)$.
    Recall that $W_*$ defined in \eqref{eq:coloring-cycle-limit} is almost surely nowhere zero on $\Omega_*$.
    Then applying \Cref{lem:prelim-minimum-modulus} to $Y_n^*$ on $K$ gives
    \[
        \bbP_n\ab(Y_n^*(z) \ne 0 \text{ for every } z \in K) \longrightarrow 1.
    \]
    Observe that $Y_n^*(z) = P_G(z) \id{\calE_n^*}$ and $\calE_n^*$ is independent of $z$.
    Thus
    \[
        \set{Y_n^*(z) \ne 0 \text{ for every } z \in K}
        = \calE_n^* \cap \set{P_G(z) \ne 0 \text{ for every } z \in K},
    \]
    which proves the first assertion.

    Now we show that both remaining assertions hold on the above event.
    Since $t_* \in K$, we have $P_G(t_*) \ne 0$ and hence $Z_G(q, 0) \ne 0$ by \eqref{eq:coloring-endpoint-normalization}.
    Recall that $Z_G(q, 0)$ counts the proper $q$-colorings of $G$.
    Thus $G$ is $q$-colorable.

    Lastly, for every complex $\zeta \ne -(q - 1)$, let $t(\zeta) \defeq (\zeta - 1)/(q - 1 + \zeta)$.
    As in the proof of \Cref{prop:partition-function-reformulation}, for every $a, b \in [q]$ we have
    \[
        \frac{q - 1 + \zeta}{q} K_{t(\zeta)}(a, b) = 1 + (\zeta - 1) \id{a = b}.
    \]
    Taking the product over all edges and summing over all configurations gives
    \[
        Z_G(q, \zeta) = q^n \ab(\frac{q - 1 + \zeta}{q})^{\abs{E(G)}} P_G(t(\zeta)).
    \]
    Set
    \[
        r_* \defeq \min \set{\frac{q - 1}{2}, \frac{h_* (q - 1)^2}{2q}}.
    \]
    Then for every $\abs{\zeta} \le r_*$, we have $\abs{q - 1 + \zeta} \ge (q - 1)/2$ and thus
    \[
        \abs{t(\zeta) - t_*} = \frac{q \abs{\zeta}}{(q - 1) \abs{q - 1 + \zeta}} \le \frac{2q \abs{\zeta}}{(q - 1)^2} \le h_*.
    \]
    Hence $t(\zeta) \in K$ and $P_G(t(\zeta)) \ne 0$.
    Together with $q - 1 + \zeta \ne 0$, this gives $Z_G(q, \zeta) \ne 0$ for every $\abs{\zeta} \le r_*$ and concludes the proof.
\end{proof}

\section{Approximate Counting by Polynomial Interpolation} \label{sec:polynomial-interpolation}

With the local zero-freeness results in \Cref{sec:zero-freeness,sec:proper-coloring} in hand, we are ready to prove \Cref{thm:counting-condensation}.
Recall that $P_G(0) = 1$ and our goal is to approximate $P_G(t)$.
Following the polynomial interpolation method of \cite{Barvinok2016}, we will show that once we have zero-freeness in a neighborhood of $[t, 0]$, it suffices to compute the first $O(\log(n/\eps))$ Taylor coefficients of $\log P_G$ at zero.
To compute these coefficients, we follow the approach of \cite{PR17} and enumerate small connected induced subgraphs of $G$.
The main difficulty is that the maximum degree of $G \sim \calG(n, d/n)$ is $\Theta(\log n/\log\log n)$ with high probability.
We will bound the number of connected vertex sets of each size directly.

Throughout this section, we fix $q, d, w$ as in \Cref{thm:counting-condensation} and let $n = \abs{V(G)}$ and $m = \abs{E(G)}$.
By \Cref{prop:partition-function-reformulation}, we have
\[
    Z_G(q, w) = q^n \xi^m P_G(t) \qquad \text{where } t = \frac{w - 1}{q - 1 + w}, \quad \xi = \frac{q - 1 + w}{q}.
\]
When $w = 1$ or $m = 0$, we simply output $q^n$.
Hence in the following we assume $w < 1$ and $m \ge 1$, and in particular $t < 0$.

\subsection{Computing the Taylor coefficients of the logarithm}
We first explain why a coefficient of degree $j$ can be computed by considering connected induced subgraphs on at most $j$ vertices.
For every finite simple graph $H$, write
\[
    P_H(z) = 1 + \sum_{j \ge 1} a_j(H) z^j, \qquad \log P_H(z) = \sum_{j \ge 1} \ell_j(H) z^j.
\]
Here we consider the formal power series of $\log P_H$ at zero, which is well defined since $P_H(0) = 1$.
Recall that $K_z(a, b) = 1 + z A_{a, b}$ where $A_{a, b} = q \id{a = b} - 1$.
For every $F \subseteq E(H)$, let $V(F)$ be the set of vertices incident to the edges in $F$ and set
\[
    b(F) \defeq q^{-\abs{V(F)}} \sum_{\sigma \in [q]^{V(F)}} \prod_{\set{u, v} \in F} A_{\sigma(u), \sigma(v)}
\]
with the convention that $b(\emptyset) = 1$.
Expanding the product in the definition of $P_H$ and summing over the colors outside $V(F)$ gives
\[
    P_H(z) = \sum_{F \subseteq E(H)} b(F) z^{\abs F}.
\]
We obtain the following expression for the coefficients $\ell_j(G)$ of $\log P_G$ in terms of connected vertex sets.
\begin{lemma} \label{lem:interpolation-connected-support}
    If $(V(F), F)$ has a vertex of degree one, then $b(F) = 0$.
    For every $j \ge 1$, define
    \[
        \omega_j(H) \defeq \sum_{T \subseteq V(H)} (-1)^{\abs{V(H)} - \abs T} \ell_j(H[T]).
    \]
    Then $\omega_j(H) = 0$ whenever $H$ is disconnected or $\abs{V(H)} > j$.
    In particular, we have
    \begin{equation} \label{eq:interpolation-mobius-coefficients}
        \ell_j(G) = \sum_{\substack{S \subseteq V(G),\, 1 \le \abs S \le j \\ G[S] \text{ is connected}}} \omega_j(G[S]).
    \end{equation}
    Moreover, $a_j(H) \in q^{-j} \mathbb Z$ and $\ell_j(H) \in (j! q^j)^{-1} \mathbb Z$ for every $H$.
\end{lemma}
\begin{proof}
    Suppose that $u$ is a vertex of degree one in $(V(F), F)$ and let $v$ be its unique neighbor.
    Fix the colors of all vertices except $u$.
    Observe that the only factor depending on $\sigma(u)$ is $A_{\sigma(u), \sigma(v)}$ and
    \[
        \frac{1}{q} \sum_{a \in [q]} A_{a, \sigma(v)} = 0.
    \]
    Thus $b(F) = 0$.
    In particular, if $b(F) \neq 0$, then $2 \abs{F} \ge 2 \abs{V(F)}$ by summing the degrees.
    Since $q^{\abs{V(F)}} b(F)$ is an integer, summing over all $F$ of size $j$ gives $q^j a_j(H) \in \mathbb Z$.

    Now by the formal power series of $\log(1 + z)$, we have
    \begin{equation} \label{eq:interpolation-log-tuples}
        \ell_j(H) = \sum_{r = 1}^j \frac{(-1)^{r + 1}}{r} \sum_{\substack{F_1, \ldots, F_r \subseteq E(H),\, F_i \neq \emptyset \\ \abs{F_1} + \cdots + \abs{F_r} = j}} \prod_{i = 1}^r b(F_i).
    \end{equation}
    The inner sum runs over ordered tuples, and the edge sets may intersect or even coincide.
    For every nonzero summand, let $U = \bigcup_{i = 1}^r V(F_i)$.
    By the above argument,
    \[
        \abs{U} \le \sum_{i = 1}^r \abs{V(F_i)} \le \sum_{i = 1}^r \abs{F_i} = j.
    \]
    Meanwhile, $q^j \prod_{i = 1}^r b(F_i)$ is an integer and $r$ divides $j!$, which gives the assertion on the denominator of $\ell_j(H)$.

    Observe that the same tuple contributes to $\ell_j(H[T])$ if and only if $U \subseteq T$.
    Thus its contribution to $\omega_j(H)$ is multiplied by
    \[
        \sum_{U \subseteq T \subseteq V(H)} (-1)^{\abs{V(H)} - \abs T} = \id{U = V(H)}.
    \]
    This gives $\omega_j(H) = 0$ when $\abs{V(H)} > j$.

    Next suppose that $H$ is disconnected.
    Write $V(H) = V_1 \sqcup V_2$ where $V_1, V_2$ are nonempty and there is no edge between them.
    For $T_i \subseteq V_i$, $i = 1, 2$, we have
    \[
        P_{H[T_1 \cup T_2]}(z) = P_{H[T_1]}(z) P_{H[T_2]}(z), \qquad
        \ell_j(H[T_1 \cup T_2]) = \ell_j(H[T_1]) + \ell_j(H[T_2]).
    \]
    In the definition of $\omega_j(H)$, the first term vanishes after summing over $T_2 \subseteq V_2$ and similarly the second term vanishes after summing over $T_1 \subseteq V_1$.
    Lastly, by \Mobius inversion, $\ell_j(G) = \sum_{S \subseteq V(G)} \omega_j(G[S])$.
    Together with $\ell_j(G[\emptyset]) = 0$, this gives \eqref{eq:interpolation-mobius-coefficients}.
\end{proof}

It remains to enumerate the sets $S$ in \eqref{eq:interpolation-mobius-coefficients}.
We follow the connected-subset framework as in \cite{PR17}.
For every $1 \le s \le n$, let $N_s(G)$ be the number of sets $S \subseteq V(G)$ of size $s$ such that $G[S]$ is connected.
Fix an integer $B > 2\e(d + 1)$ and define
\begin{equation} \label{eq:interpolation-enumeration-event}
    \calA_n \defeq \set{N_s(G) \le n^2 B^s \text{ for every } 1 \le s \le n}.
\end{equation}
We choose the same event for all $s$ since the number of coefficients to be computed depends on $\eps$.

\begin{lemma} \label{lem:interpolation-coefficient-oracle}
    Under $\bbP_n = \calG(n, d/n)$, we have $\bbP_n(\calA_n) = 1 - O_d(n^{-1})$.
    Moreover, there is a deterministic algorithm which, given a graph $G$ and an integer $k \ge 1$, either computes $\ell_1(G), \ldots, \ell_k(G)$ exactly or reports failure.
    On $\calA_n$, the algorithm succeeds for every $k \ge 1$.
    On every input, the number of bit operations is at most
    \[
        \operatorname{poly}_{q, B}(n, k) \ab(B(q + 1))^k.
    \]
\end{lemma}
\begin{proof}
    We first show that $\calA_n$ is typical under $\bbP_n$.
    For every fixed set $S$ of size $s \ge 2$, if $G[S]$ is connected, pick a spanning tree as its certificate.
    Recall that there are at most $s^{s - 2}$ labeled trees on $S$ by Cayley's formula.
    Thus by a union bound, for every $2 \le s \le n$,
    \[
        \E[\bbP_n]{N_s(G)} \le \binom{n}{s} s^{s - 2} \ab(\frac{d}{n})^{s - 1} \le \frac{n \e^s d^{s - 1}}{s^2} \le n \ab(\e(d + 1))^s.
    \]
    Since $N_1(G) = n$, by Markov's inequality we have
    \[
        \bbP_n\ab(\calA_n^c) \le \frac{1}{n} \sum_{s = 2}^n \ab(\frac{\e(d + 1)}{B})^s = O_d(n^{-1}).
    \]

    Now we describe the algorithm.
    Starting with all singletons, we enumerate the connected vertex sets in increasing order of their sizes up to $\min \set{k, n}$.
    For every connected set $S$ of size $s - 1$ and every $v \notin S$ having a neighbor in $S$, we generate $S \cup \set{v}$.
    We store the resulting sets of size $s$ as sorted lists in a balanced search tree to avoid repetitions.
    Every connected set of size $s$ can be obtained in this way since deleting a leaf of a spanning tree leaves a connected set of size $s - 1$.

    Once we have found more than $n^2 B^s$ distinct sets of size $s$, we stop and report failure.
    Conditional on $\calA_n$, this never happens.
    Observe that whenever we start the enumeration for size $s$, we have found at most $n^2 B^{s - 1}$ sets of size $s - 1$.
    Thus even if we report failure at size $s$, we try at most $n^3 B^{s - 1}$ extensions, each taking polynomial time in $n, k$ including the adjacency test and the search in the tree.

    Suppose that the enumeration succeeds.
    For each enumerated set $S$ and every $T \subseteq S$, we compute the first $k$ coefficients of $P_{G[T]}$ directly from its definition.
    For each $\sigma \in [q]^T$, we multiply at most $\binom{\abs T}{2}$ linear factors and discard the terms of degree larger than $k$ after each multiplication.
    Summing over $\sigma$ and dividing by $q^{\abs T}$ gives $a_1(G[T]), \ldots, a_k(G[T])$.
    To compute the logarithmic coefficients, we follow \cite{PR17} and compare the coefficients of $z^{j - 1}$ on both sides of $P_H' = P_H (\log P_H)'$. This gives
    \begin{equation} \label{eq:interpolation-log-recurrence}
        \ell_j(H) = a_j(H) - \frac{1}{j} \sum_{i = 1}^{j - 1} i \ell_i(H) a_{j - i}(H), \qquad 1 \le j \le k.
    \end{equation}
    Taking $H = G[T]$ in \eqref{eq:interpolation-log-recurrence}, we can compute $\omega_j(G[S])$ for every $j \le k$ and hence $\ell_j(G)$ by \eqref{eq:interpolation-mobius-coefficients}.
    For each $S$, the total number of configurations considered is
    \[
        \sum_{T \subseteq S} q^{\abs T} = (q + 1)^{\abs S}.
    \]
    Whenever the enumeration succeeds, it returns at most $n^2 B^s$ sets of each size $s \le k$. Thus the number of arithmetic operations is at most $\operatorname{poly}_{q, B}(n, k) \ab(B(q + 1))^k$.

    Finally, we bound the number of bits used in the computation.
    For $\abs{V(H)} \le k$ and $1 \le j \le k$, the expansion of $P_H$ gives $\abs{a_j(H)} \le (q k^2)^j$.
    By the power series of the logarithm and the number of compositions of $j$ into $r$ positive integers,
    \[
        \abs{\ell_j(H)} \le \sum_{r = 1}^j \frac{1}{r} \binom{j - 1}{r - 1} (q k^2)^j \le (2q k^2)^j.
    \]
    By \Cref{lem:interpolation-connected-support}, we can take $k! q^k$ as a common denominator.
    In particular, in \eqref{eq:interpolation-log-recurrence} the denominator of $i \ell_i(H) a_{j - i}(H)/j$ divides $j \cdot i! q^j$, which divides $j! q^j$.
    Thus the same denominator bound holds for the partial sums.
    Each $\omega_j(G[S])$ is an alternating sum of at most $2^k$ terms and we sum over at most $n^2 \sum_{s = 1}^k B^s$ sets $S$.
    Hence the numerators and denominators in reduced form have
    \[
        O_{q, B}\ab(k \log(k + 1) + \log(n + 1))
    \]
    bits.
    The same bound holds for the integer sums over configurations before dividing by $q^{\abs T}$ since $\abs T \le k$.
    Reducing the fractions after each operation by the Euclidean algorithm only introduces a polynomial factor, which concludes the proof.
\end{proof}

\subsection{Zero-freeness along the segment}
To interpolate from $0$ to $t$, we also need a fixed zero-free neighborhood of the interval $[t, 0]$.
For every $s \in [t, 0)$, we will verify that the assumptions of \Cref{thm:local-zero-freeness} or \Cref{thm:proper-coloring-zero-free} hold at $s$.
We first consider the remaining point $s = 0$.
The following lemma gives a zero-free disk centered at the origin with radius independent of $n$.
\begin{lemma} \label{lem:interpolation-product-point}
    For every fixed $q \ge 2$ and $d > 0$, let $a \defeq 1/(4q(1 + dq))$.
    Then for $G \sim \calG(n, d/n)$, we have
    \[
        \bbP_n\ab(P_G(z) \neq 0 \text{ for every } \abs z \le a/2) \longrightarrow 1.
    \]
\end{lemma}
\begin{proof}
    We first show that the second absolute moment of $P_G(z)$ is uniformly bounded on $\abs z \le a$.
    Here we can work directly with $P_G$ without truncation.

    Recall that $A = q \bfI - J$, where $J = \one \one^\top$ is the $q \times q$ all-ones matrix.
    As in the proof of \Cref{lem:Erdos-Renyi-local-moments}, taking $z' = \overline z$, we set
    \[
        Q_z \defeq z (A \otimes J) + \overline z (J \otimes A) + \abs z^2 (A \otimes A).
    \]
    Let $U_1, \ldots, U_n$ be independent uniform elements of $[q]^2$, representing the colors of the two replicas at each vertex.
    By independence of the edges, we have
    \[
        \E[\bbP_n]{\abs{P_G(z)}^2} = \E{\prod_{i < j} \ab(1 + \frac{d}{n} (Q_z)_{U_i, U_j})}.
    \]
    Write $h = q^2$ and let $\Delta_n \defeq \sum_{i = 1}^n (e_{U_i} - \one/h)$ where $e_u$ is the $u$-th coordinate vector in $\mathbb R^h$.
    Observe that $Q_z \one = 0$ and the eigenvalues of $Q_z$ on $T_\row, T_\col$ and $T_\itr$ are $hz, h\overline z$ and $h\abs z^2$, respectively.
    Thus for every $\abs z \le a < 1$,
    \[
        \Re \ab(\sum_{i, j = 1}^n (Q_z)_{U_i, U_j}) = \Re \ab(\Delta_n^\top Q_z \Delta_n) \le ha \norm{\Delta_n}_2^2.
    \]
    Meanwhile, every entry of $Q_z$ has absolute value at most $M_0 \defeq 2a(q - 1) + a^2(q - 1)^2$.
    Since $\abs{1 + u}^2 = 1 + 2 \Re u + \abs u^2 \le \exp(2 \Re u + \abs u^2)$, we obtain
    \[
    \begin{aligned}
        \abs{\prod_{i < j} \ab(1 + \frac{d}{n} (Q_z)_{U_i, U_j})}
        &\le \exp\ab(\frac{d}{n} \Re \sum_{i < j} (Q_z)_{U_i, U_j} + \frac{d^2}{2n^2} \sum_{i < j} \abs{(Q_z)_{U_i, U_j}}^2) \\
        &\le \exp\ab(\frac{dha}{2n} \norm{\Delta_n}_2^2 + \frac{d M_0}{2} + \frac{d^2 M_0^2}{4}),
    \end{aligned}
    \]
    where the term $d M_0/2$ comes from removing the $n$ diagonal terms.
    Taking expectation gives
    \begin{equation} \label{eq:interpolation-origin-moment}
        \E[\bbP_n]{\abs{P_G(z)}^2} \le \exp\ab(\frac{d M_0}{2} + \frac{d^2 M_0^2}{4}) \E{\exp\ab(\frac{c}{n} \norm{\Delta_n}_2^2)},
    \end{equation}
    where $c \defeq dha/2 < 1/8$.

    To bound the last expectation, we claim that
    \begin{equation} \label{eq:interpolation-Gaussian-Hoeffding}
        \forall 0 \le c < 1, \qquad \E{\exp\ab(\frac{c}{n} \norm{\Delta_n}_2^2)} \le (1 - c)^{-h/2}.
    \end{equation}
    Let $g$ be a standard Gaussian vector in $\mathbb R^h$ independent of the $U_i$'s and write $\overline g = h^{-1} \sum_u g_u$.
    By the moment generating function of the Gaussian distribution and Tonelli's theorem,
    \[
        \E{\exp\ab(\frac{c}{n} \norm{\Delta_n}_2^2)} = \E{\exp\ab(\sqrt{\frac{2c}{n}} \inner{g}{\Delta_n})} = \E[g]{\ab(\E[U]{\exp\ab(\sqrt{\frac{2c}{n}} (g_U - \overline g))})^n}
    \]
    where $U$ is uniform on $[q]^2$.
    Conditioned on $g$, the random variable $g_U - \overline g$ has mean zero and takes values in an interval of length at most $\sqrt{2} \norm g_2$.
    Recall that for a centered random variable $Y$ taking values in an interval of length $b$, we have $\log \E{\e^{rY}} \le r^2 b^2/8$.
    Indeed, the second derivative of $\log \E{\e^{r Y}}$ is the variance of $Y$ under the law with density $\e^{rY}/\E{\e^{rY}}$, which is at most $b^2/4$.
    Integrating twice from zero gives the inequality.
    Taking $r = \sqrt{2c/n}$, we thus obtain
    \[
        \E[g]{\ab(\E[U]{\exp\ab(\sqrt{\frac{2c}{n}} (g_U - \overline g))})^n} \le \E[g]{\exp\ab(\frac{c}{2} \norm g_2^2)} = (1 - c)^{-h/2}.
    \]
    This proves \eqref{eq:interpolation-Gaussian-Hoeffding}.
    Together with \eqref{eq:interpolation-origin-moment} and \Cref{cor:prelim-holomorphic-tightness}, this gives tightness of the laws of $P_G$ in $\Hol(D(0, a))$.

    Now we identify the limit by the Taylor coefficients at zero.
    Recall that under $\bbP_\cyc$, $\set{C_\iota}_{\iota \ge 3}$ are independent Poisson variables with means $\mu_\iota = d^\iota/(2\iota)$.
    Define
    \[
        W_0(z) \defeq \exp\ab(\sum_{\iota \ge 3} C_\iota \log(1 + (q - 1) z^\iota)),
    \]
    where each logarithm takes value zero at the origin.
    Observe that $da < 1$ and $\kappa \defeq (q - 1) a^3 < 1$.
    Thus by the power series of the logarithm,
    \[
        \E[\bbP_\cyc]{\sum_{\iota \ge 3} C_\iota \sup_{\abs z \le a} \abs{\log(1 + (q - 1) z^\iota)}} \le \frac{q - 1}{1 - \kappa} \sum_{\iota \ge 3} \frac{(da)^\iota}{2\iota} < \infty.
    \]
    Hence the series converges absolutely and uniformly on $\abs z \le a$ almost surely.
    Thus by \Cref{thm:prelim-holomorphic-limits}, $W_0$ is almost surely holomorphic and nowhere zero on $D(0, a)$.

    Fix an integer $k \ge 3$.
    We first show that with probability $1 - O_{d, k}(n^{-1})$, every subgraph of $G$ with minimum degree at least two and at most $2k$ edges is a disjoint union of cycles.
    To see this, such a subgraph with $v$ vertices and $e$ edges satisfies $v \le e$ with equality if and only if every degree is two.
    For each of the finitely many isomorphism types with $v < e \le 2k$, the expected number of embeddings is at most $n^v (d/n)^e = O_{d, k}(n^{-1})$.
    The claim follows by a union bound.
    On this event, by \Cref{lem:interpolation-connected-support}, every nonempty $F$ with $\abs F \le k$ and $b(F) \neq 0$ is a disjoint union of cycles.
    In addition, any two distinct cycles of lengths at most $k$ are vertex-disjoint.
    Otherwise their union has at most $2k$ edges, minimum degree at least two and a vertex of degree at least three.
    For a cycle of length $\iota$, summing over the colors in cyclic order gives
    \[
        b(F) = q^{-\iota} \tr(A^\iota) = q - 1
    \]
    where the last equality follows since $A/q = \bfI - J/q$ is a projection of rank $q - 1$.
    Since $b(F)$ is multiplicative over vertex-disjoint components, we obtain
    \[
        P_G(z) \equiv \prod_{\iota = 3}^k \ab(1 + (q - 1) z^\iota)^{X_\iota(G)} \pmod{z^{k + 1}}.
    \]
    The same identity holds for $W_0$ with $X_\iota(G)$ replaced by $C_\iota$ since every factor with $\iota > k$ is equal to $1$ modulo $z^{k + 1}$.
    By the convergence of the cycle counts under $\bbP_n$ in \Cref{lem:SSC-cycle-laws}, the first $k$ Taylor coefficients of $P_G$ converge jointly in distribution to those of $W_0$.

    Lastly by \Cref{thm:prelim-cauchy}, each Taylor coefficient at zero is continuous with respect to locally uniform convergence.
    Let $V$ be any subsequential limit in distribution of $P_G$.
    Then for every fixed $k$, the Taylor polynomials of $V$ and $W_0$ up to degree $k$ have the same law.
    Since these polynomials converge locally uniformly on $D(0, a)$, the same argument as in the proof of \Cref{lem:holomorphic-cycle-convergence} gives $\Law(V) = \Law(W_0)$.
    Together with tightness, we conclude that $P_G \dlimit W_0$ in $\Hol(D(0, a))$.
    Applying \Cref{lem:prelim-minimum-modulus} on $\overline{D(0, a/2)}$ completes the proof.
\end{proof}

We next combine the local zero-freeness at the real points of $[t, 0]$.
\begin{lemma} \label{lem:interpolation-zero-free-tube}
    Under the assumptions of \Cref{thm:counting-condensation} with $w < 1$, there is a rational constant $\rho > 0$ such that the graph event
    \begin{equation} \label{eq:interpolation-tube-event}
        \calZ_n \defeq \set{P_G(z) \neq 0 \text{ for every } z \text{ with } \dist(z, [t, 0]) \le \rho}
    \end{equation}
    satisfies $\bbP_n(\calZ_n) \to 1$.
\end{lemma}
\begin{proof}
    For every $s \in (t, 0)$, let $w_s = (1 + (q - 1)s)/(1 - s)$.
    We first show that $d_\cond(q, w_s) \ge d_\cond(q, w)$.
    When $w = 0$, this is exactly the first assertion of \Cref{lem:coloring-threshold-margin}.
    We verify that the argument for \eqref{eq:coloring-Bethe-softening} applies to general $t$ as well.

    Write $s = \theta t$ with $\theta \in (0, 1)$.
    For $\pi \in \scrP_{\vecu}$, let $\pi_\theta$ be the law of $\vecu + \theta(\mu - \vecu)$ where $\mu \sim \pi$.
    Observe that $\pi_\theta \in \scrP_{\vecu}$ and the vertex factors at $(s, \pi)$ and $(t, \pi_\theta)$ agree since
    \[
        1 + qs \ab(\mu(a) - 1/q) = 1 + qt \cdot \theta \ab(\mu(a) - 1/q).
    \]
    For two independent $\mu_1, \mu_2 \sim \pi$, set
    \[
        X \defeq qt \inner{\mu_1 - \vecu}{\mu_2 - \vecu}, \qquad g(b) \defeq \E{\Lambda(1 + bX)}, \quad b \in [0, 1].
    \]
    Since $\inner{\mu_1}{\mu_2} \le 1$ and $-1/(q - 1) \le t < 0$, we have $1 + X \ge 1 + (q - 1)t \ge 0$.
    Moreover, $\E{X} = 0$ by independence and $\E{\mu_i} = \vecu$.
    Thus $g$ is convex and $g(b) \ge g(0) = 0$ by Jensen's inequality.
    In particular, $g(\theta^2) \le \theta g(\theta) + (1 - \theta) g(0) \le g(\theta)$.
    Comparing the edge terms in the two Bethe functionals gives, for every $r \ge 0$,
    \[
        \calB_{r, s}(\pi) - \calB_{r, t}(\pi_\theta) = -\frac{r}{2} \ab(g(\theta) - g(\theta^2)) \le 0.
    \]
    For every $0 < r < d_\cond(q, w)$, we have $\calB_{r, t}(\pi_\theta) \le 0$.
    Taking the supremum over $\pi$ and recalling the definition of $d_\cond$ gives the desired comparison.

    Now fix $s \in [t, 0]$.
    We claim that there is a constant $r_s > 0$ such that
    \[
        \bbP_n\ab(P_G(z) \ne 0 \text{ for every } \abs{z - s} \le r_s) \longrightarrow 1.
    \]
    Indeed, for $t < s < 0$, we have $d < d_\cond(q, w_s)$ and thus the claim follows from \Cref{thm:local-zero-freeness}.
    At $s = t$, we apply \Cref{thm:local-zero-freeness} when $w > 0$ and \Cref{thm:proper-coloring-zero-free} when $w = 0$.
    At $s = 0$, the claim follows from \Cref{lem:interpolation-product-point}.

    Observe that the radius $r_s$ may depend on $s$.
    By compactness, we can take $s_1, \ldots, s_J \in [t, 0]$ and a rational $\rho > 0$ such that
    \[
        [t, 0] \subseteq \bigcup_{j = 1}^J D(s_j, r_{s_j}/2), \qquad 0 < \rho < \frac14 \min_{1 \le j \le J} r_{s_j}.
    \]
    For every $z$ with $\dist(z, [t, 0]) \le \rho$, take $x \in [t, 0]$ with $\abs{z - x} \le \rho$.
    Then for some $j \in [J]$,
    \[
        \abs{z - s_j} \le \abs{z - x} + \abs{x - s_j} < \rho + r_{s_j}/2 < r_{s_j}.
    \]
    Thus a union bound over these $J$ disks gives $\bbP_n(\calZ_n) \to 1$.
\end{proof}

\subsection{A change of variable and polynomial interpolation}

By \Cref{lem:interpolation-zero-free-tube}, with high probability $P_G$ has no zero within distance $\rho$ of $[t, 0]$.
However, a disk centered at zero and containing $t$ may extend outside this neighborhood.
To overcome this, we construct a polynomial $\psi$ with $\psi(0) = 0$ and $\psi(1) = t$ such that $P_G(\psi(z))$ is zero-free on a disk centered at zero of radius larger than one.
Then we can approximate $\log P_G(t)$ by evaluating a Taylor polynomial at $1$.

\begin{lemma}[A polynomial change of variable] \label{lem:interpolation-polynomial-map}
    Given rational numbers $t < 0$ and $\rho > 0$, we can construct a rational $R > 1$ and a polynomial $\psi \in \mathbb Q[z]$ of degree $M$ by finitely many rational operations and comparisons such that
    \[
        \psi(0) = 0, \quad \psi(1) = t, \quad \psi([0, 1]) = [t, 0], \quad
        \sup_{\abs z \le R} \dist(\psi(z), [t, 0]) \le \rho/2.
    \]
\end{lemma}
\begin{proof}
    We first construct a holomorphic function with the desired image and then truncate its power series.
    Take an integer $L \ge \max \set{1, 16 \abs t/\rho}$ and let
    \[
        \alpha \defeq 1 - 2^{-L}, \qquad R \defeq \frac{1 + \alpha}{2\alpha} > 1, \qquad
        H(z) \defeq -\log(1 - \alpha z) = \sum_{j \ge 1} \frac{\alpha^j z^j}{j}.
    \]
    Observe that $\alpha R < 1$ and hence $\Re(1 - \alpha z) > 0$ for every $\abs z \le R$.
    Here we take the branch of the logarithm specified in \Cref{sec:preparation}.
    Since $H(1) = L \log 2$ and
    \[
        2^{-L - 1} = 1 - \alpha R \le \abs{1 - \alpha z} \le 1 + \alpha R < 2,
    \]
    we have
    \[
        -\frac{1}{L} \le \Re \frac{H(z)}{H(1)} \le 1 + \frac{1}{L}, \qquad
        \abs{\Im \frac{H(z)}{H(1)}} \le \frac{\pi}{2L \log 2}.
    \]
    Thus $\dist(H(z)/H(1), [0, 1]) \le 4/L$.
    Meanwhile, all the coefficients of $H$ are nonnegative and hence $\abs{H(z)} \le H(R) = (L + 1) \log 2 \le 2H(1)$.

    Now for every integer $M \ge 1$, set
    \[
        H_M(z) \defeq \sum_{j = 1}^M \frac{\alpha^j z^j}{j}, \qquad
        E_M \defeq \frac{(\alpha R)^{M + 1}}{(M + 1)(1 - \alpha R)}.
    \]
    For every $\abs z \le R$, we have $\abs{H(z) - H_M(z)} \le E_M$ by summing the geometric series.
    Since $H_M(1) \ge \alpha \ge 1/2$, it follows that
    \[
        \abs{\frac{H_M(z)}{H_M(1)} - \frac{H(z)}{H(1)}}
        \le \frac{E_M}{H_M(1)} + \frac{\abs{H(z)} E_M}{H_M(1) H(1)} \le 6 E_M.
    \]
    Choose $M$ sufficiently large such that $24 \abs t E_M \le \rho$ and define
    \[
        \psi(z) \defeq t \frac{H_M(z)}{H_M(1)}.
    \]
    Such an $M$ can be found by rational comparisons since $\alpha R < 1$.
    Observe that $H_M(x)/H_M(1)$ increases from zero to one as $x$ goes from zero to one.
    Thus $\psi(0) = 0$, $\psi(1) = t$ and $\psi([0, 1]) = [t, 0]$.
    Lastly, by our choices of $L$ and $M$, for every $\abs z \le R$,
    \[
        \dist(\psi(z), [t, 0]) \le \abs t \ab(\frac{4}{L} + 6 E_M) \le \frac{\rho}{2},
    \]
    which concludes the proof.
\end{proof}

We next bound the error of truncating the Taylor series of the logarithm.
\begin{lemma}[The logarithmic tail] \label{lem:interpolation-log-tail}
    Let $Q$ be a polynomial of degree at most $D$ with $Q(0) = 1$.
    Suppose that $Q(z) \ne 0$ for every $\abs z \le R$ with $R > 1$.
    Let $f = \log Q$ be the holomorphic logarithm with $f(0) = 0$ and $f_{\le k}$ be its Taylor polynomial at zero up to degree $k$.
    Then
    \begin{equation} \label{eq:interpolation-tail-bound}
        \forall k \ge 0, \qquad \abs{f(1) - f_{\le k}(1)} \le \frac{D}{(k + 1)(R - 1) R^k}.
    \end{equation}
\end{lemma}
\begin{proof}
    If $Q$ is constant, then $Q = 1$ and the assertion is trivial.
    Otherwise, let $r_1, \ldots, r_{\deg Q}$ be the roots of $Q$ counted with multiplicities.
    Take $R < R' < \min_\nu \abs{r_\nu}$.
    By \Cref{thm:prelim-holomorphic-log}, $f$ is well defined on $D(0, R')$.
    Since $Q(0) = 1$, we have
    \[
        Q(z) = \prod_{\nu = 1}^{\deg Q} \ab(1 - \frac{z}{r_\nu}), \qquad
        f(z) = -\sum_{\nu = 1}^{\deg Q} \sum_{j \ge 1} \frac{z^j}{j r_\nu^j},
    \]
    where the second identity follows from \eqref{eq:prelim-log-remainder} and the uniqueness of the logarithm vanishing at zero.
    Thus
    \[
        \abs{f(1) - f_{\le k}(1)} \le \sum_{\nu = 1}^{\deg Q} \sum_{j > k} \frac{1}{j \abs{r_\nu}^j}
        \le \frac{D}{k + 1} \sum_{j > k} R^{-j} = \frac{D}{(k + 1)(R - 1) R^k}.
        \qedhere
    \]
\end{proof}

The above lemma gives an additive approximation to the logarithm.
To obtain a rational multiplicative approximation to the partition function, we also need the following lemma.
\begin{lemma}[Rational approximation to the exponential] \label{lem:interpolation-rational-exponential}
    Given $x \in \mathbb Q$ and a rational $\eps \in (0, 1)$, we can compute a positive rational $T$ such that
    \[
        \abs{\log T - x} \le \eps/4
    \]
    in time polynomial in $1 + \abs x$, $\bit(x)$ and $\bit(\eps)$.
\end{lemma}
\begin{proof}
    Set $\nu = \max \set{1, \ceil{2 \abs x}}$ and $y = x/\nu$.
    Then $\abs y \le 1/2$.
    Take the smallest integer $N \ge 0$ such that $2^N \ge 16\nu/\eps$ and compute
    \[
        S_N \defeq \sum_{j = 0}^N \frac{y^j}{j!}, \qquad T \defeq S_N^\nu.
    \]
    Since $\e^y > 1/2$ and $\abs{S_N - \e^y} \le \sum_{j > N} 2^{-j}/j! \le 2^{-N}$, we have
    \[
        \abs{\frac{S_N}{\e^y} - 1} \le 2^{1 - N} \le \frac{\eps}{8\nu} < \frac12.
    \]
    In particular $S_N > 0$.
    Together with $\abs{\log(1 + u)} \le 2 \abs u$ for $\abs u \le 1/2$, this gives
    \[
        \abs{\log T - x} = \nu \abs{\log \frac{S_N}{\e^y}} \le 2\nu \abs{\frac{S_N}{\e^y} - 1} \le \frac{\eps}{4}.
    \]

    Now we bound the bit complexity.
    Write $y = b/c$ in reduced form with $c > 0$.
    We can take $N! c^N$ as a common denominator for all partial sums of $S_N$.
    Since their absolute values are at most $\e^{1/2}$, both numerators and denominators have $O(N(\bit(y) + \log(N + 1)))$ bits.
    Computing the $\nu$-th power by repeated squaring increases the bit length by a factor of at most $O(\nu)$.
    Lastly, $\nu = O(1 + \abs x)$ and $N = O(1 + \log((1 + \abs x)/\eps))$, which gives the claimed running time.
\end{proof}

\subsection{Proof of the counting result}

We are ready to present the algorithm $\sfA$ in \Cref{thm:counting-condensation}.
Recall that the approximation guarantee holds with high probability over $G \sim \calG(n, d/n)$, while the running time bound should hold for every input graph.
For this reason, besides bounding the number of connected sets in the enumeration, we also need to control the size of the number to which we apply \Cref{lem:interpolation-rational-exponential}.

\begin{proof}[Proof of \Cref{thm:counting-condensation}]
    As mentioned at the beginning of this section, when $w = 1$ or $m = 0$, we output $q^n$ exactly.
    This also covers the case $n = 0$, and when $w = 1$ we can take $\calE_n$ to be the whole graph space.
    In the following assume $w < 1$ and $m \ge 1$.
    Fix an integer $B > 2\e(d + 1)$ and take $\rho$ from \Cref{lem:interpolation-zero-free-tube}.
    Applying \Cref{lem:interpolation-polynomial-map} to $t$ and $\rho$ gives a rational $R > 1$ and a polynomial $\psi \in \mathbb Q[z]$ of degree $M$.
    When $w > 0$, write $w = u/v$ in reduced form with $u, v > 0$ and set $C_0 = q + v + 3$.
    When $w = 0$, set $C_0 = q + 3$.
    All these choices only depend on $q, d, w$.

    Given a graph $G$ and a rational $\eps \in (0, 1)$, the algorithm proceeds as follows.
    \begin{enumerate}[label=(\arabic*)]
        \item Set $D = Mn^2$ and take the smallest integer $k \ge 1$ such that
        \begin{equation} \label{eq:interpolation-cutoff-choice}
            R^k \ge \frac{4D}{(R - 1)\eps}.
        \end{equation}

        \item Apply \Cref{lem:interpolation-coefficient-oracle} to compute $\ell_1(G), \ldots, \ell_k(G)$.
        If the algorithm reports failure, output $0$ and stop.
        Otherwise compute
        \begin{equation} \label{eq:interpolation-composed-jet}
            F_k(z) \defeq \left[\sum_{j = 1}^k \ell_j(G) \psi(z)^j\right]_{\le k}, \qquad x \defeq F_k(1),
        \end{equation}
        where $[\cdot]_{\le k}$ denotes keeping the terms of degree at most $k$.

        \item If $\abs x > C_0(n + m + 1)$, output $0$ and stop.
        Otherwise, by \Cref{lem:interpolation-rational-exponential}, compute a positive rational $T$ with $\abs{\log T - x} \le \eps/4$ and output
        \begin{equation} \label{eq:interpolation-output}
            \widehat Z_G(q, w, \eps) \defeq q^n \xi^m T.
        \end{equation}
    \end{enumerate}

    Observe that the algorithm does not need to check whether $P_G$ is zero-free.

    We first show the correctness of the algorithm.
    Recall the events $\calA_n$ and $\calZ_n$ defined in \eqref{eq:interpolation-enumeration-event} and \eqref{eq:interpolation-tube-event}, respectively.
    By \Cref{lem:interpolation-coefficient-oracle,lem:interpolation-zero-free-tube}, the event
    \[
        \calE_n \defeq \calA_n \cap \calZ_n
    \]
    satisfies $\bbP_n(\calE_n) \to 1$.
    Fix any $G \in \calE_n$ and any rational $\eps \in (0, 1)$.
    If $m = 0$, the output is exact.
    Otherwise, since $G \in \calA_n$, the computation in step~(2) succeeds for every $k$.

    Let $Q(z) \defeq P_G(\psi(z))$.
    Observe that $Q(0) = 1$, $Q(1) = P_G(t)$ and $\deg Q \le Mm \le D$.
    Since $G \in \calZ_n$, by the choice of $\psi$ we have $Q(z) \ne 0$ for every $\abs z \le R$.
    Let $f = \log Q$ be the holomorphic logarithm with $f(0) = 0$.
    For every real $s \in [0, 1]$, $Q(s)$ is real and nonzero.
    Together with $Q(0) = 1$, this gives $Q(s) > 0$ on $[0, 1]$ and hence $f(1) = \log P_G(t)$ is real.

    Recall that $\psi(0) = 0$.
    Thus $z^j$ divides $\psi(z)^j$ and only the first $k$ powers of $\psi$ can contribute to the terms of degree at most $k$.
    Substituting $\psi(z)$ into the formal power series of $\log P_G$ gives
    \[
        f_{\le k}(z) = \left[\sum_{j \ge 1} \ell_j(G) \psi(z)^j\right]_{\le k} = F_k(z).
    \]
    Then by \Cref{lem:interpolation-log-tail} and \eqref{eq:interpolation-cutoff-choice},
    \begin{equation} \label{eq:interpolation-analytic-error}
        \abs{x - \log P_G(t)} = \abs{f_{\le k}(1) - f(1)}
        \le \frac{D}{(k + 1)(R - 1) R^k} \le \frac{\eps}{4}.
    \end{equation}

    Next we verify that the algorithm does not stop early in step~(3).
    When $w > 0$, the weight of every configuration is between $w^m$ and $1$.
    Thus by \Cref{prop:partition-function-reformulation},
    \[
        q^n w^m \le Z_G(q, w) \le q^n, \qquad \ab(\frac{w}{\xi})^m \le P_G(t) \le \xi^{-m}.
    \]
    Since $w \ge 1/v$ and $1/2 \le \xi \le 1$, we have $\abs{\log P_G(t)} \le (v + 1)m$.
    When $w = 0$, observe that $Z_G(q, 0)$ is an integer and $P_G(t) > 0$.
    Thus $1 \le Z_G(q, 0) \le q^n$ and
    \[
        \abs{\log P_G(t)} \le n \log q + m \log(1/\xi) \le qn + m.
    \]
    In both cases, together with \eqref{eq:interpolation-analytic-error}, we obtain $\abs x < C_0(n + m + 1)$.
    Hence the algorithm outputs \eqref{eq:interpolation-output} and
    \[
        \abs{\log \frac{\widehat Z_G(q, w, \eps)}{Z_G(q, w)}}
        = \abs{\log T - \log P_G(t)}
        \le \abs{\log T - x} + \abs{x - \log P_G(t)}
        \le \frac{\eps}{2} \le \eps.
    \]
    Observe that $\calE_n$ is independent of the choice of $\eps$.
    Thus the claimed approximation holds simultaneously for every rational $\eps \in (0, 1)$ on $\calE_n$.

    Lastly, we bound the running time on an arbitrary input graph $G$.
    Write $L_\eps = \bit(\eps)$.
    Since $M$ and $R > 1$ are fixed, by \eqref{eq:interpolation-cutoff-choice} we have
    \[
        k = O_{q, d, w}\ab(1 + \log(n/\eps)).
    \]
    We compute $k$ by successive multiplication by $R$ and rational comparisons.
    Each power of $R$ used in step~(1) has $O_{q, d, w}(k)$ bits, so this step takes polynomial time in $k, \log n$ and $L_\eps$.

    By \Cref{lem:interpolation-coefficient-oracle}, computing the first $k$ logarithmic coefficients takes at most $\operatorname{poly}_{q, B}(n, k) \ab(B(q + 1))^k$ bit operations even if the enumeration reports failure.
    To compute \eqref{eq:interpolation-composed-jet}, we successively multiply by $\psi$ and discard all terms of degree larger than $k$ after each multiplication.
    This takes a polynomial number of rational operations in $k$.
    To bound the bit length, take an integer $b_0 \ge 1$ such that $b_0 \psi \in \mathbb Z[z]$ and let $b_1 \ge 1$ bound the sum of the absolute values of the coefficients of $\psi$.
    Then every coefficient of $\psi^j$ has denominator dividing $b_0^j$ and absolute value at most $b_1^j$.
    Together with the bounds in the proof of \Cref{lem:interpolation-coefficient-oracle}, we can take $k! q^k b_0^k$ as a common denominator in \eqref{eq:interpolation-composed-jet}.
    In particular, all the coefficients, the partial sums and $x$ have
    \[
        O_{q, B, \psi}\ab(k \log(k + 1) + \log(n + 1))
    \]
    bits in reduced form.

    Observe that the running time in \Cref{lem:interpolation-rational-exponential} depends on $\abs x$ as well as $\bit(x)$.
    Whenever we compute $T$ in step~(3), we have $\abs x \le C_0(n + m + 1) = O_{q, w}(n^2)$ by the test in this step.
    Thus $\nu = O_{q, w}(n^2)$ and $N = O_{q, w}(1 + \log(n/\eps))$ in the proof of \Cref{lem:interpolation-rational-exponential}.
    Hence both the computation of $T$ and the length of its rational representation are polynomially bounded in $n, k$ and $L_\eps$.
    Since $q$ and $\xi$ are fixed, computing $q^n \xi^m T$ exactly also takes polynomial time.
    Therefore on every graph the total number of bit operations is at most
    \[
        \operatorname{poly}_{q, d, w}(n, k, L_\eps) \ab(B(q + 1))^k
        \le \ab(\frac{n + \bit(\eps)}{\eps})^C
    \]
    for some constant $C = C(q, d, w)$, which concludes the proof.
\end{proof}
\section{Applications: Ising Antiferromagnets and the Viana--Bray Model} \label{sec:applications}

In this section, we apply the polynomial interpolation method in \Cref{sec:polynomial-interpolation} to two spin systems on $\calG(n, d/n)$.
Recall that when $q = 2$, the Potts antiferromagnet is exactly the Ising antiferromagnet.
If we further assign an independent uniform sign to each edge, we obtain the simple graph version of the Viana--Bray model \cite{VB85,GT04}.
For both models, we can bound the second absolute moment of the full polynomial directly and identify the limiting law of the polynomial from the short cycles of $G$.
The resulting zero-freeness allows us to approximate the partition function simultaneously for all rational parameters in a prescribed interval and all rational accuracies on a single event of probability tending to one.

\subsection{The two models and the main result}
Let $G = (V, E)$ be a simple graph with $n = \abs V$ and $m = \abs E$.
We identify the two colors with the two spins $-1$ and $1$.
Observe that for every $a, b \in \set{-1, 1}$, we have $2 \id{a = b} - 1 = ab$.
Thus $K_z(a, b) = 1 + zab$ when $q = 2$.
More generally, given $J = (J_{uv})_{\set{u, v} \in E} \in \set{-1, 1}^E$, define
\begin{equation} \label{eq:applications-signed-polynomial}
    \calI_{G, J}(z) \defeq 2^{-n} \sum_{\sigma \in \set{-1, 1}^V} \prod_{\set{u, v} \in E} (1 + z J_{uv} \sigma_u \sigma_v).
\end{equation}

When $J \equiv 1$, we have $\calI_{G, 1}(z) = P_G(z)$.
By \Cref{prop:partition-function-reformulation}, the partition function of the Ising antiferromagnet satisfies
\begin{equation} \label{eq:applications-Ising-normalization}
    Z_G(2, w) = 2^n \ab(\frac{1 + w}{2})^m \calI_{G, 1}\ab(\frac{w - 1}{w + 1}), \qquad w \ne -1.
\end{equation}
To see the relation with the usual definition of the Ising model, observe that $\sum_{\set{u, v} \in E} \sigma_u \sigma_v = 2H_G(\sigma) - m$.
Hence for every $\beta \ge 0$,
\[
    \sum_{\sigma \in \set{-1, 1}^V} \exp\ab(-\beta \sum_{\set{u, v} \in E} \sigma_u \sigma_v) = \e^{\beta m} Z_G(2, \e^{-2\beta}).
\]

For the Viana--Bray model, conditional on $G$, we sample $J_{uv}$ independently and uniformly from $\set{-1, 1}$ for every $\set{u, v} \in E$.
Since $\e^{\beta a} = \cosh \beta (1 + a \tanh \beta)$ for $a \in \set{-1, 1}$ and $\cosh \beta \ne 0$, we have
\begin{equation} \label{eq:applications-VB-normalization}
\begin{aligned}
    Z_{G, J}^{\mathrm{VB}}(\beta)
    &\defeq \sum_{\sigma \in \set{-1, 1}^V} \exp\ab(\beta \sum_{\set{u, v} \in E} J_{uv} \sigma_u \sigma_v) \\
    &= 2^n (\cosh \beta)^m \calI_{G, J}(\tanh \beta), \qquad \cosh \beta \ne 0.
\end{aligned}
\end{equation}

We formally state the zero-freeness and approximate counting results for the two models as follows.
\begin{theorem} \label{thm:applications-Ising-VB}
    Fix $d > 0$ and let $G \sim \calG(n, d/n)$.
    \begin{enumerate}[label=\textup{(\roman*)}]
        \item Fix $w_* \in (0, 1)$ and set $s \defeq (1 - w_*)/(1 + w_*)$.
        Suppose that $ds^2 < 1$.
        There is a constant $\rho > 0$ such that
        \[
            \Pr[G]{Z_G(2, w) \ne 0 \text{ for every } w \in \mathbb C \text{ with } \dist(w, [w_*, 1]) \le \rho} \longrightarrow 1.
        \]
        Moreover, there is a deterministic algorithm with running time at most
        \[
            \ab(\frac{n + \bit(w) + \bit(\eps)}{\eps})^{C(d, w_*)}
        \]
        bit operations on every input graph $G$, rational $w \in [w_*, 1]$ and rational $\eps \in (0, 1)$.
        With probability tending to one over $G$, simultaneously for every such $w$ and $\eps$, the algorithm outputs a rational $\widehat Z$ satisfying
        \[
            \e^{-\eps} Z_G(2, w) \le \widehat Z \le \e^\eps Z_G(2, w).
        \]

        \item Conditional on $G$, assign independent uniform signs $J$ to the edges of $G$.
        Fix $\beta_* > 0$ with $d \tanh^2 \beta_* < 1$.
        There are constants $r > \tanh \beta_*$ and $\rho > 0$ such that with probability tending to one over $(G, J)$,
        \[
        \begin{aligned}
            \calI_{G, J}(z) &\ne 0 &&\text{for every } z \in \mathbb C \text{ with } \abs z \le r, \\
            Z_{G, J}^{\mathrm{VB}}(\beta) &\ne 0 &&\text{for every } \beta \in \mathbb C \text{ with } \dist(\beta, [-\beta_*, \beta_*]) \le \rho.
        \end{aligned}
        \]
        Moreover, there is a deterministic algorithm with running time at most
        \[
            \ab(\frac{n + \bit(\beta) + \bit(\eps)}{\eps})^{C(d, \beta_*)}
        \]
        bit operations on every signed input graph $(G, J)$, rational $\beta \in [-\beta_*, \beta_*]$ and rational $\eps \in (0, 1)$.
        With probability tending to one over $(G, J)$, simultaneously for every such $\beta$ and $\eps$, the algorithm outputs a rational $\widehat Z$ satisfying
        \[
            \e^{-\eps} Z_{G, J}^{\mathrm{VB}}(\beta) \le \widehat Z \le \e^\eps Z_{G, J}^{\mathrm{VB}}(\beta).
        \]
    \end{enumerate}
    Both running time bounds are for $n \ge 1$ and the empty graph is handled exactly.
\end{theorem}

Observe that when $d \le 1$, the two assumptions hold for every fixed $w_* \in (0, 1)$ and every fixed finite $\beta_* > 0$, respectively.
When $d > 1$, the assumption in part~\textup{(i)} is equivalent to $w_* > (\sqrt d - 1)/(\sqrt d + 1)$.
We remark here that \Cref{thm:applications-Ising-VB} requires the strict inequalities above, $w_* > 0$ and $\beta_* < \infty$.
In part~\textup{(ii)}, once the signed graph $(G, J)$ is given, the algorithm is deterministic.

\subsection{Second moments of the two polynomials}
We first bound the second absolute moments of $\calI_{G, 1}(z)$ and $\calI_{G, J}(z)$.
Recall that in the proof of \Cref{lem:interpolation-product-point} we introduced an independent Gaussian vector to bound the exponential moment of a quadratic form.
For the two-state models, we only need the following estimate.

\begin{lemma} \label{lem:applications-Rademacher}
    Let $S$ be the sum of $n$ independent uniform signs.
    Then
    \[
        \forall 0 \le \lambda < 1, \qquad \E{\exp\ab(\frac{\lambda S^2}{2n})} \le (1 - \lambda)^{-1/2}.
    \]
\end{lemma}
\begin{proof}
    Let $g$ be a standard Gaussian random variable independent of $S$.
    Conditioning first on $S$ and then on $g$, by Tonelli's theorem we have
    \[
        \E{\exp\ab(\frac{\lambda S^2}{2n})}
        = \E{\exp\ab(\sqrt{\frac{\lambda}{n}} g S)}
        = \E[g]{\ab(\cosh\ab(\sqrt{\frac{\lambda}{n}} g))^n}.
    \]
    Observe that $(\log \cosh x)' = \tanh x \le x$ for $x \ge 0$.
    Integrating from zero to $x$ and using symmetry gives $\cosh x \le \e^{x^2/2}$ for every real $x$.
    Thus the last expectation is at most $\E[g]{\e^{\lambda g^2/2}} = (1 - \lambda)^{-1/2}$.
\end{proof}

We are ready to give the second moment bounds.
\begin{lemma} \label{lem:applications-second-moments}
    Write $x_+ = \max \set{x, 0}$ and let $\lambda(z) \defeq d \ab(\abs z^2 + 2(\Re z)_+)$.
    For every fixed $T > 0$, there is a constant $C = C(d, T)$ such that
    \begin{equation} \label{eq:applications-Ising-second-moment}
        \E[G]{\abs{\calI_{G, 1}(z)}^2} \le \frac{C}{\sqrt{1 - \lambda(z)}}
        \qquad \text{for every } \abs z \le T \text{ with } \lambda(z) < 1.
    \end{equation}
    Moreover, for the Viana--Bray model,
    \begin{equation} \label{eq:applications-VB-second-moment}
        \E[G, J]{\abs{\calI_{G, J}(z)}^2} \le \frac{1}{\sqrt{1 - d \abs z^2}}
        \qquad \text{for every } z \text{ with } d \abs z^2 < 1.
    \end{equation}
    Both inequalities hold for every $n \ge d$.
\end{lemma}
\begin{proof}
    Let $\sigma$ and $\tau$ be two independent uniform configurations in $\set{-1, 1}^V$ and set $\eta_v = \sigma_v \tau_v$ for every $v \in V$.
    For each configuration $\xi$, write $S_\xi = \sum_{v \in V} \xi_v$.
    Observe that $S_\sigma, S_\tau$ and $S_\eta$ each have the same distribution as $S$ in \Cref{lem:applications-Rademacher}.

    We first consider the Ising antiferromagnet.
    For each pair $u < v$, let
    \[
        Q_{uv} \defeq z \sigma_u \sigma_v + \overline z \tau_u \tau_v + \abs z^2 \eta_u \eta_v.
    \]
    Since $(1 + z \sigma_u \sigma_v)(1 + \overline z \tau_u \tau_v) = 1 + Q_{uv}$, taking expectation over the edges of $G$ gives
    \[
        \E[G]{\abs{\calI_{G, 1}(z)}^2}
        = \E[\sigma, \tau]{\prod_{u < v} \ab(1 + \frac{d}{n} Q_{uv})}.
    \]
    Recall that $\sum_{u < v} \xi_u \xi_v = (S_\xi^2 - n)/2$.
    Thus
    \[
        \frac{d}{n} \Re \sum_{u < v} Q_{uv}
        = \frac{d}{2n} \ab((\Re z)(S_\sigma^2 + S_\tau^2 - 2n) + \abs z^2 (S_\eta^2 - n)).
    \]
    Meanwhile, $\abs{Q_{uv}} \le 2T + T^2$ whenever $\abs z \le T$.
    Using $\abs{1 + u} \le \exp(\Re u + \abs u^2/2)$ as in the proof of \Cref{lem:interpolation-product-point}, we obtain
    \[
        \E[G]{\abs{\calI_{G, 1}(z)}^2}
        \le C \E[\sigma, \tau]{\exp\ab(\frac{a S_\sigma^2 + a S_\tau^2 + b S_\eta^2}{2n})},
    \]
    where $a = d(\Re z)_+$, $b = d \abs z^2$ and we can take $C = \exp(dT + d^2 (2T + T^2)^2/4)$.

    Note that $S_\sigma, S_\tau$ and $S_\eta$ need not be jointly independent.
    For $z \ne 0$, set $\lambda = 2a + b = \lambda(z)$ and let $(\theta_1, \theta_2, \theta_3) = (a, a, b)/\lambda$ and $(\xi_1, \xi_2, \xi_3) = (\sigma, \tau, \eta)$.
    By H\"older's inequality and \Cref{lem:applications-Rademacher}, for $\lambda < 1$ we have
    \[
        \E[\sigma, \tau]{\exp\ab(\frac{a S_\sigma^2 + a S_\tau^2 + b S_\eta^2}{2n})}
        \le \prod_{i = 1}^3 \ab(\E{\exp\ab(\frac{\lambda S_{\xi_i}^2}{2n})})^{\theta_i}
        \le \frac{1}{\sqrt{1 - \lambda}},
    \]
    where we omit the factors with $\theta_i = 0$.
    This proves \eqref{eq:applications-Ising-second-moment} since $\calI_{G, 1}(0) = 1$.

    Now we consider the Viana--Bray model.
    Conditional on $G, \sigma$ and $\tau$, for every $\set{u, v} \in E$ we have
    \[
        \E[J_{uv}]{(1 + z J_{uv} \sigma_u \sigma_v)(1 + \overline z J_{uv} \tau_u \tau_v)}
        = 1 + \abs z^2 \eta_u \eta_v.
    \]
    Thus after taking expectation over $G$, only the sum $S_\eta$ is needed in the estimate.
    Since $d \abs z^2 < 1$, all the factors in the following product are positive.
    By $1 + x \le \e^x$ and \Cref{lem:applications-Rademacher},
    \[
    \begin{aligned}
        \E[G, J]{\abs{\calI_{G, J}(z)}^2}
        &= \E[\eta]{\prod_{u < v} \ab(1 + \frac{d}{n} \abs z^2 \eta_u \eta_v)} \\
        &\le \e^{-d \abs z^2/2} \E[\eta]{\exp\ab(\frac{d \abs z^2 S_\eta^2}{2n})}
        \le \frac{1}{\sqrt{1 - d \abs z^2}}.
    \end{aligned}
    \]
    This concludes the proof of \eqref{eq:applications-VB-second-moment}.
\end{proof}

\subsection{Cycle limits and zero-freeness}
Recall that in the proof of \Cref{lem:interpolation-product-point}, we identified the limiting random holomorphic function by its Taylor coefficients at zero.
Here the domain given by \eqref{eq:applications-Ising-second-moment} need not be a disk centered at zero.
We first explain why the same argument still works on a general domain.

\begin{lemma} \label{lem:applications-analytic-transfer}
    Let $U$ be a domain containing zero and let $F_n$ and $W$ be random holomorphic functions on $U$.
    Suppose that $W$ is almost surely nowhere zero on $U$ and
    \[
        \forall K \Subset U, \qquad \sup_n \sup_{z \in K} \E{\abs{F_n(z)}^2} < \infty.
    \]
    For $f \in \Hol(U)$, write $c_j(f) = f^{(j)}(0)/j!$.
    If for every fixed integer $k \ge 0$,
    \[
        \ab(c_j(F_n))_{j = 0}^k \dlimit \ab(c_j(W))_{j = 0}^k,
    \]
    then $F_n \dlimit W$ in $\Hol(U)$.
    In particular, for every $K \Subset U$,
    \[
        \Pr{F_n(z) \ne 0 \text{ for every } z \in K} \longrightarrow 1.
    \]
\end{lemma}
\begin{proof}
    By \Cref{cor:prelim-holomorphic-tightness}, the laws of $F_n$ are tight in $\Hol(U)$.
    Since $\Hol(U)$ is Polish, by Prokhorov's theorem \cite[Theorem 5.1]{Billingsley99}, every subsequence has a further subsequence converging in distribution to some random $V \in \Hol(U)$.
    Since $c_j$ is continuous on $\Hol(U)$ by \Cref{thm:prelim-holomorphic-limits}, we have
    \[
        \ab(c_j(V))_{j = 0}^k \stackrel{\mathrm d}{=} \ab(c_j(W))_{j = 0}^k
    \]
    for every $k \ge 0$.
    Thus the laws of the two infinite sequences agree on all cylinder sets and hence coincide.

    Observe that the Taylor series of $f$ at zero may fail to converge at some $z \in U$.
    To recover $f(z)$, take a polygonal path in $U$ from zero to $z$.
    By compactness of the path, we can choose $r > 0$ and finitely many points $0 = z_0, z_1, \ldots, z_L = z$ along the path such that
    \[
        \overline{D(z_i, r)} \subseteq U, \qquad \abs{z_{i + 1} - z_i} < r, \qquad 0 \le i < L.
    \]
    Write $c_{i, j}(f) = f^{(j)}(z_i)/j!$.
    By \Cref{thm:prelim-cauchy}, expanding $f$ at $z_i$ gives
    \[
        c_{i + 1, j}(f) = \sum_{\ell \ge j} \binom{\ell}{j} c_{i, \ell}(f) (z_{i + 1} - z_i)^{\ell - j}.
    \]
    Starting with $c_{0, j}(f) = c_j(f)$, we see that $f(z) = c_{L, 0}(f)$ is a measurable function of $(c_j(f))_{j \ge 0}$.
    Consequently $V$ and $W$ have the same joint distribution at every finite list of points in $U$.

    For completeness, take a compact exhaustion $(K_i)_{i \ge 1}$ of $U$ and a countable dense subset $D_i$ of each $K_i$.
    Since $\sup_{z \in K_i} \abs{f(z) - g(z)} = \sup_{z \in D_i} \abs{f(z) - g(z)}$ and $\Hol(U)$ is separable, the evaluations on $\bigcup_i D_i$ generate its Borel $\sigma$-field.
    Thus $\Law(V) = \Law(W)$.
    Together with tightness, this gives $F_n \dlimit W$ in $\Hol(U)$.
    The last assertion follows from \Cref{lem:prelim-minimum-modulus}.
\end{proof}

Now we compute the Taylor coefficients of $\calI_{G, J}$ up to any fixed degree $k$.
For every $F \subseteq E$, let $J(F) \defeq \prod_{e \in F} J_e$ and let $\deg_F(v)$ denote the degree of $v$ in $(V, F)$.
Expanding the product in \eqref{eq:applications-signed-polynomial}, we have
\begin{equation} \label{eq:applications-even-subgraphs}
\begin{aligned}
    \calI_{G, J}(z)
    &= \sum_{F \subseteq E} J(F) z^{\abs F} \prod_{v \in V} \ab(\frac12 \sum_{\sigma_v \in \set{-1, 1}} \sigma_v^{\deg_F(v)}) \\
    &= \sum_{\substack{F \subseteq E \\ \deg_F(v) \text{ is even for every } v \in V}} J(F) z^{\abs F}.
\end{aligned}
\end{equation}
In particular, every vertex incident to a nonempty contributing edge set has degree at least two in this edge set.

Fix $k \ge 3$.
Recall from the proof of \Cref{lem:interpolation-product-point} that with probability $1 - O_{d, k}(n^{-1})$, every subgraph of minimum degree at least two with at most $2k$ edges is a disjoint union of cycles.
On this event, all cycles of length at most $k$ are vertex-disjoint and each nonempty $F$ contributing to \eqref{eq:applications-even-subgraphs} with $\abs F \le k$ is a union of such cycles.
Identifying a cycle $C$ with its edge set, we obtain
\begin{equation} \label{eq:applications-fixed-jets}
    \calI_{G, J}(z) \equiv \prod_{\substack{C \text{ is a cycle of } G \\ 3 \le \abs C \le k}} \ab(1 + J(C) z^{\abs C}) \pmod{z^{k + 1}}.
\end{equation}
Here the product starts from length three since $G$ is a simple graph.
Observe that the above event only depends on $G$, so \eqref{eq:applications-fixed-jets} holds simultaneously for every choice of $J$ on this event.

\begin{proof}[Proof of the zero-freeness assertions of \Cref{thm:applications-Ising-VB}]
    We first consider the Ising antiferromagnet.
    Recall the definition of $\lambda(z)$ in \Cref{lem:applications-second-moments} and set
    \[
        U_{\mathrm{AF}} \defeq \set{z \in \mathbb C \mid \abs z < 1,\ \lambda(z) < 1}.
    \]
    Observe that $U_{\mathrm{AF}}$ is convex and contains $[-s, 0]$ since $\lambda(x) = dx^2$ for every $x \le 0$.
    By \eqref{eq:applications-Ising-second-moment}, the second absolute moment of $\calI_{G, 1}$ is uniformly bounded on every $K \Subset U_{\mathrm{AF}}$.

    As in \Cref{sec:zero-freeness}, let $C_\iota$, $\iota \ge 3$, be independent Poisson variables with means $\mu_\iota = d^\iota/(2\iota)$.
    Taking $q = 2$ in \eqref{eq:analytic-cycle-limit}, we define
    \begin{equation} \label{eq:applications-Ising-cycle-limit}
        W_{\mathrm{AF}}(z) \defeq \exp\ab(A_d(z) + \sum_{\iota \ge 3} (C_\iota - \mu_\iota) z^\iota
        + \sum_{\iota \ge 3} C_\iota \ab(\log(1 + z^\iota) - z^\iota)).
    \end{equation}
    We verify that $W_{\mathrm{AF}}$ is well defined on the whole domain $U_{\mathrm{AF}}$.
    Indeed, $\lambda(z) < 1$ implies $\Re(1 - dz) > 1/2$ and hence $A_d(z)$ in \eqref{eq:local-moment-parameters} is holomorphic on $U_{\mathrm{AF}}$.
    For every nonempty $K \Subset U_{\mathrm{AF}}$, choose $R$ such that $\sup_{z \in K} \abs z < R < \min \set{1, d^{-1/2}}$.
    As in \eqref{eq:cycle-series-absolute-bounds}, the expected sums of the supremum norms of the terms on $K$ are bounded, respectively, by
    \[
        \sum_{\iota \ge 3} \sqrt{\mu_\iota} R^\iota, \qquad
        \frac{1}{2(1 - R^3)} \sum_{\iota \ge 3} \mu_\iota R^{2\iota},
    \]
    which are both finite since $dR^2 < 1$.
    Applying Tonelli's theorem on a countable compact exhaustion of $U_{\mathrm{AF}}$, we obtain almost sure absolute and locally uniform convergence of both series.
    Thus by \Cref{thm:prelim-holomorphic-limits}, $W_{\mathrm{AF}}$ is almost surely holomorphic and nowhere zero on $U_{\mathrm{AF}}$.

    To identify the Taylor coefficients at zero, observe that for $\abs{dz} < 1$,
    \[
        A_d(z) = -\frac12 \log(1 - dz) - \frac{dz}{2} - \frac{d^2 z^2}{4}
        = \sum_{\iota \ge 3} \mu_\iota z^\iota.
    \]
    Thus near zero the deterministic terms $\mu_\iota z^\iota$ cancel those in the first random series of \eqref{eq:applications-Ising-cycle-limit}.
    In particular, for every fixed $k \ge 3$,
    \[
        W_{\mathrm{AF}}(z) \equiv \prod_{\iota = 3}^k (1 + z^\iota)^{C_\iota} \pmod{z^{k + 1}}.
    \]
    Here we only need the power series of $A_d$ in a neighborhood of zero.
    When $J \equiv 1$, the right side of \eqref{eq:applications-fixed-jets} is exactly the above product with $C_\iota$ replaced by $X_\iota(G)$.
    By the convergence of $X_3, \ldots, X_k$ under $\bbP_n$ in \Cref{lem:SSC-cycle-laws}, the Taylor coefficients of $\calI_{G, 1}$ up to degree $k$ converge jointly in distribution to those of $W_{\mathrm{AF}}$.
    Then \Cref{lem:applications-analytic-transfer} gives
    \[
        \calI_{G, 1} \dlimit W_{\mathrm{AF}} \qquad \text{in } \Hol(U_{\mathrm{AF}}).
    \]

    Recall that $w \mapsto (w - 1)/(w + 1)$ maps $[w_*, 1]$ onto $[-s, 0] \subseteq U_{\mathrm{AF}}$.
    By continuity and compactness, we can take $\rho > 0$ such that the closed $\rho$-neighborhood of $[w_*, 1]$ avoids $-1$ and its image is a compact subset of $U_{\mathrm{AF}}$.
    Applying \Cref{lem:applications-analytic-transfer} to this compact set and using \eqref{eq:applications-Ising-normalization} gives the zero-freeness in part~\textup{(i)}.

    Next we consider the Viana--Bray model.
    Set $r_d = \min \set{1, d^{-1/2}}$ and $U_{\mathrm{VB}} = D(0, r_d)$.
    By \eqref{eq:applications-VB-second-moment}, the second absolute moment of $\calI_{G, J}$ is uniformly bounded on each compact subset of $U_{\mathrm{VB}}$.
    For every $\iota \ge 3$, let $X_\iota^+$ and $X_\iota^-$ be the numbers of cycles $C$ of length $\iota$ with $J(C) = 1$ and $J(C) = -1$, respectively.
    We claim that for every fixed $k \ge 3$,
    \[
        \ab(X_\iota^+, X_\iota^-)_{\iota = 3}^k \dlimit \ab(C_\iota^+, C_\iota^-)_{\iota = 3}^k,
    \]
    where all the $C_\iota^+, C_\iota^-$ are independent and $C_\iota^\pm \sim \Poisson(\mu_\iota/2)$.

    Indeed, on the graph event used in \eqref{eq:applications-fixed-jets}, the cycles of lengths at most $k$ are vertex-disjoint.
    Conditional on such a graph $G$, their sign products are independent uniform signs.
    Hence for $u_\iota, v_\iota \in [0, 1]$, by \Cref{lem:SSC-cycle-laws},
    \[
    \begin{aligned}
        \E[G, J]{\prod_{\iota = 3}^k u_\iota^{X_\iota^+} v_\iota^{X_\iota^-}}
        &= \E[G]{\prod_{\iota = 3}^k \ab(\frac{u_\iota + v_\iota}{2})^{X_\iota(G)}} + O_{d, k}(n^{-1}) \\
        &\longrightarrow \prod_{\iota = 3}^k \exp\ab(\frac{\mu_\iota}{2}(u_\iota - 1)) \exp\ab(\frac{\mu_\iota}{2}(v_\iota - 1)).
    \end{aligned}
    \]
    Here the error comes from the probability of the exceptional graph event.
    The last expression is exactly the joint probability generating function of the claimed independent Poisson variables.

    Now define
    \begin{equation} \label{eq:applications-VB-cycle-limit}
        W_{\mathrm{VB}}(z) \defeq \exp\ab(\sum_{\iota \ge 3} \ab(C_\iota^+ \log(1 + z^\iota) + C_\iota^- \log(1 - z^\iota))).
    \end{equation}
    We group the two terms of each length $\iota$ together.
    To see why, write their sum as
    \[
        (C_\iota^+ - C_\iota^-) z^\iota
        + C_\iota^+ \ab(\log(1 + z^\iota) - z^\iota)
        + C_\iota^- \ab(\log(1 - z^\iota) + z^\iota).
    \]
    Observe that $\E{C_\iota^+ - C_\iota^-} = 0$ and
    \[
        \E{\abs{C_\iota^+ - C_\iota^-}} \le \sqrt{\Var{C_\iota^+ - C_\iota^-}} = \sqrt{\mu_\iota},
        \qquad \E{C_\iota^+ + C_\iota^-} = \mu_\iota.
    \]
    Thus by \eqref{eq:prelim-log-remainder}, for every $0 < R < r_d$ we have
    \[
    \begin{aligned}
        &\E{\sum_{\iota \ge 3} \sup_{\abs z \le R} \abs{C_\iota^+ \log(1 + z^\iota) + C_\iota^- \log(1 - z^\iota)}} \\
        &\qquad \le \sum_{\iota \ge 3} \ab(\sqrt{\mu_\iota} R^\iota + \frac{\mu_\iota R^{2\iota}}{2(1 - R^3)}) < \infty.
    \end{aligned}
    \]
    As in the proof of part~\textup{(i)}, this gives almost sure absolute and locally uniform convergence of the series in \eqref{eq:applications-VB-cycle-limit}.
    Hence $W_{\mathrm{VB}}$ is almost surely holomorphic and nowhere zero on $U_{\mathrm{VB}}$.
    On the exceptional null sets, we define the two limiting functions to be identically $1$.
    Moreover,
    \[
        W_{\mathrm{VB}}(z) \equiv \prod_{\iota = 3}^k (1 + z^\iota)^{C_\iota^+} (1 - z^\iota)^{C_\iota^-} \pmod{z^{k + 1}}.
    \]
    Together with \eqref{eq:applications-fixed-jets} and the joint convergence of the signed cycle counts, this verifies the assumption on the Taylor coefficients in \Cref{lem:applications-analytic-transfer}.
    Thus $\calI_{G, J} \dlimit W_{\mathrm{VB}}$ in $\Hol(U_{\mathrm{VB}})$.

    Lastly, fix $\tanh \beta_* < r < r_d$.
    Applying \Cref{lem:applications-analytic-transfer} to $\overline{D(0, r)}$ gives the first zero-freeness assertion in part~\textup{(ii)}.
    For every $\beta \in [-\beta_*, \beta_*]$, we have $\cosh \beta \ge 1$ and $\abs{\tanh \beta} \le \tanh \beta_* < r$.
    By continuity and compactness, there is a constant $\rho > 0$ such that $\cosh \beta \ne 0$ and $\abs{\tanh \beta} < r$ whenever $\dist(\beta, [-\beta_*, \beta_*]) \le \rho$.
    Then \eqref{eq:applications-VB-normalization} concludes the proof.
\end{proof}

\subsection{Approximate counting for all parameters in an interval}
In \Cref{sec:polynomial-interpolation}, the activity $w$ is fixed before the input graph and the accuracy are given.
Here the input also includes $w$ in part~\textup{(i)} or $\beta$ in part~\textup{(ii)}.
Observe that \eqref{eq:applications-fixed-jets} was proved for every fixed $k$, while the number of Taylor coefficients needed for interpolation grows with $n$ and $1/\eps$.
To compute these coefficients, we again enumerate small connected vertex sets as in \Cref{lem:interpolation-coefficient-oracle}.

\begin{lemma} \label{lem:applications-signed-oracle}
    Fix an integer $B > 2\e(d + 1)$ and recall the graph event $\calA_n$ in \eqref{eq:interpolation-enumeration-event}.
    Write
    \[
        \log \calI_{G, J}(z) = \sum_{j \ge 1} \ell_j(G, J) z^j.
    \]
    There is a deterministic algorithm which, given a signed graph $(G, J)$ and an integer $k \ge 1$, either computes $\ell_1(G, J), \ldots, \ell_k(G, J)$ exactly or reports failure.
    On $\calA_n$, the algorithm succeeds for every $k$ and every sign assignment $J$.
    On every input, the number of bit operations is at most $\operatorname{poly}_B(n, k) (3B)^k$.
\end{lemma}
\begin{proof}
    For every $S \subseteq V$, we keep the signs of all edges in $G[S]$.
    By \eqref{eq:applications-even-subgraphs}, the coefficient corresponding to $F$ vanishes whenever $(V(F), F)$ has a vertex of degree one.
    Moreover, $\calI_{G, J}$ is multiplicative over connected components.
    Thus the proof of \Cref{lem:interpolation-connected-support} applies and $\ell_j(G, J)$ can be computed by \eqref{eq:interpolation-mobius-coefficients} with the inherited signs.

    Now we follow the algorithm in \Cref{lem:interpolation-coefficient-oracle} with $q = 2$.
    For each connected set $S$, the number of configurations considered over all subsets $T \subseteq S$ is $\sum_{T \subseteq S} 2^{\abs T} = 3^{\abs S}$.
    The coefficient of $z$ in each factor of \eqref{eq:applications-signed-polynomial} is $J_{uv} \sigma_u \sigma_v \in \set{-1, 1}$, and the recurrence \eqref{eq:interpolation-log-recurrence} remains the same.
    In fact, by \eqref{eq:applications-even-subgraphs} all coefficients of $\calI_{G, J}$ are integers and hence $j! \ell_j(G, J)$ is an integer by \eqref{eq:interpolation-log-tuples}.
    Thus the bit length bounds in the proof of \Cref{lem:interpolation-coefficient-oracle} still hold.
    Since the enumeration only depends on the underlying graph $G$, the same stopping rule gives the claimed running time and the algorithm succeeds on $\calA_n$ for every $J$.
\end{proof}

We next give a uniform bound on the size of the logarithm.
For every real $u$ with $\abs u \le a < 1$, each factor in \eqref{eq:applications-signed-polynomial} is between $1 - a$ and $1 + a$.
Thus for every signed graph $(G, J)$,
\begin{equation} \label{eq:applications-real-size-bound}
    (1 - a)^m \le \calI_{G, J}(u) \le (1 + a)^m, \qquad
    \abs{\log \calI_{G, J}(u)} \le -m \log(1 - a) \le \frac{m}{1 - a}.
\end{equation}
In particular, when we approximate $\log \calI_{G, J}(u)$ for all $u \in [-a, a]$, the same integer $C_a > 1/(1 - a) + 3$ suffices for the test in step~(3) of the proof of \Cref{thm:counting-condensation}.

\begin{proof}[Proof of the counting assertions of \Cref{thm:applications-Ising-VB}]
    When $m = 0$, we simply output $2^n$.
    In the following we assume $m \ge 1$.

    We first specify the common steps of the two algorithms.
    Let $\psi \in \mathbb Q[z]$ with $\psi(0) = 0$ and $\psi([0, 1]) \subseteq [-a, a]$ for some fixed $a < 1$.
    Set $u = \psi(1)$ and $Q(z) = \calI_{G, J}(\psi(z))$.
    Given an upper bound $D$ on $\deg Q$, a rational $R > 1$ and a rational $\delta \in (0, 1)$, we proceed as in the proof of \Cref{thm:counting-condensation}.
    \begin{enumerate}[label=(\arabic*)]
        \item Take the smallest integer $k \ge 1$ such that $R^k \ge 4D/((R - 1)\delta)$.
        \item Apply \Cref{lem:applications-signed-oracle} to compute the first $k$ coefficients of $\log \calI_{G, J}$.
        If the algorithm reports failure, output $0$ and stop.
        Otherwise, as in \eqref{eq:interpolation-composed-jet}, compute exactly
        \[
            F_k(z) \defeq \left[\sum_{j = 1}^k \ell_j(G, J) \psi(z)^j\right]_{\le k}, \qquad x \defeq F_k(1).
        \]
        \item If $\abs x > C_a(n + m + 1)$, output $0$ and stop.
        Otherwise, by \Cref{lem:interpolation-rational-exponential}, compute a positive rational $T$ such that $\abs{\log T - x} \le \delta/4$.
    \end{enumerate}

    Suppose that $G \in \calA_n$ and $Q(z) \ne 0$ for every $\abs z \le R$.
    Then step~(2) succeeds.
    Observe that $Q(0) = 1$ and $Q$ is positive on $[0, 1]$ by \eqref{eq:applications-real-size-bound}.
    Since $\psi(0) = 0$, $F_k$ is the Taylor polynomial up to degree $k$ of the logarithm of $Q$ vanishing at zero.
    Thus by \Cref{lem:interpolation-log-tail},
    \[
        \abs{x - \log \calI_{G, J}(u)} \le \frac{D}{(k + 1)(R - 1) R^k} \le \frac{\delta}{4}.
    \]
    Together with \eqref{eq:applications-real-size-bound}, this gives $\abs x < C_a(n + m + 1)$.
    Hence step~(3) produces $T$ satisfying
    \[
        \abs{\log T - \log \calI_{G, J}(u)}
        \le \abs{\log T - x} + \abs{x - \log \calI_{G, J}(u)} \le \frac{\delta}{2}.
    \]

    We first consider the Ising antiferromagnet.
    Recall that $s = (1 - w_*)/(1 + w_*)$.
    Fix a rational $a$ with $s < a < \min \set{1, d^{-1/2}}$.
    Since $[-a, 0] \subseteq U_{\mathrm{AF}}$, we can take a rational $h > 0$ such that the closed $h$-neighborhood of $[-a, 0]$ is contained in $U_{\mathrm{AF}}$.
    By the convergence of $\calI_{G, 1}$ in $\Hol(U_{\mathrm{AF}})$ and \Cref{lem:prelim-minimum-modulus}, the event
    \[
        \calF_n^{\mathrm{AF}} \defeq \set{\calI_{G, 1}(z) \ne 0 \text{ for every } z \text{ with } \dist(z, [-a, 0]) \le h}
    \]
    satisfies $\Pr[G]{\calF_n^{\mathrm{AF}}} \to 1$.

    To obtain a change of variable for all $w \in [w_*, 1]$, we apply \Cref{lem:interpolation-polynomial-map} once with $t = -a$ and $\rho = h$.
    Write the resulting polynomial as $-a \phi(z)$, where $\phi \in \mathbb Q[z]$, $\phi(0) = 0$, $\phi(1) = 1$ and $\phi([0, 1]) = [0, 1]$.
    Let $M$ and $R > 1$ be the degree and the radius given by the lemma.
    For a rational input $w \in [w_*, 1]$, set
    \[
        u = \frac{w - 1}{w + 1}, \qquad \xi_w = \frac{1 + w}{2}, \qquad \psi_w(z) \defeq u \phi(z).
    \]
    When $w = 1$, we output $2^n$.
    Otherwise $-s \le u < 0$ and $\psi_w([0, 1]) = [u, 0]$.
    Observe that $\psi_w$ is obtained by multiplying $-a\phi$ by $-u/a \in (0, 1)$.
    Thus for every $\abs z \le R$,
    \[
        \dist(\psi_w(z), [-a, 0]) \le \dist(\psi_w(z), [u, 0])
        = \frac{\abs u}{a} \dist(-a \phi(z), [-a, 0]) \le \frac{h}{2}.
    \]
    In particular, on $\calF_n^{\mathrm{AF}}$, $\calI_{G, 1}(\psi_w(z))$ is zero-free on $\abs z \le R$ for every such $w$.

    Now take $J \equiv 1$, $\psi = \psi_w$, $D = Mn^2$ and $\delta = \eps$ in the above algorithm.
    Once we obtain $T$, we output $\widehat Z = 2^n \xi_w^m T$.
    Since $\deg(\calI_{G, 1} \circ \psi_w) \le Mm \le D$, on $\calA_n \cap \calF_n^{\mathrm{AF}}$ we have
    \[
        \abs{\log \frac{\widehat Z}{Z_G(2, w)}} = \abs{\log T - \log \calI_{G, 1}(u)} \le \frac{\eps}{2}
    \]
    by \eqref{eq:applications-Ising-normalization}.
    This proves the approximation guarantee in part~\textup{(i)} since the event $\calA_n \cap \calF_n^{\mathrm{AF}}$ is independent of the choice of $w$ and $\eps$ and has probability tending to one.

    Next we consider the Viana--Bray model.
    Fix rational constants $\tau, r$ and $\Delta$ such that
    \[
        \tanh \beta_* < \tau < r < \min \set{1, d^{-1/2}}, \qquad 0 < \Delta < \tau - \tanh \beta_*.
    \]
    By the convergence of $\calI_{G, J}$ in $\Hol(U_{\mathrm{VB}})$ and \Cref{lem:prelim-minimum-modulus}, the event
    \[
        \calF_n^{\mathrm{VB}} \defeq \set{\calI_{G, J}(z) \ne 0 \text{ for every } \abs z \le r}
    \]
    satisfies $\Pr[G, J]{\calF_n^{\mathrm{VB}}} \to 1$.

    The additional difficulty here is that even for a rational input $\beta$, both $\tanh \beta$ and $\cosh \beta$ in \eqref{eq:applications-VB-normalization} may be irrational.
    To overcome this, we approximate $\e^\beta$ once and use the same approximation for both terms.
    Set
    \[
        \eta \defeq \min \set{\frac12, \Delta, \frac{\eps}{4m}}.
    \]
    By \Cref{lem:interpolation-rational-exponential}, we can compute a positive rational $U$ such that $\abs{\log U - \beta} \le \eta/4$.
    By exact rational arithmetic we compute
    \begin{equation} \label{eq:applications-effective-temperature}
        \widetilde t \defeq \frac{U^2 - 1}{U^2 + 1}, \qquad \widetilde c \defeq \frac{U + U^{-1}}{2}.
    \end{equation}
    To see why we make this choice, let $\widetilde\beta = \log U$.
    Observe that $\widetilde t = \tanh \widetilde\beta$ and $\widetilde c = \cosh \widetilde\beta$ exactly, while the algorithm only needs $U$ to compute \eqref{eq:applications-effective-temperature}.
    Since $(\tanh b)' = 1/\cosh^2 b \le 1$ for every real $b$, we have
    \[
        \abs{\widetilde t} \le \abs{\tanh \beta} + \abs{\widetilde\beta - \beta}
        \le \tanh \beta_* + \frac{\eta}{4} < \tau.
    \]

    Since the zero-free region of $\calI_{G, J}$ contains a disk centered at zero on $\calF_n^{\mathrm{VB}}$, we can simply take $\psi(z) = \widetilde t z$.
    In the common steps we take $a = \tau$, $R = r/\tau > 1$, $D = n^2$ and $\delta = \eps/2$.
    Then $x = \sum_{j = 1}^k \ell_j(G, J) \widetilde t^{\,j}$ in step~(2).
    Once we obtain $T$, we output
    \begin{equation} \label{eq:applications-VB-output}
        \widehat Z \defeq 2^n \widetilde c^{\,m} T.
    \end{equation}
    For every $\abs z \le R$, we have $\abs{\widetilde t z} \le \tau R = r$.
    Hence on $\calF_n^{\mathrm{VB}}$, the polynomial $Q(z) = \calI_{G, J}(\widetilde t z)$ has degree at most $m \le D$ and is zero-free on $\abs z \le R$.
    On $\calA_n \cap \calF_n^{\mathrm{VB}}$, applying \eqref{eq:applications-VB-normalization} at $\widetilde\beta$ gives
    \[
        \abs{\log \frac{\widehat Z}{Z_{G, J}^{\mathrm{VB}}(\widetilde\beta)}}
        = \abs{\log T - \log \calI_{G, J}(\widetilde t)} \le \frac{\delta}{2} = \frac{\eps}{4}.
    \]

    It remains to bound the error of replacing $\beta$ by $\widetilde\beta$.
    Let $H_J(\sigma) = \sum_{\set{u, v} \in E} J_{uv} \sigma_u \sigma_v$.
    Since $\abs{H_J(\sigma)} \le m$, for every real $b$ we have
    \[
        \abs{\frac{\mathrm d}{\mathrm d b} \log Z_{G, J}^{\mathrm{VB}}(b)}
        = \abs{\frac{\sum_\sigma H_J(\sigma) \e^{b H_J(\sigma)}}{\sum_\sigma \e^{b H_J(\sigma)}}} \le m.
    \]
    By the mean value theorem and the choice of $\eta$,
    \[
        \abs{\log Z_{G, J}^{\mathrm{VB}}(\widetilde\beta) - \log Z_{G, J}^{\mathrm{VB}}(\beta)}
        \le m \abs{\widetilde\beta - \beta} \le \frac{m\eta}{4} \le \frac{\eps}{16}.
    \]
    Together with the above estimate at $\widetilde\beta$, we obtain
    \[
        \abs{\log \frac{\widehat Z}{Z_{G, J}^{\mathrm{VB}}(\beta)}} \le \frac{\eps}{4} + \frac{\eps}{16} < \eps.
    \]
    Since $\Pr[G, J]{\calA_n \cap \calF_n^{\mathrm{VB}}} \to 1$ and the event is independent of $\beta$ and $\eps$, this concludes the approximation guarantee in part~\textup{(ii)}.

    Lastly, we bound the running time of the two algorithms on arbitrary input graphs.
    In both cases $R > 1$ is fixed, $D = O(n^2)$ and $\delta \ge \eps/2$.
    Thus $k = O(1 + \log(n/\eps))$ and we can compute $k$ by rational comparisons as in the proof of \Cref{thm:counting-condensation}.
    By \Cref{lem:applications-signed-oracle}, the number of bit operations for computing the coefficients is at most $\operatorname{poly}_B(n, k) (3B)^k$ even when the enumeration reports failure.

    For the Ising antiferromagnet, let $L_w = \bit(w)$.
    Since $\phi$ is fixed and $\psi_w = u \phi$, each coefficient of $\psi_w$ has $O(1 + L_w)$ bits.
    Writing $\psi_w^j = u^j \phi^j$, we see that a common denominator for $1, u, \ldots, u^k$ is the $k$-th power of the denominator of $u$.
    Thus compared with \eqref{eq:interpolation-composed-jet} for a fixed polynomial, the bit length in the computation of $x$ increases by at most $O(k L_w)$.
    Moreover, $\xi_w^m$ has $O(m L_w)$ bits.

    For the Viana--Bray model, let $L_\beta = \bit(\beta)$.
    Since $m \le n^2$ and $\Delta$ is fixed, we have $\bit(\eta) = O(\bit(\eps) + \log(n + 1))$.
    Recall that $\abs\beta \le \beta_*$.
    Thus in the proof of \Cref{lem:interpolation-rational-exponential}, the integer exponent $\nu$ used to compute $U$ is bounded by a constant and the truncation degree is $N = O(1 + \log(n/\eps))$.
    Hence
    \[
        \bit(U) = O_{\beta_*}\ab(N (L_\beta + \log(N + 1))).
    \]
    By \eqref{eq:applications-effective-temperature}, both $\widetilde t$ and $\widetilde c$ have $O(\bit(U))$ bits.
    Similarly, evaluating $x$ increases the bit length by at most $O(k \bit(U))$ and $\widetilde c^{\,m}$ has $O(m \bit(U))$ bits.

    In both cases, whenever we compute $T$ in step~(3), the test in this step guarantees that $\abs x = O(n^2)$.
    Thus by \Cref{lem:interpolation-rational-exponential}, computing $T$ and multiplying by the corresponding normalization factor take polynomial time in $n, k, \bit(\eps)$ and the bit length of the input parameter.
    Together with the bound on $k$ and the cost of the coefficient computation, this gives the two claimed running time bounds and concludes the proof.
\end{proof}

\section*{Acknowledgement}
Zhidan Li thanks Zejia Chen for helpful discussions on the statistical physics and algorithmic aspects of antiferromagnetic Potts models on random regular graphs studied in \cite{CWZ26}.

\setlength{\bibsep}{0pt plus 1pt}
\bibliographystyle{alpha}
\bibliography{reference.bib}

\end{document}